\documentclass[10pt, leqno]{article}

\usepackage{amsmath,amssymb,amsthm, epsfig}

\usepackage{hyperref}

\usepackage{amsmath}

\usepackage[pdftex]{color}

\usepackage{color}

\usepackage{ulem}

\usepackage{mathrsfs}

\usepackage{wasysym}

\usepackage{stackrel}

\usepackage{tikz,tkz-base,tkz-fct}
\allowdisplaybreaks

\title{{\bf Global Lorentz-type regularity for non-convex fully nonlinear elliptic equations with oblique boundary conditions and applications}}
\author{\it by \smallskip \\
	Junior da Silva Bessa\footnote{\noindent Universidade Estadual de Campinas - UNICAMP. Department of Mathematics. Campinas - SP, Brazil. \noindent \texttt{E-mail address: \url{jbessa@unicamp.br}}}}

\newlength{\hchng}
\newlength{\vchng}
\def \R {\mathbb{R}}

\def \loc {\mathrm{loc}}

\newcommand{\defeq}{\mathrel{\mathop:}=}

\newtheorem{theorem}{Theorem}[section]

\newtheorem{lemma}[theorem]{Lemma}

\newtheorem{proposition}[theorem]{Proposition}

\newtheorem{corollary}[theorem]{Corollary}

\theoremstyle{definition}

\newtheorem{definition}[theorem]{Definition}

\theoremstyle{remark}

\newtheorem{remark}[theorem]{Remark}

\numberwithin{equation}{section}

\newcommand{\intav}[1]{\mathchoice {\mathop{\vrule width 6pt height 3 pt depth  -2.5pt
\kern -8pt \intop}\nolimits_{\kern -6pt#1}} {\mathop{\vrule width
5pt height 3  pt depth -2.6pt \kern -6pt \intop}\nolimits_{#1}}
{\mathop{\vrule width 5pt height 3 pt depth -2.6pt \kern -6pt
\intop}\nolimits_{#1}} {\mathop{\vrule width 5pt height 3 pt depth
-2.6pt \kern -6pt \intop}\nolimits_{#1}}}

\begin{document}
\maketitle

\begin{abstract}
\noindent We establish new global regularity estimates for the Hessian of viscosity solutions to non-convex fully nonlinear elliptic equations with oblique boundary conditions in the setting of weighted Lorentz and Morrey–Lorentz spaces. More precisely, our approach relies on an analysis of the ellipticity coefficients of the governing operator and, under suitable small-aperture assumptions, we obtain Calderón–Zygmund type estimates in weighted Lorentz spaces. As a byproduct of this result, we derive several applications, including Sobolev estimates with variable exponents and the study of the obstacle problem with an oblique boundary condition.
\medskip

\vspace{0.2cm}

\end{abstract}
\section{Introduction}

This work investigates global Calderón–Zygmund type estimates for viscosity solutions of fully nonlinear elliptic equations under oblique boundary conditions, namely:
\begin{equation}\label{1.1}
\left\{
\begin{array}{rclcl}
F(D^2u,Du,u,x) &=& f(x)& \mbox{in} &   \Omega \\
\mathfrak{B}(Du,u,x) &=& g(x) &\mbox{on}& \partial \Omega,
\end{array}
\right.
\end{equation}
in the setting of weighted Lorentz and Morrey–Lorentz spaces for a class of non-convex operators with small ellipticity aperture \(\mathfrak{a} \defeq\frac{\Lambda}{\lambda} - 1\). The operator $F : \text{Sym(n)} \times \mathbb{R}^n \times \mathbb{R} \times \Omega \to \mathbb{R}$, where $\text{Sym(n)}$ denotes the space of $n \times n$ real symmetric matrices and $\Omega$ is a bounded domain in $\mathbb{R}^n$, is assumed to be uniformly elliptic, that is, there exist ellipticity constants $0 < \lambda \leq \Lambda < \infty$ such that
\begin{equation*}
\lambda\|\mathrm{Y}\|\leq F(\mathrm{X}+\mathrm{Y}, \varsigma, s, x)-F(\mathrm{X}, \varsigma, s, x) \leq \Lambda \|\mathrm{Y}\|,
\end{equation*}
for all $\mathrm{X}, \mathrm{Y} \in \text{Sym(n)}$ with $\mathrm{Y} \geq 0$ (that is, $\mathrm{Y}$ is a non-negative definite matrix), and for all $(\varsigma, s, x) \in \mathbb{R}^n \times \mathbb{R} \times \Omega$. The oblique operator $\mathfrak{B}$ prescribes the oblique boundary condition. More precisely, $\mathfrak{B}$ is defined via the directional derivative with respect to a vector field $\beta$ defined on $\partial \Omega$. This operator corresponds to the following first-order partial differential equation (PDE): 
\begin{eqnarray}\label{oblioper}
\mathfrak{B}(Du,u,x) = \beta(x) \cdot Du(x)+ \gamma(x) u(x)=g(x)\,\,\, \text{on}\,\,\, \partial \Omega,
\end{eqnarray}
where $\beta:\partial \Omega\longrightarrow\mathbb{R}^{n}$ and $\gamma,g:\partial \Omega\longrightarrow \mathbb{R}$ are given functions.

\begin{figure}[h]
\centering
\includegraphics[scale=0.25]{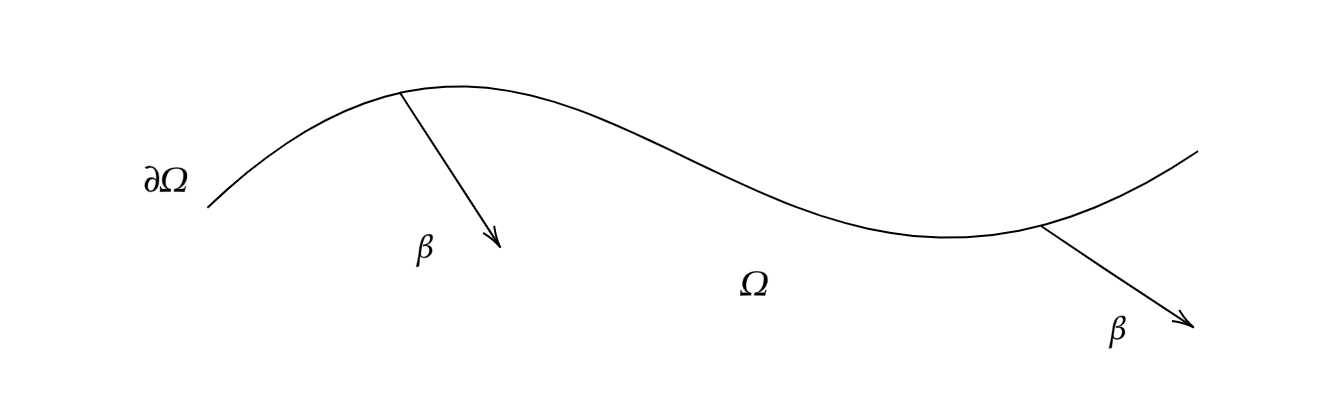}
\caption{Idea of the oblique condition.}\label{obliquo}
\end{figure}

In the theory of the tangential oblique derivative problem, the term \textit{oblique} refers to the condition that $|\beta(x) \cdot \mathbf{n}(x)| \geq \mu_0 > 0$ on $\partial \Omega$, where $\mathbf{n}(x)$ denotes the inward normal vector to $\Omega$ (cf. Figure \ref{obliquo}). This implies that $\beta$ is not tangent to $\partial \Omega$, but rather points in a ``sloping direction" relative to the normal vector $\mathbf{n}$. This condition arises from the Shapiro–Lopatinskii complementary condition, which states that problem \eqref{1.1} is well-posed (that is, regular, non-degenerate, and non-singular) precisely when $\beta(x) \cdot \mathbf{n}(x)$ does not vanish on $\partial \Omega$ (see \cite{MaPaVi} for further details).

Since no sign condition is imposed on \(\gamma\), throughout this work we assume that
$$
\beta(x) \cdot \mathbf{n}(x) \ge \mu_0 \quad \text{on} \quad \partial \Omega \quad \text{and} \quad \|\beta\|_{L^{\infty}(\partial \Omega)} \le 1
$$
for some positive constant \( \mu_0 \). The most common example of \(\beta\) arises in the Neumann and Robin boundary conditions, where \( \beta = \mathbf{n} \). 

The reason for the extensive study of the oblique boundary condition problem lies in its relevance in several areas beyond pure mathematics, including mathematical physics and applied mathematics. Notable examples arise in the theory of Markov processes (e.g., Brownian motion), celestial mechanics, stochastic control theory, capillary-free surfaces, tug-of-war–type games (see \cite{H25}), and reflected shocks in transonic flows. 
For a detailed treatment of these subjects, especially as they arise in the study of partial differential equations (PDEs), consult Lieberman \cite{Lieberman} and Taira \cite{Taira}.

Now, regarding our model, a relevant question in the regularity theory is the following:
\begin{center}
\textbf{Question}. ``Under which conditions on the governing operator $F$ do solutions to \eqref{1.1} admit  global Calderón–Zygmund theory?"
\end{center}
This question is by no means trivial, even for interior estimates. For instance, under the sole hypothesis of uniform ellipticity, solutions to the equation
\begin{equation}\label{F1}
F(D^2 u) = f(x) \quad \text{in} \quad \mathrm{B}_1,
\end{equation}
need not belong to the class $C^{1,1}$, as shown by the work of Nadirashvili and Vlăduț \cite{NV07, NV08, NV11} (see also \cite{NTV14}). In contrast, in Caffarelli’s seminal paper \cite{Caff1}, assuming convexity or concavity of the operator, it was established that solutions to \eqref{F1} satisfy interior $W^{2,p}$ estimates whenever the right-hand side lies in $L^{p}$ for some $p > n$ (this was later extended by Escauriaza in \cite{Esc} to the range $p > p_0$ with $p_0 > n/2$).

In the direction of relaxing convexity/concavity assumptions on $F$, Pimentel and Teixeira obtained Calderón–Zygmund theory results for the class of asymptotically convex operators (see \cite{PT}) (see also \cite{daSR19} for global estimates for the Dirichlet problem). Goffi introduced in \cite{Goffi} the class of quasi-convex operators, operators whose level sets are convex, as another framework where problem \eqref{F1} admits interior $W^{2,p}$ estimates.

In contrast to these classes, Wu and Niu in \cite{WN23} presented a class of operators for which solutions to \eqref{F1} satisfy Schauder estimates: the class of operators with small ellipticity aperture. In this line of operators, Da Silva and Santos extended the theory to the parabolic context in \cite{daSS} and developed $W^{2,p}$ estimates for such models. Remarkably, this class of operators requires no convexity or quasi-convexity assumptions on the operator with respect to the matrix variable.

Returning to problem \eqref{1.1}, for convex models, Byun and Han \cite{BJ} established global $W^{2,p}$ estimates for equations of the form \eqref{1.1} with $\gamma = g = 0$. Bessa et al. \cite{Bessa} extended these results to viscosity $L^{p}$ solutions of \eqref{1.1} under a weaker convexity assumption on the second-order operator $F$. Moreover, they provided several applications, including $p$-BMO-type estimates for the Hessian, the obstacle problem, and density of solutions. Related results for this class of operators can also be found in \cite{BessaOrlicz} (global weighted Orlicz estimates) and \cite{BR24} (global weighted Lorentz estimates). Finally, Zhang et al. \cite{ZZZ21} proved $W^{2,p}$ estimates for a class of operators that are asymptotically convex in both elliptic and parabolic settings, also assuming $\gamma = g = 0$.

Inspired by these works, in this paper we provide an answer to the \textbf{Question} within the framework of weighted Lorentz and Morrey-Lorentz spaces without convexity assumptions on the operator $F$. Specifically, under suitable conditions, we develop a Calderón–Zygmund theory for problem \eqref{1.1} in the context of these functional spaces, assuming small ellipticity aperture conditions.

Finally, these spaces have been a topic of growing interest among researchers in recent years because they generalize Lebesgue spaces $L^{p}$. Moreover, weighted Lorentz spaces serve as intermediate functional spaces bridging different Lebesgue spaces. This transitivity is particularly evident in the regularity theory for PDEs; see, for example, \cite{TZK, TN, ZYY, ZhangZhengmorrey, ZhangZhenglorentz, ZZ17}.

\subsection{Assumptions and main results}
First we summarize some notations that will be used throughout the paper:
\begin{itemize}
\item[-] Given a point $x=(x_{1},\ldots,x_{n-1},x_{n})\in\mathbb{R}^{n}$, we use the notation $x=(x',x_{n})$, where $x'=(x_{1},\ldots,x_{n-1})$;
\item [-] For \(x\in\mathbb{R}^{n}\) and \(r>0\) $\mathrm{B}_r(x)$ is the ball of radius $r>0$ centered at $x$. We write $\mathrm{B}_{r}=\mathrm{B}_{r}(0)$ and $\mathrm{B}^{+}_{r}=\mathrm{B}_{r}\cap\mathbb{R}^{n}_{+}$; 
\item[-] $\mathrm{B}_{r}^{+}(x)=\mathrm{B}^{+}_{r}+x_{0}$ is the half-ball of radius $r$ centered at $x$;
\item[-] We write $\mathrm{T}_r \defeq \{(x^{\prime},0) \in \mathbb{R}^{n-1} : |x^{\prime}| < r\}$ and $\mathrm{T}_r(x_0) \defeq \mathrm{T}_r + x^{\prime}_0$ where $x^{\prime}_0 \in \mathbb{R}^{n-1}$;
\item [-] For \(x_{0}\in \Omega\) and \(r>0\), \(\Omega(x_{0},r)=\Omega\cap \mathrm{B}_{r}(x_{0})\).
\end{itemize}

Recall the definition of \textit{weights}. A locally integrable function $\omega$ is called a \textit{weight} if it is non-negative and satisfies $\omega(x)\in(0,\infty)$ for almost every $x$. In this situation, we associate to $\omega$ the measure
\begin{eqnarray*}
\omega(\mathrm{E})=\int_{\mathrm{E}}\omega(x)\,dx,
\end{eqnarray*}
for each Lebesgue measurable set $\mathrm{E}\subset \mathbb{R}^{n}$. We say that a weight $\omega$ belongs to the \textit{Muckenhoupt class} $\mathfrak{A}_{q}$ for some $q\in(1,\infty)$, and write $\omega\in\mathfrak{A}_{q}$, if 
\begin{eqnarray*}
	[\omega]_{q}\defeq \sup_{B\subset \mathbb{R}^{n}}\left(\,\intav{B}\omega(x)\,dx\right)\left(\,\intav{B}\omega(x)^{\frac{-1}{q-1}}\,dx\right)^{q-1}<\infty,
\end{eqnarray*}
where the supremum is taken over all balls $B\subset \mathbb{R}^{n}$. With this notion in place, we can introduce the weighted Lorentz spaces that will be used throughout the paper.

\begin{definition}\label{lorentzspaces}
The \textit{weighted Lorentz space} $L^{p,q}_{\omega}(\mathrm{U})$ for $(p,q)\in (0,\infty)\times (0,\infty]$, Lebesgue measurable set $\mathrm{U}\subset \mathbb{R}^{n}$ and weight $\omega$ is the set of all measurable functions $h$ in $\mathrm{U}$ such that
\begin{eqnarray*}
\|h\|_{L^{p,q}_{\omega}(\mathrm{U})}\defeq \left(q\int_{0}^{\infty}t^{q-1}\omega(\{x\in \mathrm{U};|h(x)|>t\})^{\frac{q}{p}}dt\right)^{\frac{1}{q}}<\infty,
\end{eqnarray*} 
when $q\in(0,\infty)$, and 
\begin{eqnarray*}
\|h\|_{L^{p,\infty}_{\omega}(\mathrm{U)}}\defeq\sup_{t>0}t\omega(\{x\in \mathrm{U};|h(x)|>t\})^{\frac{1}{p}}<\infty.
\end{eqnarray*}
The \textit{weighted Lorentz-Sobolev} space $W^{k}L^{p,q}_{\omega}(\mathrm{U})$ (for $k\in\mathbb{N}$) is the set of all measurable functions $h$ in $\mathrm{U}$ such that all  distributional derivatives $D^{\nu}h$, for multiindex $\nu$ with length $|\nu|=0,1,\ldots,k$ also belong to $L^{p,q}_{\omega}(\mathrm{U})$ with norm given by
\begin{eqnarray*}
\|h\|_{W^{k}L^{p,q}_{\omega}(\mathrm{U})}\defeq \sum_{|\nu|\leq k}\|D^{\nu}h\|_{L^{p,q}_{\omega}(\mathrm{U})}.
\end{eqnarray*} 
\end{definition}
\begin{remark}\label{obs1}
 If $\omega \equiv 1$ and $q=\infty$, the weighted Lorentz space $L^{p,\infty}_{\omega}(\mathrm{U})$ reduces to the weak $L^{p}$ space, which we denote by $L^{p}_{w}(\mathrm{U})$. More generally, if $\omega \equiv 1$, then $L^{p,q}_{\omega}(\mathrm{U})$ coincides with the classical Lorentz space $L^{p,q}(\mathrm{U})$. In particular, when $p=q$ and $\omega \equiv 1$, the space $L^{p,q}_{\omega}(\mathrm{U})$ coincides with the classical Lebesgue space $L^{p}(\mathrm{U})$, by the layer-cake representation. Weighted Lorentz spaces also play an important role in modern harmonic analysis and its applications; see, for instance, \cite{KokiMiro}.
\end{remark}

Throughout this manuscript, we will assume the following structural conditions on the problem $\eqref{1.1}$:
\begin{enumerate}
\item[\bf(A1)] ({\bf Structure of the Governing Operator}) We assume that $F \in C^0(\text{Sym(n)}, \R^n, \R, \Omega)$. Moreover, there are constants $0 < \lambda \le \Lambda$, $\sigma\geq 0$ and $\xi\geq 0$ such that
\begin{eqnarray}\label{EqUnEll}
\mathcal{P}^{-}_{\lambda,\Lambda}(\mathrm{X}-\mathrm{Y}) - \sigma |\zeta_1-\zeta_2| -\xi|r_1-r_2| &\le& F(\mathrm{X}, \zeta_1,r_1,x)-F(\mathrm{Y},\zeta_2,r_2,x) \nonumber \\
&\le& \mathcal{P}^{+}_{\lambda, \Lambda}(\mathrm{X}-\mathrm{Y})+ \sigma |\zeta_1-\zeta_2| + \xi|r_1-r_2| \label{5}
\end{eqnarray}
for all $\mathrm{X},\mathrm{Y} \in \text{Sym(n)}$, $\zeta_1,\zeta_2 \in \mathbb{R}^n$, $r_1,r_2 \in \mathbb{R}$, $x \in \Omega$, where
\begin{equation}
\mathcal{P}^{+}_{\lambda,\Lambda}(\mathrm{X}) \defeq  \Lambda \sum_{e_i >0} e_i +\lambda \sum_{e_i <0} e_i \quad \text{and} \quad \mathcal{P}^{-}_{\lambda,\Lambda}(\mathrm{X}) \defeq \Lambda \sum_{e_i <0} e_i + \lambda \sum_{e_i >  0} e_i,
 \end{equation}
 are the \textit{Pucci's extremal operators} and $e_i = e_i(\mathrm{X})$ ($1\leq i\leq n$) denote the eigenvalues of $\mathrm{X}$. By normalization, we assume that $F(0,0,0,x)=0$ for all $x\in \Omega$.

\item[\bf(A2)] ({\bf Source term}) The source term \(f\) belongs to $f \in L^{p,q}_{\omega}(\Omega)$ for the parameters \((p,q)\in(n,\infty)\times(0,\infty]\) and weighted \(\omega\in \mathfrak{A}_{\frac{p}{n}}\).

\item[\bf(A3)] ({\bf Regularity of boundary data}) The data satisfy  $g, \gamma \in C^{1,\alpha}(\partial \Omega)$ with $\gamma \le 0$ and $\beta \in C^{1,\alpha}( \partial \Omega; \mathbb{R}^n)$ (for some $\alpha\in (0,1)$).
\end{enumerate}

\begin{remark}
From now on, an operator fulfilling {\bf(A1)} will be called $(\lambda, \Lambda, \sigma, \xi)$-elliptic operator.
\end{remark} 

For a fixed $x_0\in \Omega$, we define the quantity:
$$
\Psi_{F}(x; x_0) \defeq \sup_{\mathrm{X} \in \text{Sym(n)}} \frac{|F(\mathrm{X},0,0,x) - F(\mathrm{X},0,0,x_0)|}{1+\|\mathrm{X}\|},
$$
which measures the oscillation of the coefficients of $F$ around $x_0$. When $x_{0}=0$, we use the following abbreviated notation $\Psi_{F}(x, 0) = \Psi_F(x)$.

We now state our main result, which yields global $W^{2}L^{p,q}_{\omega}$ estimates for viscosity solutions of the problem \eqref{1.1}.
\begin{theorem}[{\bf Weighted Lorentz estimates}]\label{T1}
Let $\Omega \subset \mathbb{R}^{n}$ ($n \ge 2$) be a bounded domain with $\partial \Omega \in C^{2,\alpha}$ for some $\alpha \in (0,1)$. Assume that the structural assumptions {\bf(A1)}–{\bf(A3)} hold. Let $u$ be an $L^{\tilde{p}}$-viscosity solution of \eqref{1.1}, with $\tilde{p} \in [n,p)$. There exist positive constants $\eta > 0$ and $\mathrm{C}$, depending only on $n$, $\lambda$, $\Lambda$, $\xi$, $\sigma$, $p$, $q$, $\tilde{p}$, $[\omega]_{\frac{p}{n}}$, $\mu_0$, $\|\beta\|_{C^{1,\alpha}(\partial \Omega)}$, $\|\gamma\|_{C^{1,\alpha}(\partial \Omega)}$, and $|\partial \Omega|_{C^{2,\alpha}}$, such that, if
\begin{eqnarray*}
\left(\intav{\Omega(x_{0},r)}\Psi_{F}(x,x_{0})^{p}dx\right)^{\frac{1}{p}}\leq \eta
\end{eqnarray*}
for \(x_{0}\in \overline{\Omega}\) and \(r>0\) and
\[
\frac{\Lambda}{\lambda}-1\leq \eta,
\]
then $u \in W^{2}L^{p,q}_{\omega}(\Omega)$ with estimate \begin{equation} \label{est}
\|u\|_{W^{2}L^{p,q}_{\omega}(\Omega)} \le \mathrm{C}\left(\|u\|_{L^{\infty}(\Omega)}+\|f\|_{L^{p,q}_{\omega}(\Omega)}+\| g\|_{C^{1,\alpha}(\partial \Omega)}   \right).
\end{equation}
\end{theorem}

In this line of regularity results in weighted functional spaces, we aim to present our second result, which, leveraging the existing weighted Lorentz space estimates obtained in \cite[Theorem 1.7]{BR24}, provides regularity information for solutions of problem \eqref{1.1} within the framework of \textit{Morrey-Lorentz} spaces.
\begin{definition}
	Let \(0<\theta\leq n\) and \((p,q)\in (0,\infty)\times(0,\infty]\). The \textit{Morrey-Lorentz space} \(L^{p,q,\theta}(\Omega)\) is the set of measurable functions \(h\) in \(\Omega\) such that
	\[
	\|h\|_{L^{p,q,\theta}(\Omega)}\defeq \sup_{x_{0}\in\Omega\atop 0<r\leq \operatorname*{diam}(\Omega)} \left(\frac{1}{r^{\frac{n-\theta}{p}}}\left(q\int_{0}^{\infty}t^{q-1}|\{x\in \Omega(x_{0},r);|h(x)|>t\}|^{\frac{q}{p}}dt\right)^{\frac{1}{q}}\right)<\infty.
	\] 
	Moreover, we define the \textit{ Morrey-Lorentz-Sobolev  space} $W^{k}L^{p,q,\theta}(\Omega)$ as the set of measurable functions $h$ in $\Omega$ such that all derivatives $D^{\nu}h$ in distributional sense belong in $L^{p,q,\theta}(\Omega)$ for all  multiindex $\nu$ with $|\nu|=0,\ldots,k$ and we will equip this space with norm 
	\[
	\|h\|_{W^{k}L^{p,q,\theta}(\Omega)}\defeq\sum_{|\nu|\leq k}\|D^{\nu}h\|_{L^{p,q,\theta}(\Omega)}.
	\]
\end{definition}

\begin{remark}
	Under the definition of Morrey Spaces:
	\begin{itemize}  
		\item[\checkmark] The Morrey-Lorentz spaces and some of their properties were introduced by Ragusa in 2012 (see \cite{Ragusa}).  
		\item[\checkmark] When \(\theta = n\), we have that \(L^{p,q,\theta}(\Omega)\) coincides with the Lorentz space \(L^{p,q}(\Omega)\).  
		\item[\checkmark] When \(p = q\), by the Layer-Cake Representation, it follows that \(L^{p,q,\theta}(\Omega)\) is the classical Morrey space \(L^{p,\theta}(\Omega)\).  
		\item[\checkmark] In the case \(1 < p < \infty\), \(1 \leq q \leq \infty\), and \(0 < \theta \leq n\), it follows that \(L^{p,q,\theta}(\Omega)\) is a Banach space.  
	\end{itemize}  
\end{remark}

In this scenario, we have the following theorem:
\begin{theorem}[{\bf Morrey-Lorentz estimates}]\label{T2} 
Let $\Omega \subset \mathbb{R}^{n}$ ($n \ge 2$) be a bounded domain with $\partial\Omega \in C^{2,\alpha}$, and assume that the structural conditions {\bf(A1)} and {\bf(A3)} hold. Let $u$ be a viscosity solution of \eqref{1.1}, where $\beta \in C^{2}(\partial \Omega)$, $\gamma = g = 0$, and $f \in L^{p,q,\theta}(\Omega)$ for $(p,q) \in (n,\infty) \times (0,\infty]$. Then there exists a universal constant $\eta > 0$ such that, if
\begin{eqnarray*}
\left(\intav{\Omega(x_{0},r)}\Psi_{F}(x,x_{0})^{p}dx\right)^{\frac{1}{p}}\leq \eta
\end{eqnarray*}
for \(x_{0}\in \overline{\Omega}\) and \(r>0\) and
\[
\frac{\Lambda}{\lambda}-1\leq \eta,
\]
then \(u\in W^{2}L^{p,q,\theta}(\Omega)\), with the estimate  
\begin{eqnarray}
\|u\|_{W^{2}L^{p,q,\theta}(\Omega)}\le \mathrm{C} \|f\|_{L^{p,q,\theta}(\Omega)},
\end{eqnarray}
where $\mathrm{C}=\mathrm{C}(n,\lambda,\Lambda,\mu_{0},\theta,\alpha,\|\beta\|_{C^{2}(\partial\Omega)},\Omega)$.
\end{theorem}

The approach to these results is developed from the following perspective: First, we study the set where the Hessian behaves poorly and prove that its measure (with respect to $\omega$) decays at a power rate in $t$. To achieve this, under the condition that the ellipticity coefficients are close to each other, that is, when the ellipticity aperture of the operator is small, we obtain a limiting profile with optimal estimates using Tangential Analysis arguments, thus establishing such decay. After this step, we ensure the existence of the Hessian and its membership in the appropriately weighted Lorentz space. Together with estimates for the gradient and the function itself, we then prove Theorem \ref{T1} via a covering argument.

For Theorem \ref{T2}, by using the definition of Morrey-Lorentz spaces, we construct a suitable weight to invoke the estimates from Theorem \ref{T1} and control the right-hand side accordingly.

Our results identify a class of operators exhibiting good regularity in the oblique boundary setting, paralleling and, in a certain sense, extending previous results from \cite{BOW16}, \cite{Kry13}, \cite{Kry17}, \cite{PT} (see also \cite{daSR19}), \cite{ST}, \cite{ZhangZhenglorentz}, \cite{ZhangZhengmorrey}, and \cite{ZZZ21}, by employing techniques adapted to the general framework of fully nonlinear models without convexity assumptions and with oblique boundary data.

The rest of this manuscript is organized as follows: Section \ref{section2} reviews notations and results on viscosity solutions, as well as some properties of weighted Lorentz spaces. In Section \ref{section3}, we introduce the Tangential Analysis technique to obtain decay estimates for the sets where the Hessian is ``bad'' in the $\omega$-measure. Section \ref{section4} contains the proof of Theorem \ref{T1}. Section \ref{section5} is devoted to applications of Theorem \ref{T1}, including $W^{2,p}$ estimates for problem \eqref{1.1}, weighted Lorentz estimates for the obstacle problem, and regularity results in variable exponent Morrey and Lebesgue spaces. Finally, Section \ref{section6} presents the proof of Theorem \ref{T2}.

\section{Background} \label{section2}

\hspace{0.4cm} In this section, we provide fundamental definitions and preliminary results concerning problem \eqref{1.1}, including the notion of viscosity solutions and properties of the functional spaces associated with the given data.
\subsection{Viscosity solutions}
We introduce the appropriate notions and results for viscosity solutions to \eqref{1.1}. For this, consider the problem 
\begin{equation}\label{2.1}
\left\{
\begin{array}{rclcl}
F(D^2u,Du,u,x) &=& f(x)& \mbox{in} &   \Omega \\
\mathfrak{B}(Du,u,x)&=& g(x) &\mbox{on}& \Gamma,
\end{array}
\right.
\end{equation}
where $\Gamma \subset \Omega$ denotes a subset that is relatively open in $\Omega$.
\begin{definition}[{\bf $C^{0}-$viscosity solutions}]\label{VSC_0} Let $F$ be a $\left(\lambda, \Lambda, \sigma, \xi\right)-$elliptic operator and let $f\in C^{0}(\Omega)$. A function $u \in C^{0}(\Omega \cup \Gamma)$  is said to be a $C^{0}-$viscosity solution of \eqref{2.1} if the following conditions hold:
\begin{enumerate}
\item[a)] for all $\varphi \in C^{2} (\Omega \cup \Gamma)$ touching $u$ by above  at  $x_0 \in \Omega \cup \Gamma$,
$$
\left\{
\begin{array}{rcl}
F\left(D^2 \varphi(x_{0}), D \varphi(x_{0}), \varphi(x_{0}), x_{0}\right)  \geq f(x_0) & \text{when} & x_0 \in \Omega \\
\mathfrak{B}(D\varphi(x_{0}),\varphi(x_{0}),x_{0}) \ge g(x_0) & \text{when} & x_0 \in \Gamma.
\end{array}
\right.
$$
\item[b)] for all $\varphi \in C^{2 } (\Omega \cup \Gamma)$ touching $u$ by below  at  $x_0 \in \Omega \cup \Gamma$,
$$
\left\{
\begin{array}{rcl}
F\left(D^2 \varphi(x_{0}), D \varphi(x_{0}), \varphi(x_{0}), x_{0}\right)  \leq f(x_0) & \text{when} & x_0 \in \Omega \\
\mathfrak{B}(D\varphi(x_{0}),\varphi(x_{0}),x_{0}) \le g(x_0) & \text{when} & x_0 \in \Gamma.
\end{array}
\right.
$$

\end{enumerate}
\end{definition}
\begin{remark}
If we replace the test functions in Definition \ref{VSC_0} with functions from the local Sobolev space $W^{2,\tilde{p}}_{\mathrm{loc}}$ for some $\tilde{p} \in \left(\frac{n}{2}, \infty\right)$, and assume $f \in L^{\tilde{p}}(\Omega)$, then the corresponding notion of solution is called an \textbf{$L^{\tilde{p}}$-viscosity solution}. Moreover, these definitions coincide in the case when both $F$ and $f$ are continuous functions (see \cite{CCKS} for further details).
\end{remark}

Now, for convenience of notation, we define
$$
\mathcal{L}^{\pm}(u) \defeq \mathcal{P}^{\pm}_{\lambda,\Lambda}(D^2 u) \pm \sigma |Du|.
$$

Next, we define the class of ``all solutions to all elliptic equations''.
\begin{definition}
	We define the class $\overline{\mathcal{S}}\left(\lambda,\Lambda,\sigma, f\right)$ and $\underline{S}\left(\lambda,\Lambda,\sigma, f\right)$ to be the set of all continuous functions $u$ that satisfy $\mathcal{L}^{+}(u) \ge f$, respectively $\mathcal{L}^{-}(u) \le f$ in the viscosity sense. Furthermore, we define the following classes,
	$$
	\mathcal{S}\left(\lambda, \Lambda, \sigma,f\right) \defeq  \overline{\mathcal{S}}\left(\lambda, \Lambda, \sigma,f\right) \cap \underline{\mathcal{S}}\left(\lambda, \Lambda,\sigma, f\right)\,\,\text{and}\,\,
	\mathcal{S}^{\star}\left(\lambda, \Lambda,\sigma, f\right) \defeq  \overline{\mathcal{S}}\left(\lambda, \Lambda, \sigma,|f|\right) \cap \underline{\mathcal{S}}\left(\lambda, \Lambda,\sigma, -|f|\right).
	$$
When \(\sigma=0\), \(\mathcal{S}^{\star}(\lambda,\Lambda,0,f)\) is simply denoted by \(S^{\star}(\lambda,\Lambda,f)\) (respectively, by \(\underline{S}, \overline{S}, \mathcal{S}\)).
\end{definition}

For the study of the Hessian \(D^2u\) in the main results, we will use the properties of paraboloids touching the graph of the function \(u\), where $u\in C^{0}(\Omega)$. We define, for any open set $\mathcal{O}\subset \Omega$ and $\mathrm{M}>0$,
$$
\underline{G}_{\mathrm{M}}(u,\mathcal{O}) \defeq \left\{x_0 \in \mathcal{O} ; \exists \, \mathrm{P}_{\mathrm{M}} \,\,\, \textrm{concave paraboloid s. t.} \,\,\, \mathrm{P}_{\mathrm{M}}(x_0)=u(x_0), \,\, \mathrm{P}_{\mathrm{M}}(x) \le u(x)\,\, \forall \, x \in \mathcal{O}\right\}
$$
and
$$
\underline{A}_{\mathrm{M}}(u,\mathcal{O}) \defeq \mathcal{O} \setminus \underline{G}_{\mathrm{M}}(u,\mathcal{O}).
$$
Here, we understand a paraboloid \(P\) as a polynomial function of degree 2 of the following form 
$$
P_{\mathrm{M}}(x)=a+b\cdot x\pm\frac{\mathrm{M}}{2}|x|^{2}.
$$ When the sign of $P_{\mathrm{M}}$ is ``+'', we see that $P_{\mathrm{M}}$ is a convex function, and it is a concave function otherwise.

In a similar way, using concave paraboloids, we define the sets  $\overline{G}_{\mathrm{M}}(u,\mathcal{O})$ and  $\overline{A}_{\mathrm{M}}(u,\mathcal{O})$. Also define the sets
$$
\mathcal{G}_{\mathrm{M}}(u,\mathcal{O}) \defeq  \underline{G}_{\mathrm{M}}(u,\mathcal{O}) \cap \overline{G}_{\mathrm{M}}(u,\mathcal{O})\,\,\,\text{and}\,\,\,\mathcal{A}_{\mathrm{M}}(u,\mathcal{O}) \defeq \underline{A}_{\mathrm{M}}(u,\mathcal{O}) \cap \overline{A}_{\mathrm{M}}(u,\mathcal{O}).
$$
Furthermore, we define the following functions:
\begin{eqnarray*}
	\overline{\Theta}(u,\mathcal{O})(x) &\defeq& \inf\left\{\mathrm{M}>0 ; \, x \in \overline{G}_{\mathrm{M}}(u,\mathcal{O})\right\},\\
	\underline{\Theta}(u,\mathcal{O})(x)&\defeq& \inf\left\{\mathrm{M}>0 ; \, x \in \underline{G}_{\mathrm{M}}(u,\mathcal{O})\right\},\\
	\Theta(u,\mathcal{O})(x) &\defeq& \sup\left\{\underline{\Theta}(u,\mathcal{O})(x), \overline{\Theta}(u,\mathcal{O})(x)\right\}.
\end{eqnarray*}
For more details about such classes of solutions as well as the functions above that relate the tangent paraboloids to a continuous function we recommend \cite{CC} and \cite{CCKS}.

On the oblique boundary problem, for compactness and stability arguments, we will need the following ABP Maximum Principle (see \cite[Theorem 2.1]{LiZhang} for a proof).
\begin{lemma}[{\bf ABP Maximum Principle}]\label{ABP-fullversion}
Let $\Omega\subset \mathrm{B}_{1}$ and $u$ satisfy
\begin{equation*}
		\left\{
		\begin{array}{rclcl}
			u\in \mathcal{S}(\lambda,\Lambda,f) &\mbox{in}&   \Omega \\
			\beta\cdot Du+\gamma u=g  &\mbox{on}&  \Gamma.
		\end{array}
		\right.
	\end{equation*}
	Suppose that there exists $\varsigma\in \partial \mathrm{B}_{1}$ such that $\beta\cdot\varsigma\geq \mu_0$ and $\gamma\le 0$ in $\Gamma$. Then
\begin{eqnarray*}
		\|u\|_{L^{\infty}(\Omega)}\leq \|u\|_{L^{\infty}(\partial \Omega\setminus \Gamma)}+\mathrm{C}(n, \lambda, \Lambda, \mu_0)(\| g\|_{L^{\infty}(\Gamma)}+\| f\|_{L^{n}(\Omega)}).
	\end{eqnarray*}
\end{lemma}

We finalize this part with a stability tool for the oblique problems  (see for instance \cite[Theorem 3.8]{CCKS} and \cite[Proposition 2.1]{LiZhang} for a proof).

\begin{lemma}[{\bf Stability}]\label{Stability}
Let $F, F_k$ be $(\lambda, \Lambda, \sigma, \xi)-$elliptic operators. Assume $f \in L^{p}(\Omega)$, $f_k \in L^p(\Omega)$ and that $u_k \in C^0(\Omega\cup \Gamma)$ are $C^{2}-$viscosity sub-solutions (resp. super-solutions) of
\begin{equation*}
		\left \{
		\begin{array}{rcrcl}
			F_k(D^2 u_k,Du_{k},u_{k},x) & = & f_k(x) & \text{in} & \Omega\\
			\beta\cdot Du_{k}+\gamma_{k}u_{k} & = & g_{k}(x) & \text{on} & \Gamma.\\
		\end{array}
		\right.
	\end{equation*}
	Suppose that $u_k \to u$ locally uniformly in $\Omega\cup \Gamma$, \(\gamma_{k}\to \gamma\) and \(g_{k}\to g\) locally uniformly in \(\Gamma\) and that for $\mathrm{B}_r(x_0) \subset \Omega$ and $\varphi \in C^{2}(\mathrm{B}_r(x_0))$ we have
	\begin{equation*}
		\|(\hat{\psi}-\hat{\psi}_k)^+\|_{L^p(\mathrm{B}_r(x_0))} \to 0 \quad \left(\textrm{resp.} \,\,\, \|(\hat{\psi}-\hat{\psi}_k)^-\|_{L^p(\mathrm{B}_r(x_0))} \to 0 \right),
	\end{equation*}
	where $\hat{\psi}(x) \defeq F(D^2 \varphi,D\varphi,u,x)-f(x)$ and $\hat{\psi}_k(x) =  F_k(D^2 \varphi,D\varphi,u_{k},x)-f_k(x)$.  Then $u$ is a $C^{2}-$viscosity sub-solution (resp. super-solution) of
\begin{equation*}
		\left \{
		\begin{array}{rcrcl}
			F(D^2 u,Du,u,x) & = & f(x) & \text{in} & \Omega\\
			\beta\cdot Du+\gamma u& = & g(x) & \text{on} & \Gamma.\\
		\end{array}
		\right.
	\end{equation*}
\end{lemma}

\subsection{Some facts about weighted Lorentz spaces}

We will need some important properties of weights and weighted Lorentz spaces. For this goal, we list some well-known properties of weights and weighted Lorentz spaces. We begin with some basic properties on the weights which can be found in Chapter One of \cite{Turesson}.

\begin{lemma}\label{propriedadesdospesos}
Consider $\omega$ to be an $\mathfrak{A}_{s}$ weight for some $s\in(1,\infty)$. The following statements are valid:
\begin{enumerate}
\item[(a)]{(\bf Inclusion)} If $r\ge s$, then $\omega$ belongs to the class $\mathfrak{A}_{r}$ and $[\omega]_{r}\leq [\omega]_{s}$. 
\item[(b)] {\bf(Strong doubling)} There exist two constants $\mathrm{C}_{1}>0$ and $\varpi\in(0,1)$ depending only on $n$, $s$ and $[\omega]_{s}$ such that 
\begin{eqnarray*}
\frac{1}{[\omega]_{s}}\left(\frac{|\mathrm{U}|}{|\Omega|}\right)^{s}\leq \frac{\omega(\mathrm{U})}{\omega(\Omega)}\leq \mathrm{C}_{1}\left(\frac{|\mathrm{U}|}{|\Omega|}\right)^{\varpi}
\end{eqnarray*}
for every Lebesgue measurable set $\mathrm{U}\subset\Omega$.
\end{enumerate} 
\end{lemma}
As mentioned in the introduction, weighted Lorentz spaces are transition spaces, and under certain conditions, we can continuously embed them into some Lebesgue space. More precisely, we have by \cite[Lemma 2.10]{ZhangZhenglorentz} the following result:
\begin{lemma}\label{Incluaolorentzlebesgue}
Let $(p,q)\in(n,\infty)\times (0,\infty]$, $\omega$ be an $\mathfrak{A}_{\frac{p}{n}}$ weight and bounded measurable set $\mathrm{U}\subset \mathbb{R}^{n}$. If $f\in L^{p,q}_{\omega}(\mathrm{U})$, then for any $r\in[n,p)$, we have $f\in L^{r}(\mathrm{U})$ with the following estimate
\begin{eqnarray*}
\|f\|_{L^{r}(\mathrm{U})}\leq \mathrm{C}_{\sharp} \|f\|_{L^{p,q}_{\omega}(\mathrm{U})},
\end{eqnarray*}
where $\mathrm{C}_{\sharp}$ is a positive constant depending only on $n$, $p$, $r$, $[\omega]_{\frac{p}{n}}$, and $|\mathrm{U}|$. 
\end{lemma}
\subsubsection{Hardy-Littlewood Maximal operators and the Weighted Lorentz spaces}

Here, we will discuss in more detail the Hardy-Littlewood maximal operators and some related results on weighted Lorentz and Lebesgue spaces. 

\begin{definition}
For $f\in L^{1}_{\loc}(\mathbb{R}^{n})$, the centered Hardy-Littlewood maximal function  of $f$ is defined by
\begin{eqnarray*}
	\mathcal{M}(f)(x)=\sup_{r>0}\,\intav{B_{r}(x)}|f(y)|dy
\end{eqnarray*}
and the non-centered Hardy-Littlewood maximal function  of $f$ is defined by
\begin{eqnarray*}
\mathcal{M}^{*}(f)(x)=\sup_{\mathrm{B}}\,\intav{\mathrm{B}}|f(y)|dy,
\end{eqnarray*}
where the supremum is taken on all balls that contain \(x\).
\end{definition} 
In the context of weighted Lorentz  spaces, Mengesha and Phuc proved a version of classical Hardy-Littlewood-Wiener theorem (cf. \cite[Lemma 3.11]{Mengesha}) that we will use in the proof of Theorem \ref{T1}.
\begin{lemma}\label{Hardylpq}
Consider $\omega$ be an $\mathfrak{A}_{s}$ weight for $s\in(1,\infty)$. Then, for any $q\in(0,\infty]$ there exists a positive constant $\mathrm{C}$ depending only on $n$, $s$, $q$, and $[\omega]_{s}$ such that 
\begin{eqnarray*}
\|\mathcal{M}f\|_{L^{s,q}_{\omega}(\mathbb{R}^{n})}\leq \mathrm{C}\|f\|_{L^{s,q}_{\omega}(\mathbb{R}^{n})}
\end{eqnarray*}
for all $f\in L^{s,q}_{\omega}(\mathbb{R}^{n})$. Conversely, if inequality above holds for all $f\in L^{s,q}_{\omega}(\mathbb{R}^{n})$, then $\omega$ must  be an weight. 
\end{lemma} 
We know that the non-centered Hardy-Littlewood maximal operator \( \mathcal{M}^{*} \) is not continuous with respect to the \( L^1 \) space, precisely, if \( g \in L^1(\mathbb{R}^n) \), it does not necessarily follow that \( \mathcal{M}^{*}(g) \) belongs to \( L^1(\mathbb{R}^n) \) (cf. \cite[Chapter 3]{STEINSHAKARCHI}). However, on sets of finite measure, we can ensure that \( \mathcal{M}^{*}(g) \) belongs to \( L^p \) space for \( 0 < p < 1 \). This result is the content of the next theorem, which will be useful later in this manuscript.

\begin{theorem}[\bf Kolmogorov-type inequality]\label{Kolmogorov}
Let $f\in L^{1}(\mathbb{R}^{n})$ and $\theta\in (0,1)$. Then, for all measurable subset $\mathrm{E}\subset \mathbb{R}^{n}$ such that \(0<|\mathrm{E}|<\infty\) it holds that
\begin{eqnarray*}
\int_{\mathrm{E}}(\mathcal{M}^{*}(f)(x))^{\theta}dx\leq\frac{\mathrm{C}}{1-\theta}|\mathrm{E}|^{1-\theta}\|f\|_{L^{1}(\mathbb{R}^{n})}^{\theta},
\end{eqnarray*}
where $\mathrm{C}=\mathrm{C}(n,\theta)$ is a positive constant. In particular, if $f\in L^{1}(\mathbb{R}^{n})$, then  $\mathcal{M}^{*}(f)\in L^{\theta}(\mathrm{E})$ for all $\theta\in(0,1)$ and \(E\subset \mathbb{R}^{n}\) Lebesgue measurable set with \(0<|\mathrm{E}|<\infty\) and the following estimate holds
\begin{eqnarray*}
\|\mathcal{M}^{*}(f)\|_{L^{\theta}(\mathrm{E})}\leq \mathrm{C}'|\mathrm{E}|^{\frac{1}{\theta}-1}\|f\|_{L^{1}(\mathbb{R}^{n})},
\end{eqnarray*}
for $\mathrm{C}'=\mathrm{C}'(n,\theta)>0$.
\end{theorem}
\begin{proof}
Indeed, by the Layer-Cake Representation,
\begin{eqnarray*}
\int_{\mathrm{E}}(\mathcal{M}^{*}(f)(x))^{\theta}dx&=&\theta\int_{0}^{\infty}t^{\theta-1}|\{x\in \mathrm{E};\mathcal{M}^{*}(f)(x)>t\}|dt\\
&=&\theta\int_{0}^{|\mathrm{E}|^{-1}\|f\|_{L^{1}(\mathbb{R}^{n})}}t^{\theta-1}|\{x\in \mathrm{E};\mathcal{M}^{*}(f)(x)>t\}|dt\\
&+&\theta\int_{|\mathrm{E}|^{-1}\|f\|_{L^{1}(\mathbb{R}^{n})}}^{\infty}t^{\theta-1}|\{x\in \mathrm{E};\mathcal{M}^{*}(f)(x)>t\}|dt\\
&=:&I_{1}+I_{2}.
\end{eqnarray*}
Now, by \(\{x\in \mathrm{E};\mathcal{M}^{*}(f)(x)>t\}\subset \mathrm{E}\) it follows that
\begin{eqnarray}\label{est1kolmogorov}
I_{1}\leq \theta\int_{0}^{|\mathrm{E}|^{-1}\|f\|_{L^{1}(\mathbb{R}^{n})}}t^{\theta-1}|\mathrm{E}|\,dt.
\end{eqnarray}
On the other hand, by the weak type inequality for the Hardy-Littlewood operator (cf. \cite[Chapter 3]{STEINSHAKARCHI}) we have that
\begin{eqnarray}\label{est2kolmogorov}
I_{2}&\leq&\theta\int_{|\mathrm{E}|^{-1}\|f\|_{L^{1}(\mathbb{R}^{n})}}^{\infty}t^{\theta-1}\frac{3^{n}}{t}\|f\|_{L^{1}(\mathbb{R}^{n})}dt=3^{n}\theta\|f\|_{L^{1}(\mathbb{R}^{n})}\int_{|\mathrm{E}|^{-1}\|f\|_{L^{1}(\mathbb{R}^{n})}}^{\infty}t^{\theta-2}dt.
\end{eqnarray}
Hence, by the inequalities \eqref{est1kolmogorov} and \eqref{est2kolmogorov}, we conclude that
\begin{eqnarray*}
\int_{\mathrm{E}}(\mathcal{M}^{*}(f)(x))^{\theta}dx&\leq&|\mathrm{E}|^{1-\theta}\|f\|_{L^{1}(\mathbb{R}^{n})}^{\theta}+\\
&+&3^{n}\theta\|f\|_{L^{1}(\mathbb{R})^{n}}\lim_{\varepsilon\to \infty}\left(\frac{1}{1-\theta}\left(|\mathrm{E}|^{1-\theta}\|f\|^{\theta-1}_{L^{1}(\mathbb{R}^{n})}-\frac{1}{\varepsilon^{1-\theta}}\right)\right)\\
&=&|\mathrm{E}|^{1-\theta}\|f\|_{L^{1}(\mathbb{R}^{n})}^{\theta}+\frac{3^{n}\theta}{1-\theta}|\mathrm{E}|^{1-\theta}\|f\|_{L^{1}(\mathbb{R}^{n})}^{\theta}\\
&=&\frac{\mathrm{C}}{1-\theta}|\mathrm{E}|^{1-\theta}\|f\|_{L^{1}(\mathbb{R}^{n})}^{\theta},
\end{eqnarray*}
since  $\theta\in(0,1)$ and $\mathrm{C}=1-\theta+3^{n}\theta$. The last part of the theorem is a direct consequence of this estimate.
\end{proof}

Later, we will require a sufficient condition for the Hessian, in the distributional sense, to belong to weighted Lorentz spaces. This condition is ensured by the following lemma (see \cite[Lemma 2.2]{ZhangZhengmorrey} for the proof).

\begin{lemma}\label{caracterizationofhessian}
Let $(p,q)\in(1,\infty)\times (0,\infty]$ and $\omega\in \mathfrak{A}_{s}$  for some $s\in(1,\infty)$. Assume that $u\in C^{0}(\mathcal{O})$ for bounded domain $\mathrm{O}\subset \mathbb{R}^{n}$ and for $r>0$, define
\begin{eqnarray*}
\Theta(u,r)(x)= \Theta(u,B_{r}(x)\cap \mathcal{O})(x), \ x\in \mathcal{O}.
\end{eqnarray*}
If $\Theta(u,r)\in L^{p,q}_{\omega}(\mathcal{O})$, then the Hessian $D^2u$, in the distributional sense, belongs to $ L^{p,q}_{\omega}(\mathcal{O})$ with estimate
\begin{eqnarray}
\|D^{2}u\|_{L^{p,q}_{\omega}(\mathcal{O})}\leq \mathrm{C}(n)\|\Theta(u,r)\|_{L^{p,q}_{\omega}(\mathcal{O})}.
\end{eqnarray}
\end{lemma}
Finally, using the distribution function, we will need a characterization of weighted Lorentz spaces. For a proof of this result, see \cite[Proposition 2.14]{BR24}.
\begin{proposition}\label{P1}
Let $\omega$ be an $\mathfrak{A}_{s}$ weight for some $s\in(1,\infty)$, $h: \mathcal{O} \to \R$ be a non-negative measurable function in a bounded domain $\mathrm{U}\subset \mathbb{R}^{n}$. Let $\eta>0$ and $\mathrm{M} >1$ constants. Then, 
	$$
	h \in L^{p,q}_{\omega}(\mathrm{U}) \Longleftrightarrow  \sum_{j=1}^{\infty} \mathrm{M}^{qj} \omega(\{x\in \mathrm{U}; h(x)>\eta \mathrm{M}^{j}\})^{\frac{q}{p}}\defeq S< \infty
	$$
	for every $p,q\in(0,\infty)$ and 
	\begin{eqnarray}\label{characterization1} 
		\mathrm{C}^{-1}S\le \|h\|_{L^{p,q}_{\omega}(\mathrm{U})}^{q} \le \mathrm{C}(\omega(\mathrm{U})^{\frac{q}{p}}+S),
	\end{eqnarray}
	where $\mathrm{C}=\mathrm{C}(q,\eta, \mathrm{M})$ is a positive constant. Moreover, for $p\in(0,\infty)$ and $q=\infty$ we have
	\begin{eqnarray*}
		\overline{\mathrm{C}}^{-1}\mathrm{T}\leq \|h\|_{L^{p,\infty}_{\omega}(\mathrm{U})}\leq \overline{\mathrm{C}}(\omega(\mathrm{U})^{\frac{1}{p}}+\mathrm{T}),
	\end{eqnarray*}
	where $\overline{\mathrm{C}}=\overline{\mathrm{C}}(\eta, \mathrm{M})$ is a positive constant and 
	\begin{eqnarray}\label{characterization2}
		\mathrm{T}=\sup_{j\in\mathbb{N}}\mathrm{M}^{j}\omega(\{x\in \mathrm{U}; h(x)>\eta \mathrm{M}^{j}\})^{\frac{1}{p}}.
	\end{eqnarray} 
\end{proposition}

\section{Decay in the measures of the sets \(\mathcal{A}_{t}\)}\label{section3}

This section is dedicated to the study of the measure of the sets \(\mathcal{A}_{t}\), whether in terms of the Lebesgue measure or even the measure \(\omega\).
To obtain high-order estimates for fully nonlinear elliptic models, Caffarelli, in his seminal work \cite{Caff1}, observed that one must have optimal measure control of the sets \(\mathcal{A}_{t}\), which, roughly speaking, are the regions where the Hessian \(D^2 u\) behaves poorly. This was ensured via the perturbative method and under the assumption of good estimates for operators with frozen coefficients. From this perspective, taking into account the heuristic on the approximation of ellipticity coefficients, we obtain a compactness tool when the ellipticity coefficients become close to each other.

\begin{lemma}[{\bf Approximation Lemma}] \label{Approx}
Suppose that the hypotheses {\bf(A1)}-{\bf(A3)} are in force. Then, given any $\epsilon>0$ there exists a positive constant $\eta=\eta(n, \mu_0, p, \lambda, \Lambda) $ such that, if
$$
\max\left\{\|\Psi_{F}\Vert_{L^{p}(\mathrm{B}^{+}_{14\sqrt{n}})},\,\|f\|_{L^{p}(\mathrm{B}^+_{14\sqrt{n}})},\frac{\Lambda}{\lambda} -1 \right\} \le \eta,
$$
then any two $L^p$-viscosity solutions $u$ (normalized\footnote{The function $u$ is said to be \textit{normalized} if $\|u\|_{L^{\infty}(\mathrm{B}^{+}_{14\sqrt{n}}))}\le 1$.}) and $\mathfrak{h}$ of
$$
\left\{
\begin{array}{rclcl}
	F(D^2u,x) &=& f(x)& \mbox{in} & \mathrm{B}^{+}_{14\sqrt{n}} \\
	\mathfrak{B}(Du,u,x)&=& g(x) & \mbox{on} &  \mathrm{T}_{14\sqrt{n}}\\
\end{array}
\right.
$$
and
$$
\left\{
\begin{array}{rclcl}
\Delta\mathfrak{h} &=& 0& \mbox{in} & \mathrm{B}^{+}_{13\sqrt{n}}\\
\mathfrak{B}(D\mathfrak{h},\mathfrak{h},x) &=& g(x) & \mbox{on} & \mathrm{T}_{13\sqrt{n}}\\
\mathfrak{h}(x) &=& u(x) &\mbox{on}& \partial \mathrm{B}^{+}_{13\sqrt{n}}\setminus\mathrm{T}_{13\sqrt{n}}\\
\end{array}
\right.
$$
satisfy
$$
\|u-\mathfrak{h}\|_{L^{\infty}(\mathrm{B}^{+}_{13\sqrt{n}})} \le \epsilon.
$$
\end{lemma}
\begin{proof}
We prove this lemma by a contradiction argument. So, let us assume that the claim is not satisfied. Then, there exists $\epsilon_0>0$ and sequence of functions $(F_{k})_{k \in \mathbb{N}}$, $(u_{k})_{k \in \mathbb{N}}$,  $(f_k)_{k \in \mathbb{N}}$,  $\{g_k\}_{k \in \mathbb{N}}$, $(\mathfrak{h}_k)_{k \in \mathbb{N}}$ and \((\Lambda_{k})_{k\in\mathbb{N}}\) linked through
$$
\left\{
\begin{array}{rclcl}
F_{k}(D^2u_{k},x) &=& f_{k}(x)& \mbox{in} & \mathrm{B}^{+}_{14\sqrt{n}} \\
\mathfrak{B}(Du_{k},u_{k},x)&=& g_{k}(x) & \mbox{on} &  \mathrm{T}_{14\sqrt{n}}\\
\end{array}
\right.
$$
and
$$
\left\{
\begin{array}{rclcl}
\Delta\mathfrak{h}_{k} &=& 0& \mbox{in} & \mathrm{B}^{+}_{13\sqrt{n}}\\
\mathfrak{B}(D\mathfrak{h}_{k},\mathfrak{h}_{k},x) &=& g_{k}(x) & \mbox{on} & \mathrm{T}_{13\sqrt{n}}\\
\mathfrak{h}_{k}(x) &=& u_{k}(x) &\mbox{on}& \partial \mathrm{B}^{+}_{13\sqrt{n}}\setminus\mathrm{T}_{13\sqrt{n}},\\
\end{array}
\right.
$$
where 
\begin{eqnarray}\label{conddepeq}
\max\left\{\|\Psi_{F_{k}}\Vert_{L^{p}(\mathrm{B}^{+}_{14\sqrt{n}})},\,\|f_{k}\|_{L^{p}(\mathrm{B}^+_{14\sqrt{n}})},\frac{\Lambda_{k}}{\lambda} -1 \right\} \le \frac{1}{k}.
\end{eqnarray}
However,
\begin{equation} \label{1}
\|u_k-\mathfrak{h}_k\|_{L^{\infty}(\mathrm{B}^{+}_{13\sqrt{n}})} > \epsilon_0.
\end{equation}
By the Regularity Theory for oblique problems (cf. \cite[Theorem 1.1]{LiZhang}) we have \(u_{k}\in C^{0,\alpha^{\prime}}(\overline{\mathrm{B}^{+}_{13\sqrt{n}}})\) for some $\alpha^{\prime} = \alpha^{\prime}(n,\lambda,\Lambda, \mu_0)$ and
\begin{equation} \label{4.6}
\|u_k\|_{C^{0, \alpha^{\prime}}(\overline{\mathrm{B}^{+}_{13\sqrt{n}}})}\le \mathrm{C}(n,\lambda,\Lambda,\mu_0).
\end{equation}
In this case, the sequence \((u_{k})_{k\in\mathbb{N}}\) is bounded and equicontinuous in \(\overline{\mathrm{B}^{+}_{13\sqrt{n}}}\). Hence, according to Arzel\`{a}-Ascoli's compactness criterium, there exist functions $u_{\infty} \in C^{0,\alpha}(\overline{\mathrm{B}^{+}_{13\sqrt{n}}})$, $g_{\infty} \in C^0(\mathrm{T}_{13\sqrt{n}})$ and subsequences such that $u_{k_j}$ converges locally uniformly to \(u_{\infty}\) in \(\mathrm{B}^{+}_{13\sqrt{n}}\)  and \(g_{k_{j}}\to g_{\infty}\). 	

On the other hand, by the condition \eqref{conddepeq}, in particular, we have that \(\Lambda_{k}\leq\left(1+\frac{1}{k}\right)\lambda\leq 2\lambda\) which implies that \(F_{k}\) is a \((\lambda,2\lambda)\)-elliptic operator. Moreover, we have that \(\Lambda_k\to \lambda\) as \(k\to \infty\). Thus, by $F_{k}(\cdot, 0) \to \lambda \operatorname*{tr}(\cdot)$ uniformly in compact sets of $ \text{Sym}(n)$ and for every $\varphi \in C^2(\overline{\mathrm{B}_r(x_{0})})$ such that \(\mathrm{B}_{r}(x_{0})\subset\mathrm{B}^{+}_{13\sqrt{n}}\),
\begin{eqnarray*}
|F_{k_j}(D^2 \varphi, x) - f_{k_j}(x) -\lambda\operatorname*{tr}(D^2 \varphi)| &\le& |F_{k_j}(D^2 \varphi, x) - F_{k_j}(D^2 \varphi, 0)|+|f_{k_{j}}(x)|\\
&+& |F_{k_j}(D^2 \varphi,0)-\lambda \operatorname*{tr}(D^2 \varphi)|\\
&+&\Psi_{F_{k_{j}}}(x)(1+\|D^{2}\varphi\|)+|f_{k_{j}}(x)|\\
&+&|F_{k_j}(D^2 \varphi,0)-\lambda \operatorname*{tr}(D^2 \varphi)|,
\end{eqnarray*}
then
$$
\lim_{k \to +\infty}  \| F_{k_j}(D^2 \varphi,  x) - f_{k_j}(x) - \lambda\operatorname*{tr}(D^2 \varphi)  \|_{L^p(\mathrm{B}_r(x_0))}=0.
$$
Therefore, the Stability Lemma \ref{Stability} ensures that $u_{\infty}$ satisfies
$$
\left\{
\begin{array}{rclcl}
\Delta u_{\infty} &=& 0  & \mbox{in} &  \mathrm{B}^{+}_{13\sqrt{n}}\\
\mathfrak{B}(Du_{\infty},u_{\infty},x)&=& g_{\infty}(x)  & \mbox{on} & \mathrm{T}_{13\sqrt{n}}
\end{array}
\right.
$$
in the viscosity sense. Now, we consider $v_{k_{j}} \defeq u_{\infty} - \mathfrak{h}_{k_j}$ for each $k$. Then, $v_{k_j}$ satisfies
$$
\left\{
\begin{array}{rclcl}
\Delta v_{k_j} &=&  0    & \mbox{in} &  \mathrm{B}^{+}_{13\sqrt{n}}\\
\mathfrak{B}(Dv_{k_{j}},v_{k_{j}},x) &=& g_{\infty}(x)-g_{k_j}(x)  & \mbox{on} & \mathrm{T}_{13\sqrt{n}}\\
v_{k_j}(x) &=& u_{\infty}(x) - u_{k_j}(x) &\mbox{on}& \partial \mathrm{B}^{+}_{13\sqrt{n}}\setminus\mathrm{T}_{13\sqrt{n}}.
\end{array}
\right.
$$
Now, we can invoke the ABP Lemma \ref{ABP-fullversion} to conclude that
\begin{eqnarray*}
\|v_{k_j}\|_{L^{\infty}(\mathrm{B}^{+}_{13\sqrt{n}})} &\le& \|u_{\infty} - u_{k_j}\|_{L^{\infty}(\partial \mathrm{B}^{+}_{13\sqrt{n}}\setminus\mathrm{T}_{13\sqrt{n}})} +\\
&+& \mathrm{C}(n,\mu_0) \|g_{\infty} - g_{k_j}\|_{L^{\infty}(\mathrm{T}_{13\sqrt{n}})}\to 0 \quad \text{as}\,\,\, j \to +\infty,
\end{eqnarray*}
that is, $v_{k_j}\to 0$, which implies that $\mathfrak{h}_{k_j}$ converges uniformly to $u_{\infty}$ in $\mathrm{B}^{+}_{13\sqrt{n}}$. This contradicts \eqref{1} for $j \gg 1$.
\end{proof}

We present only a few key elements involved in the proof of Theorem \ref{T1}, although these results are well-known in the literature. It is important to note that this \textit{a priori} estimate does not rely on additional assumptions about the operator \(F\), it follows solely from uniform ellipticity and the integrability of the source term. Therefore, the proof is omitted here. For further details, refer to \cite[Lemma 7.8]{CC} and \cite[Lemma 2.7]{Winter}.

\begin{proposition}[{\bf Power Decay on the boundary}]\label{Prop2.12}
	Let $u\in \mathcal{S}(\lambda,\Lambda,f)$ in $\mathrm{B}^{+}_{12\sqrt{n}}\subset \Omega\subset\mathbb{R}^{n}_{+}$, $u\in C^0(\Omega)$ and $\Vert u\Vert_{L^{\infty}(\Omega)}\leq 1$. Then, there exist universal constants $\mathrm{C}>0$ and $\mu>0$ such that $\Vert f\Vert_{L^{n}(\mathrm{B}^{+}_{12\sqrt{n}})}\le 1$ implies
	$$
	\left|\mathcal{A}_t(u,\Omega) \cap \left(\mathcal{Q}^{n-1}_1 \times (0,1) + x_0\right)\right| \le \mathrm{C}t^{-\mu}
	$$
	for any $x_0 \in \mathrm{B}_{9\sqrt{n}} \cap \overline{\mathbb{R}^n_+}$ and $t>1$.
\end{proposition}
In other words, Proposition \ref{Prop2.12} provides key information about the measure of \(\mathcal{G}_{\mathrm{M}}(u,\Omega) \cap \left((\mathcal{Q}^{n-1}_1 \times (0,1)) + x_0\right)\), provided that  
$$  
\mathcal{G}_1(u,\Omega) \cap \left((\mathcal{Q}^{n-1}_2 \times (0,2)) + x_0\right) \neq \emptyset.  
$$  
Now, we will translate this information to the oblique problem. Specifically, we have the following result:
\begin{proposition}\label{Prop.4.6}
Suppose that hypotheses {\bf(A1)}-{\bf(A3)} are in force. Let $\mathrm{B}^{+}_{14 \sqrt{n}} \subset \Omega \subset \mathbb{R}^n_+$ and $u$ be a viscosity solution of
$$
\left\{
\begin{array}{rclcl}
F(D^2u,x) &=& f(x) & \mbox{in} & \mathrm{B}^+_{14\sqrt{n}}\\
\mathfrak{B}(x,u,Du)&=& g(x) & \mbox{on} & \mathrm{T}_{14 \sqrt{n}}.
\end{array}
\right.
$$
There exists a universal constant \(\eta > 0\) such that if  
\[
\max \left\{ \|\Psi_{F}\|_{L^{p}(\mathrm{B}^{+}_{14\sqrt{n}})},\|f\|_{L^n(\mathrm{B}^+_{14\sqrt{n}})}, \,\,\frac{\Lambda}{\lambda}-1 \right\} \le \eta,  
\]  
then the assertion holds. Suppose that for some \(\tilde{x}_0 \in \mathrm{B}_{9\sqrt{n}} \cap \{x_n \geq 0\}\), the following holds:  
$$
\mathcal{G}_1(u,\Omega) \cap \left((\mathcal{Q}^{n-1}_2 \times (0,2)) + \tilde{x}_0\right) \not= \emptyset.
$$
Then,
$$
\left|\mathcal{G}_{\mathrm{M}}(u;\Omega) \cap  \left((\mathcal{Q}^{n-1}_1 \times (0,1)) + x_0\right)\right| \ge 1-\epsilon_0,
$$
where $x_0 \in \mathrm{B}_{9 \sqrt{n}} \cap \{x_n \ge 0\}$, $\mathrm{M}>1$ depends only on $n$, $\lambda$, $\Lambda$, $\mu_0$, $\alpha$, $\|\gamma\|_{C^{1,\alpha}(\overline{\mathrm{T}_{14 \sqrt{n}}})}$ and $\|\beta\|_{C^{1,\alpha}(\overline{\mathrm{T}_{14 \sqrt{n}}})}$, and $\epsilon_0 \in (0,1)$.
\end{proposition}

\begin{proof}
Consider $x_1 \in \mathcal{G}_1(u,\Omega) \cap  \left(\mathcal{Q}^{n-1}_2 \times (0,2) + \tilde{x}_0\right) $. Then, there exist paraboloids with an opening $t=1$ touching $u$ at $x_1$ from above and below, this is,
$$
-\frac{1}{2}|x-x_1|^2 \le u(x)-\ell(x) \le \frac{1}{2}|x-x_1|^2
$$
for $x \in \Omega$ and an affine function $\ell$.
	
Now, we set
$$
w(x) = \frac{u(x)-\ell(x)}{\mathrm{C}_{\ast}},
$$
where $\mathrm{C}_{\star}$ is a positive dimensional constant selected (large enough) so that $ \|w\|_{L^{\infty}(\mathrm{B}^+_{14\sqrt{n}})} \le 1$ and
$$
-|x|^2 \le w(x) \le |x|^2 \quad \text{in} \quad \Omega \setminus \mathrm{B}^{+}_{12\sqrt{n}}.
$$
Now, we note that $w$ is a normalized viscosity solution to
$$
\left\{
\begin{array}{rclcl}
\tilde{F}(D^2w,x) &=& \tilde{f}(x)& \mbox{in} & \mathrm{B}^+_{14\sqrt{n}}\\
\mathfrak{B}(Dw,w,x)&=&\frac{1}{\mathrm{C}_{\star}}[g(x)-\mathfrak{B}(D\ell,\ell,x)]& \mbox{on} & \mathrm{T}_{14 \sqrt{n}},
\end{array}
\right.
$$
where
$$
\tilde{F}(\mathrm{X},x) \defeq \frac{1}{\mathrm{C}_{\star}}F(\mathrm{C}_{\star} \mathrm{X},x)  \quad \text{and} \quad \tilde{f}(x) \defeq \frac{1}{\mathrm{C}_{\star}} f(x).
$$
Note that \(\tilde{F}\) is a \(\lambda,\Lambda\)-elliptic operator and \(\Psi_{\tilde{F}}\leq \Psi_{F}\). Next, we consider $\mathfrak{h}$ the function $\epsilon$-close to $w$ in \(L^{\infty}\)-norm, coming from Lemma \ref{Approx}. Specifically, let $\mathfrak{h} \in C^{2,\alpha}(\overline{\mathrm{B}^+_{12\sqrt{n}}}) \cap C^0(\overline{\mathrm{B}^{+}_{13\sqrt{n}}})$, by the regularity theory (cf. \cite[Theorem 1.3]{LiZhang}), be solution to
$$
\left\{
\begin{array}{rclcl}
\Delta \mathfrak{h} &=& 0 & \mbox{in} & \mathrm{B}^+_{13\sqrt{n}}\\
\mathfrak{B}(D\mathfrak{h},\mathfrak{h},x) &=&\frac{1}{\mathrm{C}_{\star}}[g(x)-\mathfrak{B}(D\ell(x),\ell(x),x)]& \mbox{on} & \mathrm{T}_{13\sqrt{n}}
\end{array}
\right.
$$
such that
$$
\|w-\mathfrak{h}\|_{L^{\infty}(\mathrm{B}^+_{13\sqrt{n}})} \le \epsilon<1,
$$
where \(\epsilon>0\) will be chosen \textit{a posteriori}. With this choice, the constant \(\eta\) is well defined.
Notice that $\beta \cdot D \ell \in C^{1,\alpha}(\overline{\mathrm{T}_{14 \sqrt{n}}})$ since $\beta \in C^{1,\alpha}(\overline{\mathrm{T}_{14\sqrt{n}}})$ and $D \ell$ is a constant vector field. Furthermore,
\[
\|\mathfrak{B}(D\ell,\ell,x)\|_{L^{\infty}(\mathrm{T}_{13\sqrt{n}})}\leq \mathrm{C}(n,\alpha)(|D\ell|+\|\gamma\|_{L^{\infty}(\mathrm{T}_{13\sqrt{n}})}).
\]
Thus, by the A.B.P. Maximum Principle (Lemma \ref{ABP-fullversion}), we have
\begin{eqnarray*}
\|\mathfrak{h}\|_{L^{\infty}(\mathrm{B}^+_{13\sqrt{n}})} &\le& \| v\|_{L^{\infty}(\partial \mathrm{B}^{+}_{13\sqrt{n}}\setminus \mathrm{T}_{13\sqrt{n}})}+\frac{\mathrm{C}}{\mathrm{C}_{\star}}\left[\|g\|_{L^{\infty}(\overline{\mathrm{T}_{13\sqrt{n}}})}+|D\ell|+\Vert \gamma\Vert_{L^{\infty}(\overline{\mathrm{T}_{13\sqrt{n}}})}\right]\\
&\le& \mathrm{C}(n,\Vert\ell\Vert_{L^{\infty}(\overline{\mathrm{T}_{14\sqrt{n}}})},\Vert \gamma\Vert_{C^{1,\alpha}(\overline{\mathrm{T}_{14 \sqrt{n}}})},\|g\|_{C^{1,\alpha}(\overline{\mathrm{T}_{14\sqrt{n}}})})\\
&\defeq &\widetilde{\mathrm{C}}.
\end{eqnarray*}
As \(w\in C^{2,\alpha}(\overline{\mathrm{B}^+_{12\sqrt{n}}})\), we have that
$$
\|\mathfrak{h}\|_{C^{2,\alpha}(\overline{\mathrm{B}^+_{12\sqrt{n}}})} \leq \mathrm{C}\Longrightarrow 	\mathcal{A}_{\mathrm{N}}\left(\mathfrak{h},\mathrm{B}^{+}_{12\sqrt{n}}\right) \cap \left((\mathcal{Q}^{n-1}_1 \times (0,1)) + x_0\right)=\emptyset
$$
for some $\mathrm{N}=\mathrm{N}(\widetilde{C})>1$, and we extend $\mathfrak{h} \Big|_{\mathrm{B}^+_{12\sqrt{n}}}$  outside $\mathrm{B}^{+}_{12\sqrt{n}}$ such that $\mathfrak{h}=w$ outside $\mathrm{B}^+_{13\sqrt{n}}$ and $\| w-\mathfrak{h}\|_{L^{\infty}(\Omega)} = \|w-\mathfrak{h}\|_{L^{\infty}(\mathrm{B}^+_{12\sqrt{n}})}$. For this reason,
$$
\|w-\mathfrak{h}\|_{L^{\infty}(\Omega)} \le \overline{\mathrm{C}}(\widetilde{\mathrm{C}})
$$
and 	
$$
-(\overline{\mathrm{C}}+|x|^2) \le \mathfrak{h}(x) \le \overline{\mathrm{C}}+|x|^2 \quad \text{in} \quad  \Omega \setminus \mathrm{B}^+_{12\sqrt{n}}.
$$
Therefore, there exists $\mathrm{M}_0 = \mathrm{M}_0(\tilde{\mathrm{C}})\ge \mathrm{N}>1$, for which
$$
\mathcal{A}_{\mathrm{M}_0}(\mathfrak{h},\Omega) \cap \left((\mathcal{Q}^{n-1}_1 \times (0,1)) + x_0\right)=\emptyset.
$$
Hence,
\begin{equation} \label{Sub}
\left( \mathcal{Q}^{n-1}_1 \times (0,1) + x_0 \right) \subset \mathcal{G}_{\mathrm{M}_0}(\mathfrak{h},\Omega).
\end{equation}
Now, defining the following auxiliary function
$$
v(x) \defeq \frac{1}{2\mathrm{C}\hat{\delta}}(w-\mathfrak{h})(x),
$$
we have that $v$ fulfills the assumptions of Proposition \ref{Prop2.12}. Thus, we obtain for $t>1$ the following
$$
\left|\mathcal{A}_t(v,\Omega) \cap \left((\mathcal{Q}^{n-1}_1 \times (0,1)) + x_0\right)\right| \le \mathrm{C}t^{-\mu} \quad (\text{for a} \,\,\,\mu\,\,\, \text{universal}).
$$
By using $\mathcal{A}_{2\mathrm{M}_0}(u) \subset \mathcal{A}_{\mathrm{M}_0}(v) \cup \mathcal{A}_{\mathrm{M}_0}(\mathfrak{h})$ and \eqref{Sub} we conclude that
$$
\left|\mathcal{G}_{2\mathrm{M}_0}(w-\mathfrak{h},\Omega) \cap \left((\mathcal{Q}^{n-1}_1 \times (0,1)) + x_0\right)\right| \ge 1-\mathrm{C} \epsilon^{-\mu}.
$$
Finally, we conclude that
$$
\left|\mathcal{G}_{2\mathrm{M}_0}(w,\Omega) \cap \left((\mathcal{Q}^{n-1}_1 \times (0,1)) + x_0\right)\right| \ge 1-\mathrm{C} \epsilon^{-\mu}.
$$
The proof is completed by choosing $\epsilon\ll 1$ in an appropriate manner and by setting $\mathrm{M} \equiv 2\mathrm{M}_0$.
\end{proof}
Following the same argument as in \cite[Lemma 3.6]{Bessa}, we can establish a discrete decay estimate for the Lebesgue measure of the sets $\mathcal{A}_{M}$. We therefore omit the proof.

\begin{lemma} \label{lemma4.8}
Given $\epsilon_0  \in (0, 1)$ and let $u$ be a normalized viscosity solution to
$$
\left\{
\begin{array}{rclcl}
F(D^2u,x) &=& f(x) & \mbox{in} & \mathrm{B}^+_{14\sqrt{n}}\\
\mathfrak{B}(Du,u,x)&=& g(x) & \mbox{on} & \mathrm{T}_{14 \sqrt{n}}.
\end{array}
\right.
$$
Suppose that {\bf(A1)}-{\bf(A3)} are valid and that $f$ is extended by zero outside $\mathrm{B}^+_{14\sqrt{n}}$. Moreover, assume that
$$
\max \left\{\|\Psi_{F}\|_{L^{p}(\mathrm{B}^{+}_{14\sqrt{n}})},\|f\|_{L^n(\mathrm{B}_{14 \sqrt{n}})},\frac{\Lambda}{\lambda}-1 \right\} \le \eta
$$
for some $\eta>0$ depending only on $n$, $\epsilon_0$, $\lambda$, $\Lambda$, $\mu_0$, and $\alpha$. Then, for $k \in \mathbb{N}$ we define
\begin{eqnarray*}
\mathcal{A}^{k} & \defeq & \mathcal{A}_{\mathrm{M}^{k+1}}(u, \mathrm{B}^+_{14 \sqrt{n}}) \cap \left(\mathcal{Q}^{n-1}_1 \times (0,1)\right)\\
\mathcal{B}^{k} &\defeq & \left(\mathcal{A}_{\mathrm{M}^k}(u, \mathrm{B}^+_{14\sqrt{n}}) \cap \left(\mathcal{Q}^{n-1}_1 \times (0,1)\right)\right)\cup \left\{x \in \mathcal{Q}^{n-1}_1 \times (0,1); \mathcal{M}(f^n) \ge (\mathrm{C}_0\mathrm{M}^k)^n \right\},
\end{eqnarray*}
where $\mathrm{M} = \mathrm{M}(n, \mathrm{C}_0)>1$. Then,
$$
|\mathcal{A}^{k}| \le \epsilon_0(n, \epsilon, \lambda, \Lambda)|\mathcal{B}^{k}|.
$$
\end{lemma}

With the strong doubling property (cf. Lemma \ref{propriedadesdospesos}), we are able to gain the decay of the sets \(\mathcal{A}_{t}\) in the measure \(\omega\). Mathematically, we have the following corollary.
\begin{corollary}\label{corolariodecaimento}
Under the same conditions of Lemma \ref{lemma4.8} and assuming  that $\omega\in \mathfrak{A}_{p}$ for some $1<p<\infty$, fix $\epsilon_{0}\in(0,1)$. We have that
\begin{eqnarray*}
\omega\left(\mathcal{A}^{k}\right)\leq \epsilon_{0}^{k}\omega(\mathcal{A}^{0})+\sum_{i=1}^{k-1}\epsilon_{0}^{k-i}\omega(\mathcal{B}^{i}).
	\end{eqnarray*}
\end{corollary}
\begin{proof}
We define the constant \(\epsilon_0\) as the constant
$\tilde{\epsilon}_{0}=\left(\frac{\epsilon_{0}}{\mathrm{C}_{1}}\right)^{\frac{ 1}{\varpi}}$, where $\varpi$ and $\mathrm{C}_{1}$ are the constants of Lemma \ref{propriedadesdospesos}, we obtain the following estimate
\begin{eqnarray*}
|\mathcal{A}^{k+1}|\leq \tilde{\epsilon_{0}}|\mathcal{A}^{k}\cup \mathcal{B}^{k}|.
\end{eqnarray*}
Consequently by strong doubling (item (c) from Lemma \ref{propriedadesdospesos}) we obtain that
\begin{eqnarray*}
\omega(\mathcal{A}^{k+1})\leq \mathrm{C}_{1}\left( \frac{|\mathcal{A}^{k+1}|}{|\mathcal{A}^{k}\cup \mathcal{B}^{k}|}\right)^{\varpi}\omega(\mathcal{A}^{k}\cup \mathcal{B}^{k})= \epsilon_{0}\omega(\mathcal{A}^{k}\cup \mathcal{B}^{k})\le \epsilon_{0}\omega(\mathcal{A}^{k})+\epsilon_{0}\omega(\mathcal{B}^{k}), \forall k\geq 0.
\end{eqnarray*}
By iterating over these estimates, it follows the desired.
\end{proof}

\section{Weighed Lorentz estimates: Proof of Theorem \ref{T1}} \label{section4}

In this part, we present a proof of Theorem \ref{T1}. To this end, we will use the measure decay of the sets \(\mathcal{A}_{t}\) to initially study the regularity of the flat problem
\begin{equation} \label{equation1}
\left\{
\begin{array}{rclcl}
F(D^2u,x) &=& f(x) & \mbox{in} & \mathrm{B}^+_1\\
\mathfrak{B}(Du,u,x)&=& g(x) & \mbox{on} & \mathrm{T}_1
\end{array}
\right.
\end{equation}
in context of \(C^{0}\)-viscosity solutions. Specifically, we have the following result.
\begin{proposition}\label{T-flat}
Assume the hypotheses {\bf(A1)}-{\bf(A3)} are valid. Let $u$ be a normalized $C^{0}$-viscosity solution to \eqref{equation1}. There exists a universal constant \(\eta_{0}>0\) such that, if
\begin{eqnarray*}
	\left(\intav{\mathrm{B}_r(x_0) \cap \mathrm{B}^+_1}\Psi_{F}(x,x_{0})^{p}dx\right)^{\frac{1}{p}}\leq \eta_{0}
\end{eqnarray*}
for \(x_{0}\in \mathrm{B}^{+}_{1}\cup\mathrm{T}_{1}\) and \(r>0\) and

\[
\frac{\Lambda}{\lambda}-1\leq \eta_{0},
\]
then $D^{2}u \in L^{p,q}_{\omega}\left(\mathrm{B}^+_{\frac{1}{2}}\right)$ and
$$
\|D^{2}u\|_{L^{p,q}_{\omega}\left(\mathrm{B}^+_{\frac{1}{2}}\right)} \le \mathrm{C}\left( \|u\|_{L^{\infty}(\mathrm{B}^+_1)} + \|f\|_{L^{p,q}_{\omega}(\mathrm{B}^+_1)}+\Vert g\Vert_{C^{1,\alpha}(\overline{\mathrm{T}_{1}})}\right),
$$
where $\mathrm{C}=\mathrm{C}(n,\lambda,\Lambda,p,q,[\omega]_{\frac{p}{n}}, \Vert \beta\Vert_{C^{1,\alpha}(\overline{\mathrm{T}_{1}})}, \Vert \gamma\Vert_{C^{1,\alpha}(\overline{\mathrm{T}_{1}})}, \alpha,\mu_{0})>0$.
\end{proposition}

\begin{proof}
The idea of the result is to obtain local estimates on the boundary and in the interior to achieve the desired outcome. First, we fix $x_0 \in  \mathrm{T}_{\frac{1}{2}}$. Now,  we choose $0 < \rho < \frac{1-|x_0|}{14\sqrt{n}}$ and define the following constant
$$
\tau \defeq \frac{\tilde{\epsilon} \rho}{\tilde{\epsilon} \rho^{-1} \|u\|_{L^{\infty}(\mathrm{B}^+_{14\rho\sqrt{n}}(x_0))}  + \mathrm{C}_{\sharp}\|f\|_{L^{p,q}_{\omega}(\mathrm{B}^+_{14\rho\sqrt{n}}(x_0))}+\tilde{\epsilon} \rho^{-1}\Vert g\Vert_{C^{1,\alpha}(\overline{\mathrm{T}_{14\rho\sqrt{n}}(x_{0})})}},
$$
where the constant $\tilde{\epsilon}>0$ is the constant  of the Lemma \ref{corolariodecaimento} for $\epsilon_{0}>0$ which will be determined \textit{a posteriori} and $\mathrm{C}_{\sharp}>0$ is the universal constant of the Lemma \ref{Incluaolorentzlebesgue}. It is possible to check that the function $v(x) \defeq \frac{\tau}{\rho^{2}}u(x_0+\rho x)$, $x\in \mathrm{B}^{+}_{14\sqrt{n}}\cup \mathrm{T}_{14\sqrt{n}}$ is a normalized viscosity solution to
$$
\left\{
\begin{array}{rclcl}
\tilde{F}(D^2 v,x) &=& \tilde{f}(x) & \mbox{in} & \mathrm{B}^+_{14\sqrt{n}}\\
\tilde{\mathfrak{B}}(Dv,v,x)
&=&\tilde{g}(x)  & \mbox{on} & \mathrm{T}_{14\sqrt{n}},
\end{array}
\right.
$$
where 
$$
\left\{
\begin{array}{rcl}
\tilde{F}(\mathrm{X}, x) &\defeq& \tau F\left(\frac{1}{\tau} \mathrm{X},x_{0}+\rho x\right) \\
\tilde{f}(x) &\defeq& \tau f(x_0+\rho x)\\
\tilde{\mathfrak{B}}(\zeta,s,x) &\defeq& \tilde{\beta}(x)\cdot\zeta+\tilde{\gamma}(x)s\\
\tilde{\beta}(x) &\defeq&  \beta(x_0+\rho x)\\
\tilde{\gamma}(x) &\defeq& \rho\gamma(x_{0}+\rho x)\\
\tilde{g}(x)&\defeq& \frac{\tau}{\rho}g(x_{0}+\rho x)\\
\tilde{\omega}(x)&\defeq&\omega(x_{0}+\rho x).
\end{array}
\right.
$$
Hereafter, $\tilde{F}$ fulfills the conditions {\bf(A1)}-{\bf(A3)} with the same ellipticity coefficients  and  $\tilde{\omega}\in \mathfrak{A}_{\frac{p}{n}}$ (since $\omega\in \mathfrak{A}_{\frac{p}{n}}$). 

\noindent Now, by the embedding in Lemma $\ref{Incluaolorentzlebesgue}$, we can see that
\begin{eqnarray} \label{(16)}
\|\tilde{f}\|_{L^{n}\left(\mathrm{B}^+_{14\sqrt{n}}\right)} &=& \frac{\tau}{\rho}\|f\|_{L^{n}(\mathrm{B}^{+}_{14\rho\sqrt{n}}(x_{0}))}\leq \frac{\tau\mathrm{C}_{\sharp}}{\rho}\|f\|_{L^{p,q}_{\omega}\left(\mathrm{B}^+_{14\rho\sqrt{n}}\right)} \le \tilde{\epsilon}.
\end{eqnarray}
Thus, we can invoke Corollary \ref{corolariodecaimento} to conclude that
\begin{eqnarray}\label{3.2}
\tilde{\omega}(\mathcal{A}^{k})\leq \tilde{\epsilon}_{0}^{k}\tilde{\omega}(\mathcal{A}^{0})+\displaystyle\sum_{i=1}^{k-1}\tilde{\epsilon}_{0}^{i}\tilde{\omega}(\mathcal{B}^{k-i}),
\end{eqnarray}
where for $k \geq 0$ we define
\begin{eqnarray*}
\mathcal{A}^{k}&\defeq & \mathcal{A}_{\mathrm{M}^k}(\tilde{u}, \mathrm{B}^+_{14\sqrt{n}}) \cap \left(\mathcal{Q}^{n-1}_1 \times (0,1)\right)\\
\mathcal{B}^{k} &\defeq&  \left\{ x \in \left(\mathcal{Q}^{n-1}_1 \times (0,1)\right); \,\, \mathcal{M}(\tilde{f}^n)(x) \ge (\mathrm{C}_0\mathrm{M}^k)^n\right\}.
\end{eqnarray*}
On the other hand, Lemma \ref{Hardylpq} ensures that
\begin{eqnarray*}
\|\mathcal{M}(\tilde{f}^{n})\|_{L^{\frac{p}{n},\frac{q}{n}}_{\tilde{\omega}}(\mathcal{Q}_{1}^{n-1}\times (0,1))}\leq \mathrm{C}\| \tilde{f^{n}}\|_{L^{\frac{p}{n},\frac{q}{n}}_{\tilde{\omega}}(\mathcal{Q}^{n-1}_{1}\times (0,1))}< \infty,
\end{eqnarray*}
sinc $f\in L^{p,q}_{\omega}(\mathrm{B}^{+}_{1})$. 
Therefore, using \eqref{3.2}  and the characterization of  weighted Lorentz spaces (cf. Proposition \ref{P1}) we obtain that
\begin{eqnarray*}
\sum_{k=1}^{\infty} \mathrm{M}^{qk} \tilde{\omega}(\mathcal{A}^{k})^{\frac{q}{p}} &\le& \mathrm{C}(n,p,q)\left( \sum_{k=1}^{\infty}(\mathrm{M}^{q}\tilde{\epsilon}_{0}^{\frac{q}{p}})^{k}\tilde{\omega}(\mathcal{A}^{0})^{\frac{q}{p}}+\sum_{k=1}^{\infty} \mathrm{M}^{qk}\sum_{i=1}^{k}\tilde{\epsilon}^{\frac{q}{p}i}_{0}\tilde{\omega}^{\frac{q}{p}}(\mathcal{B}^{k-i})\right)\\
&\leq& \mathrm{C}\left(\sum_{k=1}^{\infty}(\mathrm{M}^{q}\tilde{\epsilon}^{\frac{q}{p}}_{0})^{k}\tilde{\omega}^{\frac{q}{p}}(\mathcal{Q}^{n-1}_{1}\times (0,1))+\sum_{k=1}^{\infty} \sum_{i=1}^{k-1}(\mathrm{M}^{q}\tilde{\epsilon}^{\frac{q}{p}}_{0})^{i} \mathrm{M}^{q(k-i)}\tilde{\omega}^{\frac{q}{p}}(\mathcal{B}^{k-i})\right)\\
&\leq&\mathrm{C} \sum_{k=1}^{\infty}(\mathrm{M}^{q}\tilde{\epsilon}^{\frac{q}{p}}_{0})^{k}\left(\tilde{\omega}(\mathcal{Q}^{n-1}_{1}\times(0,1))+\sum_{i=1}^{\infty}\mathrm{M}^{qi}\tilde{\omega}(\mathcal{B}^{i})^{\frac{q}{p}}\right)\\
&\leq& \mathrm{C}(n,p,q,[\omega]_{\frac{p}{n}}),
\end{eqnarray*}
choosing $\epsilon_{0}$ sufficiently small such that $\mathrm{M}^{q}\tilde{\epsilon}^{\frac{q}{p}}_{0}<1$. This estimate together with Lemma \ref{P1} implies that $\Theta\left(\tilde{u},\mathrm{B}^{+}_{\frac{1}{2}}\right)\in L^{p,q}_{\tilde{\omega}}\left(\mathrm{B}^{+}_{\frac{1}{2}}\right)$ and consequently by Lemma \ref{caracterizationofhessian}, $\|D^{2}\tilde{u}\|_{L^{p,q}_{\tilde{\omega}}\left(\mathrm{B}^{+}_{\frac{1}{2}}\right)}\le \mathrm{C}$, for a positive constant $\mathrm{C}$ depending only on $n$, $\lambda$, $\Lambda$, $p$, $q$, $[\omega]_{\frac{p}{n}}$, $\|\beta\|_{C^{1,\alpha}(\overline{\mathrm{T}_{1}})}$, $\|\gamma\|_{C^{1,\alpha}(\overline{\mathrm{T}_{1}})}$, and $\mu_0$. Rescaling $u$, we get   
\begin{eqnarray*}
\|D^{2}u\|_{L^{p,q}_{\omega}\left(\mathrm{B}^{+}_{\frac{r}{2}}(x_{0})\right)}\leq \mathrm{C}(\|u\|_{L^{\infty}(\mathrm{B}^{+}_{1})}+\|f\|_{L^{p,q}_{\omega}(\mathrm{B}^{+}_{1})}+\|g\|_{C^{1,\alpha}(\mathrm{T}_{1})}),
\end{eqnarray*}
where $\mathrm{C}>0$ depends only on $n$, $\lambda$, $\Lambda$, $p$, $q$, $[\omega]_{\frac{p}{n}}$,  $\|\beta\|_{C^{1,\alpha}(\overline{\mathrm{T}_{1}})}$,$\|\gamma\|_{C^{1,\alpha}(\overline{\mathrm{T}_{1}})}$, $\mu_{0}$, and $r$.
	
Finally, for each $x_0 \in \mathrm{B}^+_{1/2}$, we can obtain a version of Lemma \ref{lemma4.8} and, consequently, a version of the Corollary \ref{corolariodecaimento} to derive interior estimates. We proceed entirely analogously as above to obtain for $r$ small enough that 
\begin{eqnarray*}
\|D^{2}u\|_{L^{p,q}_{\omega}\left(\mathrm{B}_{\frac{r}{2}}(x_{0})\right)}\leq \mathrm{C}(\|u\|_{L^{\infty}(\mathrm{B}^{+}_{1})}+\|f\|_{L^{p,q}_{\omega}(\mathrm{B}^{+}_{1})}).
\end{eqnarray*}
Combining interior and boundary estimates, we obtain the desired results by using a standard covering argument. The case $q=\infty$ follows by analogous arguments. This ends the proof.
\end{proof}


By this result, we analogously obtain, as in \cite[Proposition 3.2]{BR24}, $W^{2}L^{p,q}$ estimates for the oblique problem when the governing operator also depends on the terms $Du$ and $u$. Hence, we omit the proof here.

\begin{corollary}\label{solution4entradas}
Let $u$ be a bounded $C^{0}$-viscosity solution to problem 
\begin{equation}\label{4entradas}
\left\{
\begin{array}{rclcl}
F(D^2u,Du,u,x) &=& f(x) & \mbox{in} & \mathrm{B}^+_1\\
\mathfrak{B}(Du,u,x)&=& g(x) & \mbox{on} & \mathrm{T}_1.
\end{array}
\right.
\end{equation}
Assume that the structural conditions {\bf(A1)}-{\bf(A3)} are valid. Then, there exist a positive constants  \(\eta_{0}>0\) and $\mathrm{C}>0$ depending only on  $n$, $\lambda$, $\Lambda$, $p$, $q$, $[\omega]_{\frac{p}{n}}$, $\Vert \beta\Vert_{C^{1,\alpha}(\overline{\mathrm{T}_{1}})}$, $\Vert \gamma\Vert_{C^{1,\alpha}(\overline{\mathrm{T}_{1}})}$, $\alpha$, and $\mu_{0}$, such that, if
\begin{eqnarray*}
\left(\intav{\mathrm{B}_r(x_0) \cap \mathrm{B}^+_1}\Psi_{F}(x,x_{0})^{p}dx\right)^{\frac{1}{p}}\leq \eta_{0}
\end{eqnarray*}
for \(x_{0}\in \mathrm{B}^{+}_{1}\cup\mathrm{T}_{1}\) and \(r>0\) and
\[
\frac{\Lambda}{\lambda}-1\leq \eta_{0},
\]
then $u \in W^{2}L^{p,q}_{\omega} \left(\mathrm{B}^+_{\frac{1}{2}}\right)$ and
$$	\|u\|_{W^{2}L^{p,q}_{\omega}\left(\mathrm{B}^+_{\frac{1}{2}}\right)} \le \mathrm{C} \left( \|u\|_{L^{\infty}(\mathrm{B}^{+}_1)} + \|f\|_{L^{p,q}_{\omega}(\mathrm{B}^{+}_1)}+\Vert g\Vert_{C^{1,\alpha}(\overline{\mathrm{T}_{1}})}\right).
$$
\end{corollary}

Next, we extend Proposition \ref{solution4entradas} to $L^{\tilde{p}}$-viscosity solutions (cf. \cite[Corollary 3.3]{BR24}).

\begin{proposition}\label{Cor}
Let $u$ be a bounded $L^{\tilde{p}}-$viscosity solution of \eqref{4entradas}. Assume that the hypotheses {\bf(A1)}-{\bf(A3)} are in force. Then, there exist positive constants $\eta_0=\eta_0(n,\lambda,\Lambda,p,q,\tilde{p})$, $r_0 = r_0(n, \lambda, \Lambda, p,q,\tilde{p})$ and $\mathrm{C}=\mathrm{C}(n,\lambda,\Lambda,p,q,\tilde{p},[\omega]_{\frac{p}{n}},\theta_0,\|\beta\|_{C^{1,\alpha}(\overline{\mathrm{T}_{1}})},\|\gamma\|_{C^{1,\alpha}(\overline{\mathrm{T}_{1}})},r_0)>0$, such that if
$$
\left(\intav{\mathrm{B}_r(x_0) \cap \mathrm{B}^+_1} \Psi_{F}(x, x_0)^p dx\right)^{\frac{1}{p}} \le \eta_0
$$
for any $x_0 \in \mathrm{B}^+_1$ and $r \in (0, r_0)$, and
\[
\frac{\Lambda}{\lambda}-1\leq \eta_{0},
\]
then $u \in W^{2}L^{p,q}_{\omega}\left(\mathrm{B}^+_{\frac{1}{2}}\right)$ and
$$
\|u\|_{W^{2}L^{p,q}_{\omega}\left(\mathrm{B}^+_{\frac{1}{2}}\right)} \le \mathrm{C}\left( \|u\|_{L^{\infty}(\mathrm{B}^+_1)} +\|f\|_{L^{p,q}_{\omega}(\mathrm{B}^+_1)}+\Vert g\Vert_{C^{1,\alpha}(\overline{\mathrm{T}_{1}})}\right).
$$
\end{proposition}
\bigskip

With the estimates established above, we are now in a position to prove Theorem \ref{T1}.

\begin{proof}[{\bf Proof of Theorem \ref{T1}}]
Based on standard arguments (cf. \cite{Winter} and \cite{BR24}), it is important to emphasize that a change of variables can always be performed to flatten the boundary, given that \(\partial \Omega \in C^{2,\alpha}\). To this end, let \(x_0 \in \partial \Omega\). Since \(\partial \Omega \in C^{2,\alpha}\), there exists a neighborhood of \(x_0\), denoted by \(\mathcal{U}(x_0)\), and a \(C^{2,\alpha}\)-diffeomorphism \(\Phi: \mathcal{U}(x_0) \to \mathrm{B}_1(0)\) such that  
\[
\Phi(x_0) = 0 \quad \text{and} \quad \Phi(\Omega \cap \mathcal{U}(x_0)) = \mathrm{B}^{+}_1.
\]  
Defining \(\tilde{u} \defeq u \circ \Phi^{-1} \in C^0(\mathrm{B}^+_1)\), we observe that \(\tilde{u}\) is an \(L^{\tilde{p}}\)-viscosity solution to
$$
\left\{
\begin{array}{rclcl}
\tilde{F}(D^2 \tilde{u}, D \tilde{u}, \tilde{u}, y) &=& \tilde{f}(y) & \mbox{in} & \mathrm{B}^+_1\\
\tilde{\mathfrak{B}}(D\tilde{u},\tilde{u},x) & = & \tilde{g}(y) &\mbox{on} & \mathrm{T}_1,
\end{array}
\right.
$$
where for $y=\Phi^{-1}(x)$, we have:
\begin{itemize}
\item \(\tilde{F}(\mathrm{X}, \varsigma, \eta, y) = F\left(D \Phi^t(y) \cdot \mathrm{X} \cdot D \Phi(y) + \varsigma D^2\Phi, \varsigma D\Phi(y), \eta, y\right)\),
\item \(\tilde{f}=f\circ \Phi^{-1}\), \(\tilde{\omega}(x)=\omega\circ \Phi^{-1}(x)\),
\item  \(\tilde{\mathfrak{B}}(\zeta,s,y)  \defeq  \tilde{\beta}(y)\cdot \zeta+\tilde{\gamma}(y)s\),
\item \(\tilde{\beta}  \defeq  (\beta \circ \Phi^{-1}) \cdot (D \Phi \circ \Phi^{-1})^{t}\),
\item \(\tilde{\gamma}(x)  \defeq  (\gamma \circ \Phi^{-1}) \cdot (D \Phi \circ \Phi^{-1})^{t}\),
\item \(\tilde{g} \defeq  g \circ \Phi^{-1}\).
\end{itemize}
Furthermore, note that $\tilde{F}$ is a uniformly elliptic operator with ellipticity constants $\lambda_{\tilde{F}}=\lambda \mathrm{C}(\Phi)$ and  $\Lambda_{\tilde{F}}=\Lambda \mathrm{C}(\Phi)$.
Thus,
\[
\frac{\Lambda_{\tilde{F}}}{\lambda_{\tilde{F}}}-1=\frac{\Lambda}{\lambda}-1
\]
and \(\Psi_{\tilde{F}}(x,x_0) \leq \mathrm{C}(\Phi) \Psi_{F}(x,x_0)\), which ensures that \(\tilde{F}\) satisfies the assumptions of Proposition \ref{Cor}, provided that we choose \(\eta > 0\) such that \(\mathrm{C}(\Phi) \eta_0 \leq \eta\). Hence, $u\in W^{2}L^{p,q}_{\omega}\left(\mathrm{B}^{+}_{\frac{1}{2}}\right)$ and 
\begin{eqnarray}\label{estimativa3.6}
\|u\|_{W^{2}L^{p,q}_{\omega}\left(\mathrm{B}^{+}_{\frac{1}{2}}\right)}\leq \mathrm{C}(\|u\|_{L^{\infty}(\Omega)}+\|f\|_{L^{p,q}_{\omega}(\Omega)}+\|g\|_{C^{1,\alpha}(\partial\Omega)}).
\end{eqnarray}
Moreover, for points in \(\Omega\), the estimates follow under these conditions. By combining these estimates with those at the boundary through a standard covering argument, the desired result follows.
\end{proof}

\begin{remark}
Revisiting Bessa’s work \cite{BessaOrlicz} on weighted Orlicz–Sobolev estimates for solutions of problem \eqref{1.1} under asymptotic conditions on the operator $F$, we can follow the steps above and obtain regularity results of this type when the ellipticity aperture is small. Moreover, as in Theorem 5.2 of that work, it is possible to develop local Lorentz–BMO estimates for the local problem \eqref{4entradas} within this class of operators.  
\end{remark}  
As in \cite[Theorem 3.5]{BessaOrlicz}, we can refine the estimate \eqref{est} in Theorem \ref{T1}, provided that the boundary data \(\beta\), \(\gamma\), and \(g\) exhibit higher regularity. More precisely, we have that

\begin{theorem}\label{Corolario}
Under the same conditions of the Theorem \ref{T1}, assume that \(\beta,\gamma\in C^{2}(\partial \Omega)\). Then, \(u\in W^{2}L^{p,q}_{\omega}(\Omega)\) and 
\begin{eqnarray}\label{estref}
\|u\|_{W^{2}L^{p,q}_{\omega}(\Omega)}\leq \mathrm{C}(\|f\|_{L^{p,q}_{\omega}(\Omega)}+\|g\|_{C^{1,\alpha}(\partial \Omega)})
\end{eqnarray}
for a universal constant \(\mathrm{C}>0\).
\end{theorem}
\begin{proof}
From Theorem \ref{T1}, we know that \(u \in W^{2}L^{p,q}_{\omega}(\Omega)\) and that the estimate \eqref{est} holds. Therefore, we only need to prove the estimate \eqref{estref}. Suppose, for the sake of contradiction, that this estimate does not hold. Then, there exist sequences \((u_{j})_{j\in\mathbb{N}}\), \((f_{j})_{j\in\mathbb{N}}\), \((F_{j})_{j\in\mathbb{N}}\) and \((g_{j})_{j\in\mathbb{N}}\) such that \(u_{j}\) is an \(L^{\tilde{p}}\)-viscosity solution of  
$$
\left\{
\begin{array}{rclcl}  
F_{j}(D^2 u_{j}, Du_{j}, u_{j}, x) &=& f_{j}(x) & \text{in }& \Omega \\  
\mathfrak{B}(Du_{j},u_{j},x) &=& g_{j}(x) & \text{on} &\partial \Omega  
\end{array}  
\right.
$$
and satisfying the estimate  
\begin{equation} \label{estimativa3.7}  
\|u_{j}\|_{W^{2}L^{p,q}_{\omega}(\Omega)} > j \big(\|f_{j}\|_{L^{p,q}_{\omega}(\Omega)} + \|g_{j}\|_{C^{1,\alpha}(\partial \Omega)}\big).  
\end{equation}  
By a normalization argument, we may assume, without loss of generality, that \(\|u_{j}\|_{W^{2}L^{p,q}_{\omega}(\Omega)}=1\). Consequently, from \eqref{estimativa3.7}, it follows that \(\|f_{j}\|_{L^{p,q}_{\omega}(\Omega)} \to 0\) and \(\|g_{j}\|_{C^{1,\alpha}(\partial \Omega)} \to 0\) as \(j \to \infty\). Now, by the embedding Lemma \ref{Incluaolorentzlebesgue} and Sobolev's embedding theorem, we can conclude that, possibly passing to a subsequence, there exists \(u_{\infty}\) such that \(u_{j} \to u_{\infty}\) in \(C^{1,1-\frac{n}{p}}(\overline{\Omega})\) and \(u_{j} \rightharpoonup u_{\infty}\) in \(W^{2}L^{p,q}_{\omega}(\Omega)\). By the structural condition {\bf(A1)}, \(F_{j}\) converges locally uniformly to a \((\lambda,\Lambda,\sigma,\xi)\)-elliptic operator \(F_{\infty}\). Hence, by the Stability Lemma \ref{Stability}, \(u_{\infty}\) solves  
\begin{eqnarray}\label{problemahomogeneo}
\left\{
\begin{array}{rclcl}  
F_{\infty}(D^2 u_{\infty}, Du_{\infty}, u_{\infty}, x)& = &0 & \text{in}& \Omega, \\  
\mathfrak{B}(Du_{\infty},u_{\infty},x) &= &0 & \text{on}& \partial \Omega.  
\end{array}  
\right.
\end{eqnarray}
However, the oblique operator \(\mathfrak{B}\) is of class \(C^{2}\) with respect to the first and third entries (i.e., in \(\mathbb{R}^{n}\) and \(\partial \Omega\)), since \(\beta\) and \(\gamma\) are in \(C^{2}\). Thus, we can apply the uniqueness result for the solution to the homogeneous problem \eqref{problemahomogeneo} (cf. \cite[Theorem 7.19]{Lieberman}). Since \(\tilde{u} = 0\) is a solution to this problem, we conclude that \(u_{\infty} = 0\). However, by the estimate \eqref{est}, we obtain
\begin{eqnarray}
\|u_{j}\|_{W^{2}L^{p,q}_{\omega}(\Omega)} \leq \mathrm{C} \big(\|u_{j}\|_{L^{\infty}(\Omega)}+\|f_{j}\|_{L^{p,q}_{\omega}(\Omega)} + \|g_{j}\|_{C^{1,\alpha}(\partial \Omega)}\big),\, \forall j\in\mathbb{N}.
\end{eqnarray}
Consequently, the weak convergence \(u_{j} \rightharpoonup u_{\infty}\) implies that  
\[ \|u_{\infty}\|_{W^{2}L^{p,q}_{\omega}(\Omega)}\leq\liminf_{j\to \infty} \|u_{j}\|_{W^{2}L^{p,q}_{\omega}(\Omega)} \leq \liminf_{j\to \infty}\mathrm{C} \big(\|u_{j}\|_{L^{\infty}(\Omega)}+\|f_{j}\|_{L^{p,q}_{\omega}(\Omega)} + \|g_{j}\|_{C^{1,\alpha}(\partial \Omega)}\big)=0,  
\]  
which is a contradiction, since \(\|u_{j}\|_{W^{2}L^{p,q}_{\omega}(\Omega)}=1\). This concludes the proof.  
\end{proof}
\section{Some applications of Theorem \ref{T1}}\label{section5}

In this section, our goal is threefold. First, we will discuss the Calderón-Zygmund type estimates for the problem \eqref{1.1} itself, for operators with small ellipticity aperture. We then revisit the obstacle problem with oblique boundary conditions, making a connection with the estimates from Theorem \ref{T1}, and finally, we obtain Morrey estimates with variable exponents via extrapolation argument.

\subsection{\(W^{2,p}\)-estimates}

Calderón-Zygmund estimates for fully nonlinear operators with oblique boundary conditions are the subject of study by several researchers. For example, we can cite \cite{Bessa,BJ,ZZZ21} as works in this area. A pertinent question in these studies, as discussed in the introduction, is to find conditions on the governing operator that ``unlock'' such theory. By Remark \ref{obs1}, as a direct consequence of Theorem \ref{T1}, we obtain \(W^{2,p}\) estimates for the problem \eqref{1.1} in the class of non-convex operators with a small ellipticity aperture.
\begin{theorem}
Let  $\Omega\subset \mathbb{R}^{n}$ ($n\geq 2$) be a bounded domain with $\partial \Omega \in C^{2,\alpha}$ (for some $\alpha\in(0,1)$). Assume that structural assumptions {\bf(A1)}-{\bf(A3)} are in force with \(p=q\) and \(\omega\equiv1\). Consider an $L^{\tilde{p}}-$viscosity solution $u$ of \eqref{1.1} with $\tilde{p}\in[n,p)$. There exist positive constants \(\eta>0\) and \(\mathrm{C}\) depending only on $n$,  $\lambda$,  $\Lambda$, $\xi$, $\sigma$, $p$, $\tilde{p}$, $\mu_{0}$, $\|\beta\|_{C^{1,\alpha}(\partial\Omega)}$, $\|\gamma\|_{C^{1,\alpha}(\partial\Omega)}$, and $\|\partial \Omega\|_{C^{2,\alpha}}$ such that, if
	\begin{eqnarray*}
		\left(\intav{\Omega(x_{0},r)}\Psi_{F}(x,x_{0})^{p}dx\right)^{\frac{1}{p}}\leq \eta
	\end{eqnarray*}
	for \(x_{0}\in \overline{\Omega}\) and \(r>0\) and
	\[
	\frac{\Lambda}{\lambda}-1\leq \eta,
	\]
	then $u \in W^{2,p}(\Omega)$ with the following estimate \begin{equation*}
		\|u\|_{W^{2,p}(\Omega)} \le \mathrm{C}\left(\|u\|_{L^{\infty}(\Omega)}+\|f\|_{L^{p}(\Omega)}+\| g\|_{C^{1,\alpha}(\partial \Omega)}   \right).
	\end{equation*}
\end{theorem}
\subsection{Obstacle problems}

In the context of free boundary problems, we study the  \textit{obstacle problem with oblique boundary condition}. Specifically, the obstacle problem that we will study is the following
\begin{equation} \label{obss1}
	\left\{
	\begin{array}{rclcl}
		F(D^2 u,Du,u,x) &\le& f(x)& \mbox{in} &   \Omega \\
		(F(D^2 u, Du, u,x) - f)(u-\psi) &=& 0 &\mbox{in}& \Omega\\
		u(x) &\ge& \psi(x) &\mbox{in}& \Omega\\
		\mathfrak{B}(Du,u,x)&=& g(x) &\mbox{on}& \partial \Omega,\\
	\end{array}
	\right.
\end{equation}
where $\psi\in W^{2}L^{p,q}_{\omega}(\Omega)$ is a given obstacle satisfying $\beta(x)\cdot D\psi+\gamma \psi\geq g$ a.e. on $\partial \Omega$. 

\begin{figure}[h!]
\centering
\tikzset{every picture/.style={line width=0.75pt}} 

\begin{tikzpicture}[x=0.75pt,y=0.75pt,yscale=-0.92,xscale=0.92]
	
	\draw [fill={rgb, 255:red, 208; green, 2; blue, 27 }  ,fill opacity=1 ]   (253,88) .. controls (266.33,52) and (362.83,48.5) .. (386.33,87) ;
	\draw    (173.33,242.67) .. controls (223.33,228.17) and (240.33,139.17) .. (253,88) ;
	\draw    (470.67,240) .. controls (425.17,220) and (395.83,128.17) .. (386.33,87) ;
	\draw [color={rgb, 255:red, 248; green, 231; blue, 28 }  ,draw opacity=1 ][fill={rgb, 255:red, 248; green, 231; blue, 28 }  ,fill opacity=1 ]   (253,88) .. controls (266.33,52) and (362.83,48.5) .. (386.33,87) ;
	\draw [color={rgb, 255:red, 248; green, 231; blue, 28 }  ,draw opacity=1 ]   (174.67,189.33) .. controls (224.67,174.83) and (222.83,133.5) .. (253,88) ;
	\draw [color={rgb, 255:red, 248; green, 231; blue, 28 }  ,draw opacity=1 ]   (473.83,186.33) .. controls (428.33,166.33) and (406.83,126.5) .. (386.33,87) ;
	\draw [color={rgb, 255:red, 248; green, 231; blue, 28 }  ,draw opacity=1 ][fill={rgb, 255:red, 248; green, 231; blue, 28 }  ,fill opacity=1 ]   (253,87) .. controls (293.83,118.33) and (346.33,116) .. (386.33,86) ;
	\draw    (173.33,242.67) .. controls (211.5,285.67) and (450.33,283.67) .. (470.67,240) ;
	\draw    (167.33,166.89) -- (65.33,301.33) ;
	\draw    (577.33,166.89) -- (492,304) ;
	\draw    (65.33,301.33) -- (492,304) ;
	\draw  [color={rgb, 255:red, 255; green, 255; blue, 255 }  ,draw opacity=1 ][line width=3] [line join = round][line cap = round] (390,104) .. controls (388.44,104) and (386.89,104) .. (385.33,104) ;
	\draw  [color={rgb, 255:red, 255; green, 255; blue, 255 }  ,draw opacity=1 ][line width=3] [line join = round][line cap = round] (394,112.67) .. controls (394,115.85) and (387.84,114.38) .. (384.67,114.67) ;
	\draw  [color={rgb, 255:red, 255; green, 255; blue, 255 }  ,draw opacity=1 ][line width=3] [line join = round][line cap = round] (394,122.67) .. controls (391.71,122.67) and (387.25,122.83) .. (386,125.33) ;
	\draw  [color={rgb, 255:red, 255; green, 255; blue, 255 }  ,draw opacity=1 ][line width=3] [line join = round][line cap = round] (398,133.33) .. controls (395.09,133.58) and (391.4,132.6) .. (389.33,134.67) ;
	\draw  [color={rgb, 255:red, 255; green, 255; blue, 255 }  ,draw opacity=1 ][line width=3] [line join = round][line cap = round] (398,142.67) .. controls (395.9,143.51) and (384.67,144) .. (387.33,144) ;
	\draw  [color={rgb, 255:red, 255; green, 255; blue, 255 }  ,draw opacity=1 ][line width=3] [line join = round][line cap = round] (401.33,154) .. controls (398.67,154.89) and (389.33,154.49) .. (389.33,157.33) ;
	\draw  [color={rgb, 255:red, 255; green, 255; blue, 255 }  ,draw opacity=1 ][line width=3] [line join = round][line cap = round] (402.67,165.33) .. controls (401.61,165.33) and (391.46,163.87) .. (388.67,166.67) ;
	\draw  [color={rgb, 255:red, 255; green, 255; blue, 255 }  ,draw opacity=1 ][line width=3] [line join = round][line cap = round] (408,176.67) .. controls (401.78,176.67) and (395.55,176.48) .. (389.33,176.67) .. controls (388.61,176.69) and (384,176.76) .. (384,178.67) ;
	\draw  [color={rgb, 255:red, 255; green, 255; blue, 255 }  ,draw opacity=1 ][line width=3] [line join = round][line cap = round] (408,185.33) .. controls (400.89,185.33) and (386.67,178.89) .. (386.67,186) ;
	\draw  [color={rgb, 255:red, 255; green, 255; blue, 255 }  ,draw opacity=1 ][line width=3] [line join = round][line cap = round] (226.67,186) .. controls (230.01,186) and (241.11,185.28) .. (246.67,186.67) .. controls (246.97,186.74) and (255.6,188) .. (253.33,188) ;
	\draw  [color={rgb, 255:red, 255; green, 255; blue, 255 }  ,draw opacity=1 ][line width=3] [line join = round][line cap = round] (232,174.67) .. controls (237.78,174.67) and (243.56,174.46) .. (249.33,174.67) .. controls (251.62,174.75) and (253.25,177.33) .. (255.33,177.33) ;
	\draw  [color={rgb, 255:red, 255; green, 255; blue, 255 }  ,draw opacity=1 ][line width=3] [line join = round][line cap = round] (237.33,163.33) .. controls (245.05,164.78) and (251.75,165.58) .. (259.33,167.33) ;
	\draw  [color={rgb, 255:red, 255; green, 255; blue, 255 }  ,draw opacity=1 ][line width=3] [line join = round][line cap = round] (233.33,148) .. controls (239.93,148) and (250.08,148.03) .. (256,150) ;
	\draw  [color={rgb, 255:red, 255; green, 255; blue, 255 }  ,draw opacity=1 ][line width=3] [line join = round][line cap = round] (240.67,138.67) .. controls (248.57,138.67) and (252.56,140) .. (260,140) ;
	\draw  [color={rgb, 255:red, 255; green, 255; blue, 255 }  ,draw opacity=1 ][line width=3] [line join = round][line cap = round] (240.67,127.33) .. controls (245.23,122.77) and (253.54,126) .. (260,126) ;
	\draw  [color={rgb, 255:red, 255; green, 255; blue, 255 }  ,draw opacity=1 ][line width=3] [line join = round][line cap = round] (243.33,116) .. controls (248.69,116) and (264.41,115.64) .. (259.33,117.33) ;
	\draw  [color={rgb, 255:red, 255; green, 255; blue, 255 }  ,draw opacity=1 ][line width=3] [line join = round][line cap = round] (243.33,106.67) .. controls (247.78,106.67) and (252.22,106.67) .. (256.67,106.67) ;
	\draw  [color={rgb, 255:red, 255; green, 255; blue, 255 }  ,draw opacity=1 ][line width=3] [line join = round][line cap = round] (250,98) .. controls (252.52,98.28) and (257.33,97.47) .. (257.33,100) ;
	\draw  [fill={rgb, 255:red, 248; green, 231; blue, 28 }  ,fill opacity=1 ] (252,248.61) .. controls (252,241.65) and (284.83,236) .. (325.33,236) .. controls (365.83,236) and (398.67,241.65) .. (398.67,248.61) .. controls (398.67,255.58) and (365.83,261.22) .. (325.33,261.22) .. controls (284.83,261.22) and (252,255.58) .. (252,248.61) -- cycle ;
	\draw  [draw opacity=0][line width=3] [line join = round][line cap = round] (266.67,234.67) .. controls (266.67,239.02) and (272.32,242.27) .. (273.33,247.33) ;
	\draw [color={rgb, 255:red, 248; green, 231; blue, 28 }  ,draw opacity=1 ]   (174.67,189.33) .. controls (205.67,221.17) and (450.67,214.67) .. (473.83,186.33) ;
	\draw  [color={rgb, 255:red, 255; green, 255; blue, 255 }  ,draw opacity=1 ][line width=3] [line join = round][line cap = round] (230,194) .. controls (235.78,194) and (241.85,192.84) .. (247.33,194.67) ;
	\draw  [color={rgb, 255:red, 255; green, 255; blue, 255 }  ,draw opacity=1 ][line width=3] [line join = round][line cap = round] (404.67,195.33) .. controls (412.27,195.33) and (415.46,194.67) .. (422,194.67) ;
	\draw    (190.67,234) .. controls (231.5,214.33) and (427,213.67) .. (460,234.67) ;
	\draw  [color={rgb, 255:red, 255; green, 255; blue, 255 }  ,draw opacity=1 ][line width=3] [line join = round][line cap = round] (234.67,220) .. controls (230.71,220) and (227.2,235.19) .. (226,240) ;
	\draw  [color={rgb, 255:red, 255; green, 255; blue, 255 }  ,draw opacity=1 ][line width=3] [line join = round][line cap = round] (246.67,220.67) .. controls (246.67,225.38) and (240.67,230.26) .. (240.67,236) ;
	\draw  [color={rgb, 255:red, 255; green, 255; blue, 255 }  ,draw opacity=1 ][line width=3] [line join = round][line cap = round] (264.67,220) .. controls (263.07,223.18) and (260.37,226.23) .. (259.33,229.33) ;
	\draw  [color={rgb, 255:red, 255; green, 255; blue, 255 }  ,draw opacity=1 ][line width=3] [line join = round][line cap = round] (281.33,217.33) .. controls (281.33,221.8) and (280.97,226.31) .. (280,230.67) ;
	\draw  [color={rgb, 255:red, 255; green, 255; blue, 255 }  ,draw opacity=1 ][line width=3] [line join = round][line cap = round] (298.67,216.67) .. controls (298.67,220.22) and (298.67,223.78) .. (298.67,227.33) ;
	\draw  [color={rgb, 255:red, 255; green, 255; blue, 255 }  ,draw opacity=1 ][line width=3] [line join = round][line cap = round] (315.33,216.67) .. controls (315.33,218.31) and (315.46,225.88) .. (314,227.33) ;
	\draw  [color={rgb, 255:red, 255; green, 255; blue, 255 }  ,draw opacity=1 ][line width=3] [line join = round][line cap = round] (330.67,217.33) .. controls (330.67,220.48) and (329.95,223.59) .. (329.33,226.67) ;
	\draw  [color={rgb, 255:red, 255; green, 255; blue, 255 }  ,draw opacity=1 ][line width=3] [line join = round][line cap = round] (344,216.67) .. controls (344,219.56) and (343.81,222.48) .. (343.33,225.33) ;
	\draw  [color={rgb, 255:red, 255; green, 255; blue, 255 }  ,draw opacity=1 ][line width=3] [line join = round][line cap = round] (358.67,217.33) .. controls (358.67,225.05) and (357.48,225.92) .. (356,233.33) ;
	\draw  [color={rgb, 255:red, 255; green, 255; blue, 255 }  ,draw opacity=1 ][line width=3] [line join = round][line cap = round] (382,220) .. controls (380.63,224.8) and (376,227.9) .. (376,232) ;
	\draw  [color={rgb, 255:red, 255; green, 255; blue, 255 }  ,draw opacity=1 ][line width=3] [line join = round][line cap = round] (392,221.33) .. controls (392,222.41) and (387.87,234.67) .. (387.33,234.67) ;
	\draw  [color={rgb, 255:red, 255; green, 255; blue, 255 }  ,draw opacity=1 ][line width=3] [line join = round][line cap = round] (411.33,226) .. controls (410.89,229.78) and (410.44,233.56) .. (410,237.33) ;
	\draw  [color={rgb, 255:red, 255; green, 255; blue, 255 }  ,draw opacity=1 ][line width=3] [line join = round][line cap = round] (420.67,230) .. controls (419.4,232.53) and (418.67,237.34) .. (418.67,240) ;
	\draw    (168.33,223) -- (183.11,232) -- (220.49,247.88) ;
	\draw [shift={(222.33,248.67)}, rotate = 203.02] [color={rgb, 255:red, 0; green, 0; blue, 0 }  ][line width=0.75]    (10.93,-3.29) .. controls (6.95,-1.4) and (3.31,-0.3) .. (0,0) .. controls (3.31,0.3) and (6.95,1.4) .. (10.93,3.29)   ;
	\draw    (484.33,225.67) -- (473.33,229) -- (400.6,248.1) ;
	\draw [shift={(398.67,248.61)}, rotate = 345.28] [color={rgb, 255:red, 0; green, 0; blue, 0 }  ][line width=0.75]    (10.93,-3.29) .. controls (6.95,-1.4) and (3.31,-0.3) .. (0,0) .. controls (3.31,0.3) and (6.95,1.4) .. (10.93,3.29)   ;
	\draw [color={rgb, 255:red, 0; green, 0; blue, 0 }  ,draw opacity=1 ]   (136.33,173) -- (215.38,156.41) ;
	\draw [shift={(217.33,156)}, rotate = 168.15] [color={rgb, 255:red, 0; green, 0; blue, 0 }  ,draw opacity=1 ][line width=0.75]    (10.93,-3.29) .. controls (6.95,-1.4) and (3.31,-0.3) .. (0,0) .. controls (3.31,0.3) and (6.95,1.4) .. (10.93,3.29)   ;
	\draw    (195.11,91.33) -- (241.33,142.52) ;
	\draw [shift={(242.67,144)}, rotate = 227.92] [color={rgb, 255:red, 0; green, 0; blue, 0 }  ][line width=0.75]    (10.93,-3.29) .. controls (6.95,-1.4) and (3.31,-0.3) .. (0,0) .. controls (3.31,0.3) and (6.95,1.4) .. (10.93,3.29)   ;
	\draw  [color={rgb, 255:red, 255; green, 255; blue, 255 }  ,draw opacity=1 ][line width=3] [line join = round][line cap = round] (216.83,188.5) .. controls (223.32,187.42) and (229.9,190.14) .. (236.33,191.5) ;
	\draw  [color={rgb, 255:red, 255; green, 255; blue, 255 }  ,draw opacity=1 ][line width=3] [line join = round][line cap = round] (221.83,175.5) .. controls (230.5,175.5) and (239.17,175.5) .. (247.83,175.5) ;
	\draw  [color={rgb, 255:red, 255; green, 255; blue, 255 }  ,draw opacity=1 ][line width=3] [line join = round][line cap = round] (228.83,163.5) .. controls (238.01,163.5) and (242.48,163.25) .. (253.33,165.5) ;
	\draw  [color={rgb, 255:red, 255; green, 255; blue, 255 }  ,draw opacity=1 ][line width=3] [line join = round][line cap = round] (399.83,123.5) .. controls (397.32,123.5) and (388.1,126.23) .. (386.83,127.5) ;
	\draw  [color={rgb, 255:red, 255; green, 255; blue, 255 }  ,draw opacity=1 ][line width=3] [line join = round][line cap = round] (406.33,133.5) .. controls (402.3,136.19) and (396.73,137.62) .. (392.33,138.5) .. controls (391.93,138.58) and (387.83,137.69) .. (387.83,139.5) ;
	\draw  [color={rgb, 255:red, 255; green, 255; blue, 255 }  ,draw opacity=1 ][line width=3] [line join = round][line cap = round] (411.83,149.5) .. controls (403.26,149.5) and (393.36,154.19) .. (384.83,155.5) ;
	\draw  [color={rgb, 255:red, 255; green, 255; blue, 255 }  ,draw opacity=1 ][line width=3] [line join = round][line cap = round] (417.33,157) .. controls (410.5,159.5) and (403.67,162) .. (396.83,164.5) ;
	\draw  [color={rgb, 255:red, 255; green, 255; blue, 255 }  ,draw opacity=1 ][line width=3] [line join = round][line cap = round] (424.33,166.5) .. controls (412.9,170.58) and (407.17,173.58) .. (395.83,177.5) ;
	\draw  [color={rgb, 255:red, 255; green, 255; blue, 255 }  ,draw opacity=1 ][line width=3] [line join = round][line cap = round] (427.33,177) .. controls (421.6,179.87) and (411.23,180.61) .. (406.83,185) ;
	\draw  [color={rgb, 255:red, 255; green, 255; blue, 255 }  ,draw opacity=1 ][line width=3] [line join = round][line cap = round] (432.83,184.5) .. controls (432.83,198.22) and (416.24,187.6) .. (411.33,192.5) ;
	\draw  [color={rgb, 255:red, 255; green, 255; blue, 255 }  ,draw opacity=1 ][line width=3] [line join = round][line cap = round] (432.33,192.5) .. controls (430.43,196.3) and (419.33,196.8) .. (419.33,197) ;
	\draw  [color={rgb, 255:red, 255; green, 255; blue, 255 }  ,draw opacity=1 ][line width=3] [line join = round][line cap = round] (404.83,219) .. controls (404.83,221.83) and (404.83,224.67) .. (404.83,227.5) ;
	\draw  [color={rgb, 255:red, 255; green, 255; blue, 255 }  ,draw opacity=1 ][line width=3] [line join = round][line cap = round] (418.83,222) .. controls (418.83,223.83) and (418.83,225.67) .. (418.83,227.5) ;
	\draw  [color={rgb, 255:red, 255; green, 255; blue, 255 }  ,draw opacity=1 ][line width=3] [line join = round][line cap = round] (431.83,221.5) .. controls (431.83,224.17) and (431.98,226.91) .. (431.33,229.5) ;
	\draw  [color={rgb, 255:red, 255; green, 255; blue, 255 }  ,draw opacity=1 ][line width=3] [line join = round][line cap = round] (442.83,226.5) .. controls (442.83,228) and (442.83,229.5) .. (442.83,231) ;
	\draw  [color={rgb, 255:red, 255; green, 255; blue, 255 }  ,draw opacity=1 ][line width=3] [line join = round][line cap = round] (211.83,223.5) .. controls (211.83,226.67) and (211.83,229.83) .. (211.83,233) ;
	\draw  [color={rgb, 255:red, 255; green, 255; blue, 255 }  ,draw opacity=1 ][line width=3] [line join = round][line cap = round] (201.83,227) .. controls (201.83,230.33) and (201.83,233.67) .. (201.83,237) ;
	\draw  [color={rgb, 255:red, 255; green, 255; blue, 255 }  ,draw opacity=1 ][line width=3] [line join = round][line cap = round] (222.83,223.5) .. controls (225.52,223.5) and (223.67,228.82) .. (223.83,231.5) ;
	\draw  [color={rgb, 255:red, 255; green, 255; blue, 255 }  ,draw opacity=1 ][line width=3] [line join = round][line cap = round] (217.33,196) .. controls (220.9,196.94) and (225.22,196.89) .. (227.83,199.5) ;
	\draw  [color={rgb, 255:red, 255; green, 255; blue, 255 }  ,draw opacity=1 ][line width=3] [line join = round][line cap = round] (387.83,97.5) .. controls (388.33,97.5) and (388.83,97.5) .. (389.33,97.5) ;
	\draw    (76.33,233.67) .. controls (130.78,249.51) and (139.5,249.34) .. (189.8,254.51) ;
	\draw [shift={(191.33,254.67)}, rotate = 185.89] [color={rgb, 255:red, 0; green, 0; blue, 0 }  ][line width=0.75]    (10.93,-3.29) .. controls (6.95,-1.4) and (3.31,-0.3) .. (0,0) .. controls (3.31,0.3) and (6.95,1.4) .. (10.93,3.29)   ;
	
	\draw (227.67,228.62) node [anchor=north west][inner sep=0.75pt]  [font=\scriptsize]  {$\Omega \subset \mathbb{R}^{n}$};
	\draw (271.33,243.29) node [anchor=north west][inner sep=0.75pt]  [font=\scriptsize]  {$\{u=\psi \} \ ( Contact\ set)$};
	\draw (145.67,208.62) node [anchor=north west][inner sep=0.75pt]  [font=\scriptsize]  {$\{u >\psi \}$};
	\draw (451,197.96) node [anchor=north west][inner sep=0.75pt]  [font=\scriptsize]  {$ \begin{array}{l}
			\ \ \ \ \ \partial \{u >\psi \} \ \\
			( Free\ Boundary)
		\end{array}$};
	\draw (87.33,174.4) node [anchor=north west][inner sep=0.75pt]  [font=\scriptsize,color={rgb, 255:red, 0; green, 0; blue, 0 }  ,opacity=1 ]  {$u\ ( Membrane)$};
	\draw (159.33,76.4) node [anchor=north west][inner sep=0.75pt]  [font=\scriptsize]  {$\psi \ ( Obstacle)$};
	\draw (24,216.4) node [anchor=north west][inner sep=0.75pt]  [font=\scriptsize]  {$\mathfrak{B}( Du,u,x) =g( x)$};

\end{tikzpicture}
\caption{The obstacle problem with oblique boundary condition}
\label{fig1}
\end{figure}
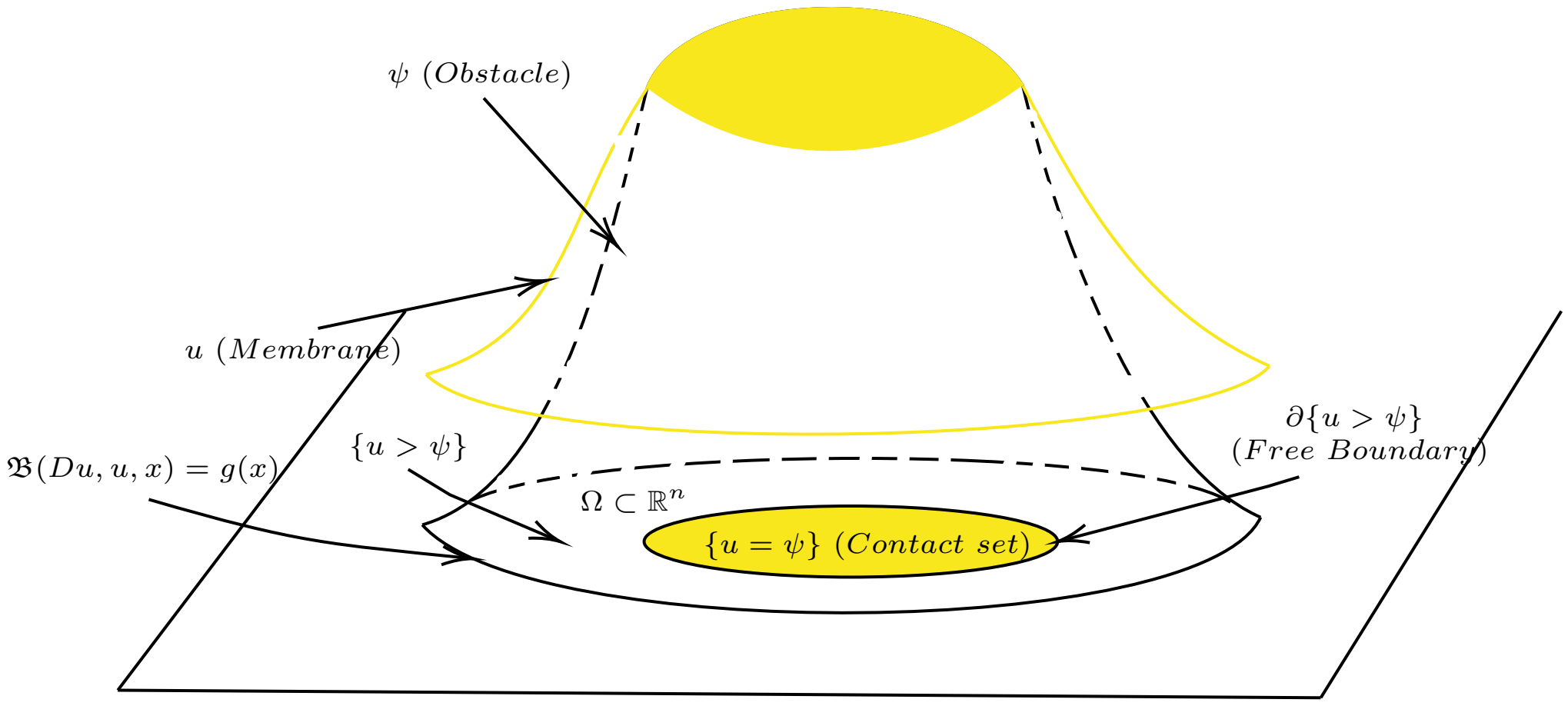

Physically, the classical obstacle problem concerns the equilibrium position of an elastic membrane (i.e., \(u: \Omega \to \mathbb{R}\)), whose boundary is fixed (i.e., \(u_{|\partial \Omega} = g\)), lying above a given barrier and subjected to external forces such as friction, tension, and/or gravity (\(f: \Omega \to \mathbb{R}\)). More specifically, given an elastic membrane \(u\) attached to a constrained boundary \(\partial \Omega\) and an obstacle \(\varphi\), we aim to find the equilibrium position of the membrane when it is pushed downward toward the obstacle, satisfying:
$$
\left\{
\begin{array}{rcll}
	\Delta u & \leq & f & \text{in the weak sense in} \quad \Omega \\
	\Delta u & = & f & \text{in the weak sense in} \quad \{u > \varphi\} \\
	u & \geq & \varphi & \text{in} \quad \Omega
\end{array}
\right.
$$
with \(u - g \in H^1_0(\Omega)\). In the obstacle problem with oblique boundary conditions, the elastic membrane interacts with the boundary \(\partial \Omega\) via the oblique boundary equation \(\mathfrak{B}(Du,u,x) = g(x)\) instead of being fixed (see Figure \ref{fig1}). Byun et al. \cite{BLOP18} derived Calderón-Zygmund estimates for elliptic and parabolic obstacle problems in non-divergence form (under a convex framework) with discontinuous coefficients and irregular obstacles. Lieberman in \cite{Lieb01} studied gradient bounds for obstacle problems of elliptic models (under convex/concave configurations) with oblique boundary conditions.

For the obstacle problem \eqref{obss1}, we refer to \cite{BJ1}, where $W^{2,p}$ estimates were obtained when $g=0$, $F$ convex and $\psi\in W^{2,p}(\Omega)$. Generalizing this work, \cite{Bessa} showed  $W^{2,p}$ estimates for the same problem \eqref{obss1} under asymptotic conditions for the operator $F$. Moreover, in the framework of asymptotic operators we can cite \cite{BR24} for weighted Lorentz-Sobolev regularity  and \cite{BessaOrlicz} in the context of weighted Orlicz-Sobolev spaces.

Our goal is to obtain weighted Lorentz-Sobolev estimates for the obstacle problem with only the condition of smallness in the ellipticity aperture of the operator. For this, we will assume the following conditions:
\begin{enumerate}
\item[\bf(O1)] There exists a modulus of continuity $\eta: [0,+\infty) \to [0,+\infty)$ with $\eta(0)=0$, such that
$$
F(\mathrm{X}_1, \zeta, r,x_1) - F(\mathrm{X}_2,\zeta,r,x_2) \le \eta\left(|x_1-x_2|\right)\left[(|q| +1) + \alpha_0 |x_1-x_2|^2\right]
$$
for any $x_1,x_2 \in \Omega$, $\zeta \in \mathbb{R}^n$, $r \in \mathbb{R}$, $\alpha_0 >0$ and $\mathrm{X}_1,\mathrm{X}_2 \in \text{Sym(n)}$ satisfying
$$
- 3 \alpha_0
\begin{pmatrix}
\mathrm{Id}_n& 0 \\
0& \mathrm{Id}_n
\end{pmatrix}
\leq
\begin{pmatrix}
\mathrm{X}_2&0\\
0&-\mathrm{X}_1
\end{pmatrix}
\leq
3 \alpha_0
\begin{pmatrix}
\mathrm{Id}_n & -\mathrm{Id}_n \\
-\mathrm{Id}_n& \mathrm{Id}_n
\end{pmatrix},	
$$
where $\mathrm{Id}_n$ is the identity matrix.
\item[\bf(O2)] $F$ is a \textit{proper operator},i.e., $F$  fulfills the following condition,
	$$
	d\cdot (r_{2}-r_{1}) \leq F(\mathrm{X},\zeta,r_{1},x)-F(\mathrm{X},\zeta,r_{2},x),
	$$
	for any $\mathrm{X} \in \text{Sym(n)}$, $r_1,r_2 \in \mathbb{R}$, with $r_{1}\leq r_{2}$, $x \in \Omega$, $\zeta \in \mathbb{R}^n$, and some $d >0$.
\end{enumerate}

\begin{remark}
The conditions {\bf(O1)} and {\bf(O2)} will be imposed in order to guarantee the \textit{Comparison Principle} for oblique derivative problems and consequently the classic Perron's Method for viscosity solutions (see \cite{Bessa} and \cite{BJ1}).
\end{remark}

The main result of this subsection is the following theorem.
\begin{theorem}[{\bf Global estimates for obstacle problem}]\label{Obstacle}
Consider $(p,q)\in(n,\infty)\times (1,\infty)$ and $\tilde{p}\in (n,p)$. Assume that \(F\) satisfies the structural assumption {\bf(A1)}-{\bf(A3)}, {\bf(O1)}-{\bf(O2)}, \(\beta,\gamma\in C^{2}(\partial\Omega)\), $\partial \Omega \in C^{3}$ and $\psi \in W^{2}L^{p,q}(\Omega)$. Then, there exists a constant \(\eta>0\) such that, if
\begin{eqnarray*}
\left(\intav{\Omega(x_{0},r)}\Psi_{F}(x,x_{0})^{p}dx\right)^{\frac{1}{p}}\leq \eta
\end{eqnarray*}
for \(x_{0}\in \overline{\Omega}\) and \(r>0\) and
\[
\frac{\Lambda}{\lambda}-1\leq \eta,
\]
then there exists a unique \(L^{\tilde{p}}\)-viscosity solution $u \in W^{2}L^{p,q}_{\omega}(\Omega)$  with the following estimate 
\begin{equation*}
\|u\|_{W^{2}L^{p,q}_{\omega}(\Omega)} \le \mathrm{C}\left( \|f\|_{L^{p,q}_{\omega}(\Omega)}+ \|\psi\|_{W^{2}L^{p,q}_{\omega}(\Omega)}  +\|g\|_{C^{1,\alpha}(\partial \Omega)} \right)
\end{equation*}
where $\mathrm{C}=\mathrm{C}(n,\lambda,\Lambda, p,q,\tilde{p},\mu_0, \sigma, \xi, \|\beta\|_{C^2(\partial \Omega)},\|\gamma\|_{C^{2}(\partial\Omega)}, \partial \Omega, \operatorname{diam}(\Omega))$.
\end{theorem}
\begin{proof}
The proof follows the same lines as \cite[Theorem 4.5]{BR24} with minimal adjustments, where we only use Theorem \ref{Corolario} instead of \cite[Theorem 1.7]{BR24} jointly with topological arguments for existence and uniqueness.
\end{proof}

\subsection{An application: variable exponent Morrey estimates}

Now, we will apply Theorem \ref{T1} for obtain regularity in variable exponent Morrey spaces for problem \eqref{1.1} when \(\gamma=g=0\). Precisely, we consider the following problem
\begin{equation}\label{1.2}
\left\{
\begin{array}{rclcl}
F(D^2u,Du,u,x) &=& f(x)& \mbox{in} &   \Omega \\
\beta\cdot Du&=& g(x) &\mbox{on}& \partial \Omega.
\end{array}
\right.
\end{equation}
Following the ideas of \cite{BR24} and \cite{ZhangZhenglorentz}, we will present estimates for the problem in a class of non-convex operators.

We recall the definition of \textit{variable exponent Morrey spaces}. Let \(\varsigma, \varrho \in C^{0}(\Omega)\) be functions such that \(0 \leq \varrho(x) \leq \varrho_{0} < n\) and \(n < \varsigma_{1} \leq \varsigma(x) \leq \varsigma_{2} < \infty\) for all \(x \in \Omega\), where \(\varsigma_{1}\) and \(\varsigma_{2}\) are positive constants. The \textit{variable exponent Morrey space} \(L^{\varsigma(\cdot),\varrho(\cdot)}(\Omega)\) is the set of measurable functions \(h\) in \(\Omega\) such that  
\[
\rho_{\varsigma(\cdot),\varrho(\cdot)}(h) \defeq \sup_{x\in \Omega,r>0} \left(\frac{1}{r^{\varrho(x)}}\int_{B_{r}(x)} |h(y)|^{\varsigma(y)} dy\right) < \infty,
\]
which we equip with the Luxemburg norm  
\[
\|h\|_{L^{\varsigma(\cdot),\varrho(\cdot)}(\Omega)} \defeq \inf\left\{t>0 \mid \rho_{\varsigma(\cdot),\varrho(\cdot)}\left(\frac{h}{t}\right)\le 1\right\}.
\]
The \textit{variable exponent Morrey-Sobolev space} \(W^{k,\varsigma(\cdot),\varrho(\cdot)}(\Omega)\) (\(k\geq 0\)) is the set of measurable functions \(h\) in \(\Omega\) such that all distributional derivatives \(D^{\nu}h\) belong to \(L^{\varsigma(\cdot),\varrho(\cdot)}(\Omega)\) for all multi-index \(\nu\) with \(|\nu|=0,1,\ldots,k\). This space is equipped with the norm  
\[
\|h\|_{W^{2}L^{\varsigma(\cdot),\varrho(\cdot)}(\Omega)} \defeq \sum_{|\nu|\leq 2} \|D^{\nu}h\|_{L^{\varsigma(\cdot),\varrho(\cdot)}(\Omega)}.
\]
Moreover, we assume that \(\varsigma\) is Log-Hölder continuous.  Specifically, if there exists the constant \(\mathrm{C}_{\star}>0\) such that
\[
|\varsigma(x)-\varsigma(y)|\leq \frac{-\mathrm{C}_{\star}}{\log|x-y|}, \, \text{for all }\, x,y\in \Omega\,\, \text{with}\,\, 0<|x-y|\leq \frac{1}{2}.
\]
As observed in \cite[Remark 4.1]{BR24}, this condition is equivalent to the existence of a modulus of continuity \(\iota\) for \(\varsigma\) such that
\begin{equation}\label{condloghol}
\sup_{r\in \left(0,\frac{1}{2}\right)}\left(\iota(r)\log\left(\frac{1}{r}\right)\right)\leq \mathrm{C}_{\varsigma(\cdot)},
\end{equation}
where \(\mathrm{C}_{\varsigma(\cdot)}>0\) depends only on \(\mathrm{C}_{\star}\). 

For the proof of the result in this section, we need two technical results. The first result is as follows, whose proof is motivated by \cite{CoiRoch80}:
\begin{lemma}\label{tecnico}
For every \(\theta \in (0,1)\), we have that \(\omega= (\mathcal{M}(\chi_{\mathrm{B}_{r}(y)}))^{\theta}\) is a weight in the class \(\mathfrak{A}_{1}\) for every \(y \in \mathbb{R}^{n}\) and \(r>0\).
\end{lemma} 
\begin{proof}
First, we define for each \(A \subset \mathbb{R}^{n}\), the measure \(\nu(A) = |A \cap \mathrm{B}_{r}(y)|\). Observe that \(\nu\) is a finite Borel measure. Associated to measure \(\nu\), we consider its maximal function, denoted by \(\nu^{*}\), which is defined by  
\[
\nu^{*}(x) = \sup_{\mathrm{B}} \frac{\nu(B)}{|B|} = \sup_{\mathrm{B}} \,\intav{\mathrm{B}} \chi_{\mathrm{B}_{r}(y)}(z) dz,  
\]
where the supremum is taken over all balls in \(\mathbb{R}^{n}\) that contain \(x\). Note that \(\nu^{*}\) is finite a.e. in \(\mathbb{R}^{n}\) by the Hardy-Littlewood theorem (cf. \cite[Chapter 3]{STEINSHAKARCHI}). We claim that \((\nu^{*})^{\theta} \in \mathfrak{A}_{1}\). Indeed, it is not difficult to see that \((\nu^{*})^{\theta}\) is a weight. Furthermore, by Kolmogorov-type inequality \ref{Kolmogorov}, for every ball \(\mathrm{B} \subset \mathbb{R}^{n}\) and every \(x \in \mathrm{B}\) where \(\nu^{*}\) is finite, we have  
\[
\int_{\mathrm{B}} (\nu^{*}(z))^{\theta} dz \leq \frac{\mathrm{C}}{1 - \theta} |\mathrm{B}|^{1 - \theta} \left(\int_{\mathrm{B}} \chi_{\mathrm{B}_{r}(y)}(z) dz \right)^{\theta},
\]
where \(\mathrm{C}=\mathrm{C}(n,\theta)>0\).From this estimate, we can rewrite it as  
\[
\intav{\mathrm{B}} (\nu^{*}(z))^{\theta} dz \leq \frac{\mathrm{C}}{1 - \theta} \left(\,\intav{\mathrm{B}} \chi_{\mathrm{B}_{r}(y)}(z) dz \right)^{\theta} \leq \mathrm{C}_{1} \left(\nu^{*}(x)\right)^{\theta},
\]
where \(\mathrm{C}_{1}=\frac{\mathrm{C}}{1 - \theta}\). 
Thus, we conclude that  
\[
\intav{\mathrm{B}} (\nu^{*}(z))^{\theta} dz \leq \mathrm{C}_{1} \operatorname*{infess}_{B} (\nu^{*})^{\theta}.
\]
This proves the claim that \((\nu^{*})^{\theta} \in \mathfrak{A}_{1}\). 

Now, we show that \(\omega \in \mathfrak{A}_{1}\). We recall that the centered \(\mathcal{M}(f)\) and non-centered \(\mathcal{M}^{*}(f)\) Hardy-Littlewood maximal operators are equivalent. More precisely, it possible to check for any function \(f \in L^{1}_{\text{loc}}(\mathbb{R}^{n})\), we have  
\begin{equation*}
\mathcal{M}(f)(x) \leq \mathcal{M}^{*}(f)(x) \leq 2^{n} \mathcal{M}(f)(x), \quad \forall x \in \mathbb{R}^{n}.
\end{equation*}
Consequently, it follows naturally that \(\omega \in \mathfrak{A}_{1}\), since for every ball \(\mathrm{B} \subset \mathbb{R}^{n}\), we have  
\[
\intav{\mathrm{B}} \omega(x) dx \leq \intav{\mathrm{B}} (\nu^{*}(x))^{\theta} dx \leq \mathrm{C} \operatorname*{infess}_{\mathrm{B}} (\nu^{*})^{\theta} \leq \mathrm{C} \operatorname*{infess}_{\mathrm{B}} \omega.
\]
This completes the proof of the lemma.
\end{proof}

The next result is a weighted variable exponent extrapolation theorem (cf. \cite[Proposition 4.1]{ZhangZhenglorentz}).

\begin{lemma}\label{extrapolacao}
Assume that for some \( p_{0} \in [1, \infty) \), the following inequality holds: for every \( \omega \in \mathfrak{A}_{1} \),
\[
\int_{\Omega}|F(x)|^{p_{0}}\omega(x)\,dx \leq \mathrm{C}(n,p_{0},[\omega]_{1})\int_{\Omega}|G(x)|^{p_{0}}\omega(x)\,dx,
\]
where \( F \) and \( G \) are measurable functions on \( \Omega \). Then, given a Log-Hölder continuous function \( \varsigma \) on \( \Omega \) and such that \( \varsigma_{1} > p_{0} \), we have that
\[
\|F\|_{L^{\varsigma(\cdot)}_{\omega}(\Omega)} \leq \mathrm{C}(n, \varsigma_{1}, \varsigma_{2}, \mathrm{C}_{\varsigma(\cdot)}, \Omega) \|G\|_{L^{\varsigma(\cdot)}_{\omega}(\Omega)},
\]
where the constant \( \mathrm{C}>1 \) and \(\mathrm{C}_{\varsigma(\cdot)}\) is the constant from the preceding observations on the modulus of continuity \(\varsigma\).
\end{lemma}

With these observations and results, we can state the main application of this subsection:

\begin{theorem}[{\bf Variable exponent Morrey estimates}]\label{morreyestimativa}
Let $\Omega \subset \mathbb{R}^{n}$ ($n \ge 2$) be a bounded domain with $\partial\Omega \in C^{2,\alpha}$, and assume that the structural condition {\bf(A1)} holds. Let $u$ be an $L^{\varsigma_{1}}$-viscosity solution of \eqref{1.2}, where $\beta \in C^{2}(\partial \Omega)$ and $f \in L^{\varsigma(\cdot),\varrho(\cdot)}(\Omega)$. Then there exists a constant \(\eta>0\) such that, if
\begin{eqnarray*}
\left(\intav{\Omega(x_{0},r)}\Psi_{F}(x,x_{0})^{p}dx\right)^{\frac{1}{p}}\leq \eta
\end{eqnarray*}
for \(x_{0}\in \overline{\Omega}\) and \(r>0\) and
\[
\frac{\Lambda}{\lambda}-1\leq \eta,
\]
then, $u\in W^{2,\varsigma(\cdot),\varrho(\cdot)}(\Omega)$ with estimate
\begin{eqnarray*}
\|u\|_{W^{2,\varsigma(\cdot),\varrho(\cdot)}(\Omega)}\le \mathrm{C}\|f\|_{L^{\varsigma(\cdot),\varrho(\cdot)}(\Omega)},
\end{eqnarray*}
where $\mathrm{C}=\mathrm{C}(n,\lambda,\Lambda,\mu_{0},\varsigma_{1},\varsigma_{2},\mathrm{C}_{\varsigma(\cdot)},\varrho_{0},\alpha,\|\beta\|_{C^{1,\alpha}(\partial\Omega)},\Omega)$.
\end{theorem}
\begin{proof}
First, we can assume without loss of generality that \(\|f\|_{L^{\varsigma(\cdot),\varrho(\cdot)}(\Omega)}=1\) via a normalization argument. Now, fix a weight $\omega$ in the class \(\mathfrak{A}_{1}\) and consider  \(p_{0}=\frac{\varsigma_{1}+n}{2}\in(n,\varsigma_{1})\)  (due to the assumption on \(\varsigma_{1}\)). If \(f\in L^{p_{0}}_{\omega}(\Omega)\), the hypotheses of Theorem \ref{Corolario} are satisfied (note that \(\omega\in \mathfrak{A}_{\frac{\varsigma_{1}}{n}}\) since \(\mathfrak{A}_{1}\subset\mathfrak{A}_{p}\) for all \(p\in[1,\infty)\)), and thus we can conclude that \(u\in W^{2,p_{0}}_{\omega}(\Omega)\) with the estimate  
\begin{eqnarray}\label{estimativa1doteorema4.1.4}
\|u\|_{W^{2,p_{0}}_{\omega}(\Omega)}\leq \mathrm{C}\|f\|_{L^{p_{0}}_{\omega}(\Omega)},
\end{eqnarray}
where \(\mathrm{C}=\mathrm{C}(n,\lambda,\Lambda,\xi,\sigma,\varsigma_{1},[\omega]_{1},\mu_{0},\|\beta\|_{C^{1,\alpha}(\partial\Omega)},\|\partial\Omega\|_{C^{2,\alpha}})\). In particular,  
\begin{eqnarray*}
\int_{\Omega}|D^{2}u(x)|^{p_{0}}\omega(x)dx\leq\mathrm{C} \int_{\Omega}|f(x)|^{p_{0}}\omega(x)dx.
\end{eqnarray*}
If \(f\notin L^{p_{0}}_{\omega}(\Omega)\), the inequality still holds, since the right-hand side is infinite in this case. Therefore, by the arbitrariness of the weight \(\omega\in\mathfrak{A}_{1}\), it follows from the weighted variable exponent extrapolation theorem \ref{extrapolacao} that  
\begin{eqnarray}\label{estimativa2teorema4.1.4}
	\|D^{2}u\|_{L^{\varsigma(\cdot)}_{\omega}(\Omega)}\leq \mathrm{C}\|f\|_{L^{\varsigma(\cdot)}_{\omega}(\Omega)}, \quad \forall \omega\in\mathcal{A}_{1},
\end{eqnarray}
where \(\mathrm{C}=\mathrm{C}(n,\lambda,\Lambda,\xi,\sigma,\varsigma_{1}, \varsigma_{2}, , \mathrm{C}'_{\varsigma(\cdot)},\mu_{0},\|\beta\|_{C^{1,\alpha}(\partial\Omega)},\|\partial\Omega\|_{C^{2,\alpha}},\Omega)\).  
Now, let us prove the theorem for the case \(\varrho \neq 0\), where \(\varrho_0 > 0\). To do so, we first extend \( f \) by zero outside \( \Omega \) and fix \( y \in \Omega \) and \( r > 0 \). By Lemma \ref{tecnico}, for every \(\theta \in (0,1)\), the function \(\omega(x) = (\mathcal{M}(\chi_{\mathrm{B}_{r}(y)})(x))^{\theta}\), \( x \in \mathbb{R}^{n} \), is a weight in the class \(\mathfrak{A}_{1}\). Consequently, since \(\varrho_0 > 0\), for every \(\theta \in \left(\frac{\varrho_0}{n},1\right) \subset (0,1)\), we have  
\begin{eqnarray}\label{estimativa3teorema4.1.4}
\int_{\Omega(y,r)}|D^{2}u(x)|^{\varsigma(x)}dx&=&\int_{\Omega}|D^{2}u(x)|^{\varsigma(x)}\chi_{\mathrm{B}_{r}(y)}(x)dx\nonumber\\
	&=&\int_{\Omega}|D^{2}u(x)|^{\varsigma(x)}(\chi_{\mathrm{B}_{r}(y)}(x))^{\theta}dx.
\end{eqnarray}
On the other hand, we claim that \((\chi_{\mathrm{B}_{r}(y)}(x))^{\theta} \leq (\mathcal{M}(\chi_{\mathrm{B}_{r}(y)})(x))^{\theta}\) for almost every \( x \in \Omega \). Indeed, let \( x \in \Omega \) be such that \( \mathcal{M}(\chi_{\mathrm{B}_{r}(y)})(x)\) is well-defined. There are three possible cases for \( x \):  
\begin{itemize}
\item[(i)] \(x=y\).\\
In this case, we have  
\begin{eqnarray*}
\mathcal{M}(\chi_{\mathrm{B}_{r}(y)})(y)=\sup_{\rho>0}\,\intav{\mathrm{B}_{\rho}(y)}\chi_{\mathrm{B}_{r}(y)}(z)dz=\sup_{\rho>0}\frac{|\mathrm{B}_{\rho}(y)\cap \mathrm{B}_{r}(y)|}{|\mathrm{B}_{\rho}(y)|},
\end{eqnarray*}
consequently we can conclude that \(\mathcal{M}(\chi_{\mathrm{B}_{r}(y)})(y)\leq 1\). Setting  \(\rho=r\), we obtain  
\begin{eqnarray*}
\mathcal{M}(\chi_{\mathrm{B}_{r}(y)})(y)\geq\frac{|\mathrm{B}_{r}(y)\cap\mathrm{B}_{r}(y)|}{|\mathrm{B}_{r}(y)|}=1.
\end{eqnarray*}
Hence, \(\mathcal{M}(\chi_{\mathrm{B}_{r}(y)})(y) = 1 = \chi_{\mathrm{B}_{r}(y)}(y) \). Raising both sides of this equality to the power of \(\theta\) gives the desired result.  
\item[(ii)] \(x\neq y\) and \(x\in\mathrm{B}_{r}(y)\).\\ 
Since \(x\in\mathrm{B}_{r}(y)\), there exists \(\tilde{r}>0\) such that \(\mathrm{B}_{\tilde{r}}(x)\subset\mathrm{B}_{r}(y)\). So, in particular,  
\begin{eqnarray*}
1\geq \mathcal{M}(\chi_{\mathrm{B}_{r}(y)})(x)=\sup_{\rho>0}\frac{|\mathrm{B}_{\rho}(x)\cap \mathrm{B}_{r}(y)|}{|\mathrm{B}_{\rho}(x)|}\stackrel{\rho=\tilde{r}}{\geq}\frac{|\mathrm{B}_{\tilde{r}}(x)\cap \mathrm{B}_{r}(y)|}{|\mathrm{B}_{\tilde{r}}(x)|}=\frac{|\mathrm{B}_{\tilde{r}}(x)|}{|\mathrm{B}_{\tilde{r}}(x)|}=1,
\end{eqnarray*} 
which implies \(\mathcal{M}(\chi_{\mathrm{B}_{r}(y)})(x)=1=\chi_{\mathrm{B}_{r}(y)}(x)\), and thus the claimed equality follows as in the first case.  
\item[(iii)] \(x\neq y\) and \(x\notin\mathrm{B}_{r}(y)\).\\
In this last case, we have that \( \chi_{\mathrm{B}_{r}(y)}(x) = 0 \), and thus, by \( \mathcal{M}(\chi_{\mathrm{B}_{r}(y)})(x) \geq 0\), the statement follows.
\end{itemize}
With this statement and the estimate \eqref{estimativa2teorema4.1.4} for \( \omega(x) = (\mathcal{M}(\chi_{\mathrm{B}_{r}(y)})(x))^{\theta}, \ x \in \mathbb{R}^{n} \), we have, by \eqref{estimativa3teorema4.1.4},
\begin{eqnarray}\label{estimativa4teorema4.1.4}
\int_{\Omega(y,r)} |D^{2}u(x)|^{\varsigma(x)} \, dx \leq \int_{\Omega} |D^{2}u(x)|^{\varsigma(x)} \omega(x) \, dx \leq \mathrm{C} \int_{\Omega} |f(x)|^{\varsigma(x)} \omega(x) \, dx
\end{eqnarray}
for some positive constant \( \mathrm{C} = \mathrm{C}(n, \lambda, \Lambda, \xi, \sigma, \varsigma_{1}, \varsigma_{2}, \mathrm{C}_{\varsigma(\cdot)}, \mu_{0}, \|\beta\|_{C^{1,\alpha}(\partial \Omega)}, \|\partial \Omega\|_{C^{2,\alpha}}, \Omega) \). 

Next, let us analyze the last integral on the right-hand side of \eqref{estimativa4teorema4.1.4}. To this end, we recall that \( f \) is defined on all of \( \mathbb{R}^{n} \) and satisfies \( f|_{\mathbb{R}^{n} \setminus \Omega} \equiv 0 \). Moreover, noting that \( \mathbb{R}^{n} \) can be decomposed as the following disjoint union, we have  
\[
\mathbb{R}^{n} = \mathrm{B}_{2r}(y) \stackrel{\cdot}{\cup} \left( \dot{\displaystyle \bigcup_{k \geq 1}} (\mathrm{B}_{2^{k+1}r}(y) \setminus \mathrm{B}_{2^{k}r}(y)) \right),
\]
we can conclude that
\begin{eqnarray}\label{estimativa5teorema4.1.4}
	\int_{\Omega}|f(x)|^{\varsigma(x)}\omega(x)dx&=&=\int_{\mathbb{R}^{n}}|f(x)|^{\varsigma(x)}\omega(x)dx\nonumber\\
	&=&\int_{\mathrm{B}_{2r}(y)\stackrel{\cdot}{\cup}\left(\dot{\displaystyle\bigcup_{k\geq 1}}(\mathrm{B}_{2^{k+1}r}	(y)\setminus\mathrm{B}_{2^{k}r}	(y))\right)}|f(x)|^{\varsigma(x)}\omega(x)dx\nonumber\\
	&=&\int_{\mathrm{B}_{2r}(y)}|f(x)|^{\varsigma(x)}\omega(x)dx+\nonumber\\
	&+&\displaystyle\sum_{k=1}^{\infty}\int_{\mathrm{B}_{2^{k+1}r}	(y)\setminus\mathrm{B}_{2^{k}r}}|f(x)|^{\varsigma(x)}\omega(x)dx.
\end{eqnarray}
We denote,
\[
A_{0} = \int_{\mathrm{B}_{2r}(y)} |f(x)|^{\varsigma(x)} \omega(x) \, dx \quad \text{and} \quad A_{k} = \int_{\mathrm{B}_{2^{k+1}r}(y) \setminus \mathrm{B}_{2^{k}r}} |f(x)|^{\varsigma(x)} \omega(x) \, dx, \quad k \in \mathbb{N}.
\]
Let us estimate each of these integrals:
\begin{enumerate}
\item[(I)] \textbf{Estimate for \( A_{0} \)} \\
Initially, as we saw above, we have \( \omega(x) \leq 1 \) a.e. \( x \in \mathbb{R}^{n} \). Moreover, by the hypothesis imposed on the power \( \varrho \), we have \( 2^{\varrho(y)} \leq 2^{\varrho_{0}} < 2^{n} \). These facts ensure that
\begin{eqnarray*}
A_{0} &\leq& \int_{\mathrm{B}_{2r}(y)} |f(x)|^{\varsigma(x)} \, dx = 2^{n} \frac{1}{2^{n}} \int_{\Omega(y,2r)} |f(x)|^{\varsigma(x)} \, dx\\
&<& 2^{n} \frac{1}{2^{\varrho(y)}} (2r)^{\varrho(y)} \rho_{\varsigma(\cdot), \varrho(\cdot)}(f) \leq 2^{n} \frac{1}{2^{\varrho(y)}} (2r)^{\varrho(y)} \|f\|_{L^{\varsigma(\cdot), \varrho(\cdot)}(\Omega)}\\
&=& 2^{n} r^{\varrho(y)} \|f\|_{L^{\varsigma(\cdot), \varrho(\cdot)}(\Omega)},
\end{eqnarray*}
where we used the fact that the modular \( \rho_{\varsigma(\cdot), \varrho(\cdot)} \) is bounded above by the norm \( \|\cdot\|_{L^{\varsigma(\cdot), \varrho(\cdot)}(\Omega)} \) on the unit ball (recalling that \( \|f\|_{L^{\varsigma(\cdot), \varrho(\cdot)}(\Omega)} = 1 \)).
	\item[(II)] \textbf{Estimate for \( A_{k} \) for all \( k \in \mathbb{N} \)} \\
	Initially, let us note that
	\begin{eqnarray}\label{estimativa6teorema4.1.4}
		\intav{\mathrm{B}_{\rho}(z)}\chi_{\mathrm{B}_{r}(y)}(x)dx=\frac{|\mathrm{B}_{\rho}(z)\cap \mathrm{B}_{r}(y)|}{|\mathrm{B}_{\rho}(z)|}\leq \frac{|\mathrm{B}_{r}(y)|}{|\mathrm{B}_{\rho}(z)|}=\left(\frac{r}{\rho}\right)^{n},
	\end{eqnarray} 
	a.e. \( z \in \Omega \) and \( \rho > 0 \). Now, taking \( \rho > (2^{k+1} - 1)r \), we have that for every point \( z \in \mathrm{B}_{2^{k+1}r}(y) \setminus \mathrm{B}_{2^{k}r}(y) \), \( |\mathrm{B}_{r}(y) \cap \mathrm{B}_{\rho}(z)| > 0 \), since we can take an open ball \( \mathrm{B}_{\tilde{r}}(w) \subset \mathrm{B}_{r}(y) \cap \mathrm{B}_{\rho}(z) \) where \( w \in [z,y] \) is such that \( |w - z| = \frac{\rho + (2^{k+1} - 1)r}{2} \) and with radius \( r_{0} = \frac{\rho - (2^{k+1} - 1)r}{2} > 0 \) (see Figure \ref{constbola}). Thus,
	\[
	0 < |\mathrm{B}_{\tilde{r}}(w)| \leq |\mathrm{B}_{r}(y) \cap \mathrm{B}_{\rho}(z)|.
	\]
	
		\begin{figure}[h!]
		\centering
		\begin{tikzpicture}[scale=0.8]
			\def\u{2.5}
			\coordinate (o) at (0,0);
			\coordinate (o1) at (90:5.0cm);
			\coordinate (o2) at (90:1.0 cm);
			\coordinate (o3) at (-90:1.0 cm);

			\path[draw] (o1) node[above right] {$z$} -- (o2) node[below right] {$w$};
			\path[fill] (o) circle (2pt);
			\path[draw] (o2) circle (1.0 cm);
			\path[draw] (o3) circle (3.0 cm) node[below right] {$y$};
			\path[draw] ($ (o1)+(5,0) $) arc (360:180:5.0 cm and 5.0 cm);
			\coordinate (o4) at ($ (o1)+(3+0.5,0) $);
			\coordinate (o5) at ($ (o1)+(3.2+0.5,0) $);
			\coordinate (o6) at ($ (o1)+(3.4+0.5,0) $);

			\path[draw,dashed] (o1) -- (o4);
			\path[draw] (o4) -- (o6);
			
			\path[draw] (o5) -- (o5|-o) node[pos=0.5, fill=white] {$\rho$};
			
			\coordinate (o7) at ($ (o1)+(4.5+0.7,0) $);
			\coordinate (o8) at ($ (o1)+(4.7+0.7,0) $);
			\coordinate (o9) at ($ (o1)+(4.9+0.7,0) $);
			
			\coordinate (o10) at ($ (o2)+(0.0,1.0) $);
			
			\path[draw] (o7) -- (o9);
			\path[draw] (o7|-o10) -- (o9|-o10);
			\path[draw,dashed] (o10) -- (o7|-o10);
			
			\path[draw,dashed] (o) -- (o4|-o);
			\path[draw] (o4|-o) -- (o6|-o);
			\path[draw] (o8|-o10) -- (o8|-o3) node[pos=0.5, fill=white] {$r$};
			
			\path[draw,dashed] (o3) -- (o7|-o3);
			\path[draw] (o7|-o3) -- (o9|-o3);
			
			\path[draw] (o8) -- (o8|-o10) node[pos=0.5, fill=white] {$(2^{k+1}-1)r$};
			
			\foreach \x in {1,2,3}{\fill (o\x) circle (2pt);};
			
		\end{tikzpicture}
	\caption{Idea of the construction of the ball \( \mathrm{B}_{\tilde{r}}(w) \)}\label{constbola}
	\end{figure}
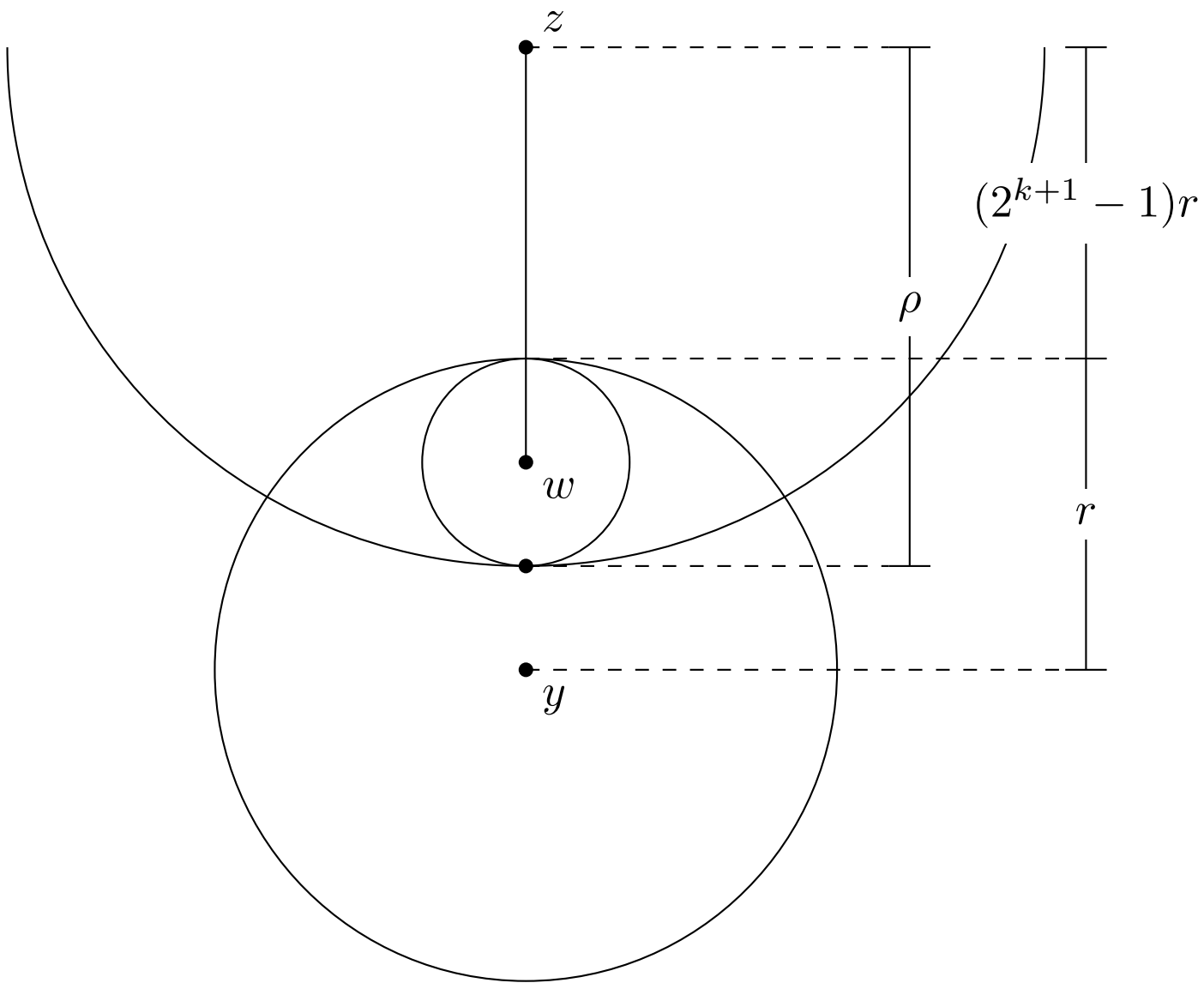
In \eqref{estimativa6teorema4.1.4}, we have that 
\[
0<\intav{\mathrm{B}_{\rho}(z)}\chi_{\mathrm{B}_{r}(y)}(x)dx\leq \frac{r^{n}}{\rho^{n}}\stackrel{\rho>(2^{k+1}-1)r}{\leq}\frac{r^{n}}{(2^{k+1}-1)^{n}r^{n}}\stackrel{2^{k+1}-1\geq 2^{k-1}}{\leq}\frac{1}{2^{(k-1)n}}, \forall k\in\mathbb{N}.
\]
Thus, also noting that if \( 0<\rho\leq (2^{k+1}-1)r \), then \( \mathrm{B}_{r}(y)\cap \mathrm{B}_{\rho}(z) = \emptyset \), we obtain the following estimate for the average in \( \mathrm{B}_{\rho}(z) \) of \( \chi_{\mathrm{B}_{r}(y)} \):
\[
\omega(z) = (\mathcal{M}(\chi_{\mathrm{B}_{r}(y)})(z))^{\theta} = \left( \sup_{\rho>0}\, \intav{\mathrm{B}_{\rho}(z)} \chi_{\mathrm{B}_{r}(y)}(x) dx \right)^{\theta} \leq \left( \frac{1}{2^{(k-1)n}} \right)^{\theta} = \frac{1}{2^{\theta n(k-1)}}.
\]
With this estimate, we have that 
\begin{eqnarray*}
A_{k} &\leq& \frac{1}{2^{\theta n(k-1)}} \int_{\mathrm{B}_{2^{k+1}r}(y) \setminus \mathrm{B}_{2^{k}r}} |f(z)|^{\varsigma(z)} dz \leq \frac{1}{2^{(k-1)n\theta}} \int_{\Omega(y, 2^{k+1}r)} |f(z)|^{\varsigma(z)} dz\\
&\leq& \frac{1}{2^{(k-1)n\theta}} (2^{k+1}r)^{\varrho(y)} \|f\|_{L^{\varsigma(\cdot),\varrho(\cdot)}(\Omega)} \leq \frac{1}{2^{(k-1)n\theta}} 2^{(k+1)\varrho(y)} r^{\varrho(y)} \|f\|_{L^{\varsigma(\cdot),\varrho(\cdot)}(\Omega)}\\
&\leq& 2^{n\theta + \varrho(y)} 2^{k(\varrho(y) - n\theta)} r^{\varrho(y)} \|f\|_{L^{\varsigma(\cdot),\varrho(\cdot)}(\Omega)} \leq 2^{n + n\theta} 2^{k(\varrho(y) - n\theta)} r^{\varrho(y)} \|f\|_{L^{\varsigma(\cdot),\varrho(\cdot)}(\Omega)}\\
&\leq& 4^{n} 2^{k(\varrho(y) - n\theta)} r^{\varrho(y)} \|f\|_{L^{\varsigma(\cdot),\varrho(\cdot)}(\Omega)},
\end{eqnarray*}
where we have directly used the standard bound relating the modular $\rho_{\varsigma(\cdot), \varrho(\cdot)}$ to the norm $\|\cdot\|_{L^{\varsigma(\cdot), \varrho(\cdot)}(\Omega)}$ on the unit ball.
\end{enumerate}
Therefore, by (I) and (II), we have in \eqref{estimativa5teorema4.1.4},
\[
\int_{\Omega} |f(x)|^{\varsigma(x)} \omega(x) \, dx \leq 4^{n} r^{\varrho(y)} \|f\|_{L^{\varsigma(\cdot), \varrho(\cdot)}(\Omega)} \left( 1 + \sum_{k=1}^{\infty} 2^{(\varsigma(y) - n\theta) k} \right)
\]
\[
= 4^{n} r^{\varrho(y)} \|f\|_{L^{\varsigma(\cdot), \varrho(\cdot)}(\Omega)} \sum_{k=0}^{\infty} 2^{(\varrho(y) - n\theta) k}.
\]
And since \( \varrho(y) \leq \varrho_0 \), it follows that
\[
\int_{\Omega} |f(x)|^{\varsigma(x)} \omega(x) \, dx \leq 4^{n} r^{\varrho(y)} \|f\|_{L^{\varsigma(\cdot), \varrho(\cdot)}(\Omega)} \sum_{k=0}^{\infty} 2^{(\varrho_0 - n\theta) k}.
\]
\[
\stackrel{\theta > \frac{\varrho_0}{n}}{=} 4^{n} r^{\varrho(y)} \|f\|_{L^{\varsigma(\cdot), \varrho(\cdot)}(\Omega)} \sum_{k=0}^{\infty} \frac{1}{2^{(n\theta - \varrho_0) k}}.
\]
\[
= \mathrm{C}'' r^{\varrho(y)} \|f\|_{L^{\varsigma(\cdot), \varrho(\cdot)}(\Omega)},
\]
where \( \mathrm{C}'' = 4^{n} \frac{2^{n\theta - \varrho_0}}{2^{n\theta - \varrho_0} - 1} > 0 \). Therefore, combining this estimate with the estimate \eqref{estimativa4teorema4.1.4}, we get
\[
\frac{1}{r^{\varrho(y)}} \int_{\Omega(y,r)} |D^{2}u|^{\varsigma(x)} \, dx \leq \frac{1}{r^{\varrho(y)}} \mathrm{C} r^{\varrho(y)} \|f\|_{L^{\varsigma(\cdot), \varrho(\cdot)}(\Omega)} = \mathrm{C} \|f\|_{L^{\varsigma(\cdot), \varrho(\cdot)}(\Omega)}.
\]
Since we took \( y \in \Omega \) and \( r > 0 \) arbitrarily, by taking the supremum over all these values above, we obtain that
\[
\rho_{\varsigma(\cdot), \varrho(\cdot)}(D^{2}u) \leq \mathrm{C} \|f\|_{L^{\varsigma(\cdot), \varrho(\cdot)}(\Omega)}.
\]
Hence, \( D^{2}u \in L^{\varsigma(\cdot), \varrho(\cdot)}(\Omega) \), and since \( \|f\|_{L^{\varsigma(\cdot), \varrho(\cdot)}(\Omega)} = 1 \), it follows that \( \rho_{\varsigma(\cdot), \varrho(\cdot)}(D^{2}u) \leq \mathrm{C} \). Now, note that from this last inequality, we can assume \( \mathrm{C} > 1 \), and thus
\[
\rho_{\varsigma(\cdot), \varrho(\cdot)} \left( \frac{D^{2}u}{\mathrm{C}} \right) \stackrel{\mathrm{C}^{-1} < 1}{\leq} \frac{1}{\mathrm{C}} \rho_{\varsigma(\cdot), \varrho(\cdot)}(D^{2}u) \leq 1.
\]
Thus, by the norm-modular unit ball property, we obtain that
\[
\left\| \frac{D^{2}u}{\mathrm{C}} \right\|_{L^{\varsigma(\cdot), \varrho(\cdot)}(\Omega)} \leq 1 \Longrightarrow \|D^{2}u\|_{L^{\varsigma(\cdot), \varrho(\cdot)}(\Omega)} \leq \mathrm{C} = \mathrm{C} \|f\|_{L^{\varsigma(\cdot), \varrho(\cdot)}(\Omega)}.
\]
Moreover, by the estimate \eqref{estimativa1doteorema4.1.4}, we repeat the same process above for \( u \) and \( Du \), showing that \( u, Du \in L^{\varsigma(\cdot), \varrho(\cdot)}(\Omega) \), with the following estimates:
\[
\|u\|_{L^{\varsigma(\cdot), \varrho(\cdot)}(\Omega)} \leq \mathrm{C} \|f\|_{L^{\varsigma(\cdot), \varrho(\cdot)}(\Omega)} \quad \text{and} \quad \|Du\|_{L^{\varsigma(\cdot), \varrho(\cdot)}(\Omega)} \leq \mathrm{C} \|f\|_{L^{\varsigma(\cdot), \varrho(\cdot)}(\Omega)}.
\]
Combining these facts, we conclude that \( u \in W^{2,\varsigma(\cdot), \varrho(\cdot)}(\Omega) \) with the desired estimate. For the case \( \varrho \equiv 0 \), we use the estimate \eqref{estimativa1doteorema4.1.4} for \( \omega \equiv 1 \) and conclude that by the weighted variable exponent extrapolation theorem, we obtain the estimate \eqref{estimativa2teorema4.1.4} for \( D^{2}u \), \( Du \), and \( u \), from which the desired result follows. This ends the proof.
\end{proof}

A direct consequence of Theorem \ref{morreyestimativa} is the Calderón-Zygmund-type global estimate for the model \eqref{1.2} in the setting of variable exponent Lebesgue spaces. Recall that if $p(\cdot)\in C^{0}(\Omega)$ is a bounded function with $1 < p_1 \le p(x) \le p_2 < \infty$ for all $x \in \Omega$, we define the variable exponent Lebesgue space $L^{p(\cdot)}(\Omega)$ as the set of measurable functions $h$ on $\Omega$ such that
\begin{equation*}
\rho_{p(\cdot)}=\int_{\Omega}|h(x)|^{p(x)}dx<\infty,
\end{equation*}
where $L^{p(\cdot)}(\Omega)$ is a Banach space with the following Luxemburg norm 
\begin{equation*}
\|h\|_{L^{p(\cdot)}(\Omega)}=\inf\left\{t>0| \rho_{p(\cdot)}\left(\frac{h}{t}\right)\leq 1\right\}.
\end{equation*}
The variable exponent Sobolev space \(W^{k,p(\cdot)}(\Omega)\) is the set of measurable functions \(h\) in \(\Omega\) such that \(D^{\nu}h\in L^{p(\cdot)}(\Omega)\) for all multiindex \(\nu\) such that \(|\nu|=0,1,\ldots,k\). In \(W^{k,p(\cdot)}(\Omega)\), we adopt the following norm
\begin{equation*}
\|h\|_{W^{k,p(\cdot)}(\Omega)}=\sum_{|\nu|\leq k}\|D^{\nu}h\|_{L^{p(\cdot)}(\Omega)}.
\end{equation*}
Note that the variable exponent Morrey space $L^{p(\cdot),\varrho(\cdot)}(\Omega)$ reduces to the variable exponent Lebesgue space $L^{p(\cdot)}(\Omega)$ when $\varrho = 0$. Therefore, by this observation and Theorem \ref{morreyestimativa}, we obtain the following result. 
\begin{theorem}[{\bf Variable exponent Sobolev estimates}]
Let $\Omega \subset \mathbb{R}^{n}$ ($n \ge 2$) be a bounded domain with $\partial\Omega \in C^{2,\alpha}$. Assume that the structural condition {\bf(A1)} holds and that $p$ is log-Hölder continuous with constant $\mathrm{C}_{p(\cdot)}$ as in \eqref{condloghol}. Let $u$ be an $L^{p_{1}}$-viscosity solution of \eqref{1.2}, where $\beta \in C^{2}(\partial \Omega)$ and $f \in L^{p(\cdot)}(\Omega)$. Then there exists a constant $\eta > 0$ such that, if
\begin{eqnarray*}
\left(\intav{\Omega(x_{0},r)}\Psi_{F}(x,x_{0})^{p}dx\right)^{\frac{1}{p}}\leq \eta
\end{eqnarray*}
for \(x_{0}\in \overline{\Omega}\) and \(r>0\) and
\[
\frac{\Lambda}{\lambda}-1\leq \eta,
\]
then $u\in W^{2,p(\cdot)}(\Omega)$ with estimate
\begin{eqnarray*}
\|u\|_{W^{2,p(\cdot)}(\Omega)}\le \mathrm{C}\|f\|_{L^{p(\cdot)}(\Omega)},
\end{eqnarray*}
where $\mathrm{C}=\mathrm{C}(n,\lambda,\Lambda,\mu_{0},p_{1},p_{2},\mathrm{C}_{p(\cdot)},\alpha,\|\beta\|_{C^{1,\alpha}(\partial\Omega)},\Omega)$.
\end{theorem}

Finally, as an other consequence of Theorem \ref{morreyestimativa}, we obtain variable Hölder regularity of the gradient for viscosity solutions of \eqref{1.1}. First, let \(\alpha : \overline{\Omega} \longrightarrow [0, +\infty)\) be a continuous function. We define the \textit{variable exponent Hölder space} \( C^{0, \alpha(\cdot)}(\overline{\Omega}) \) as the set of all functions \( u : \overline{\Omega} \longrightarrow \mathbb{R} \) such that  
\begin{eqnarray*}
[u]_{\alpha(\cdot),\overline{\Omega}}:=\sup_{\substack{x,y\in\overline{\Omega}\atop x\neq y}}\frac{|u(x)-u(y)|}{|x-y|^{\alpha(x)}}
\end{eqnarray*}
with the norm $\|u\|_{C^{0,\alpha(\cdot)}(\overline{\Omega})}=\|u\|_{L^{\infty}(\overline{\Omega})}+[u]_{\alpha(\cdot),\overline{\Omega}}$. 
Now, we have the following result whose proof follows the same proof line as in \cite[Corollary 3.1]{Tang}.
\begin{corollary}
Assume that the hypotheses of Theorem \ref{morreyestimativa} hold. Let $u \in W^{2,\varsigma(\cdot),\varrho(\cdot)}(\Omega)$ be an $L^{\varsigma_{1}}$-viscosity solution of \eqref{1.1}, where $\varsigma$ and $\varrho$ satisfy the above hypotheses in $\overline{\Omega}$ and $\varsigma(\cdot) + \varrho(\cdot) > n$. Then $Du \in C^{0,1 - \frac{n - \varrho(\cdot)}{\varsigma(\cdot)}}(\overline{\Omega})$.
\end{corollary}
\section{Morrey-Lorentz regularity: Proof of Theorem \ref{T2}}\label{section6}

We conclude this manuscript by presenting a proof for Theorem \ref{T2}. 

\begin{proof}[{\bf Proof of Theorem \ref{T2}}]
We will prove only the case where \( q < \infty \); the proof in the case \( q = \infty \) is similar with minor adjustments. Extend \(f\) by zero outside \(\Omega\) and fix  \(x_{0}\in \Omega\) and \(0<r<\operatorname*{diam}(\Omega)\). For \(\tau\in(0,\theta)\), define the following function
\[
\omega(x)=\min\{|x-x_{0}|^{-n+\theta-\tau},r^{-n+\theta-\tau}\}.
\]
It is easy to check that \(\omega\) is a weight and belongs to the Muckenhoupt class \(\mathfrak{A}_{\frac{p}{n}}\) with \([\omega]_{\frac{p}{n}} \leq 1\). Now, since \(\omega_{|_{\mathrm{B}_{r}(x_{0})}} = r^{-n+\theta-\tau}\), it follows from Theorem \ref{Corolario} that
\begin{eqnarray}\label{est1teomorrey}
\|D^{2}u\|_{L^{p,q}(\Omega(x_{0},r))}=r^{\frac{n-\theta+\tau}{q}}\|D^{2}u\|_{L^{p,q}_{\omega}(\Omega(x_{0},r))}\leq \mathrm{C}r^{\frac{n-\theta+\tau}{q}}\|f\|_{L^{p,q}_{\omega}(\Omega)}.
\end{eqnarray}
Now, we need an estimate for the right-hand side of \eqref{est1teomorrey}. For this estimate, by the definitions of the weighted Lorentz norm and the weight \(\omega\), it follows that,
\begin{eqnarray}
\|f\|_{L^{p,q}_{\omega}(\Omega)}^{q}&=&q\int_{0}^{\infty}t^{q-1}\left(\int_{\mathbb{R}^{n}}\omega(x)\chi_{\{|f|>t\}}(x)dx\right)^{\frac{q}{p}}dt\nonumber\\
&\leq&\max\{1,2^{\frac{q}{p}-1}\}q\int_{0}^{\infty}t^{q-1}\left(\int_{\mathrm{B}_{r}(x_{0})}\omega(x)\chi_{\{|f|>t\}}(x)dx\right)^{\frac{q}{p}}dt\nonumber\\
&+& \max\{1,2^{\frac{q}{p}-1}\}q\int_{0}^{\infty}t^{q-1}\left(\int_{(\mathrm{B}_{r}(x_{0}))^{c}}\omega(x)\chi_{\{|f|>t\}}(x)dx\right)^{\frac{q}{p}}dt\nonumber\\
&=:&\mathfrak{J}_{1}+\mathfrak{J}_{2}.\label{estdef}
\end{eqnarray}
We estimate the terms \(\mathfrak{J}_{1}\) and \(\mathfrak{J}_{2}\) separately:
\begin{itemize}
\item {\bf Estimate for \(\mathfrak{J}_{1}\)}\\
This is the simplest term to estimate. Indeed, we have already seen above that \(\omega_{|_{\mathrm{B}_{r}(x_{0})}}=r^{-n+\theta-\tau}\), and thus
\begin{eqnarray}\label{estJ1}
\mathfrak{J}_{1}&=&\max\{1,2^{\frac{q}{p}-1}\}q\int_{0}^{\infty}t^{q-1}\left(\int_{\mathrm{B}_{r}(x_{0})}r^{-n+\theta-\tau}\chi_{\{|f|>t\}}(x)dx\right)^{\frac{q}{p}}dt\nonumber\\
&=&\max\{1,2^{\frac{q}{p}-1}\}q\int_{0}^{\infty}t^{q-1}r^{\frac{(-n+\theta-\tau)q}{p}}|\{x\in \Omega(x,r);|f(x)|>t\}|^{\frac{q}{p}}dt\nonumber\\
&=&\max\{1,2^{\frac{q}{p}-1}\}r^{\frac{-q\tau}{p}}r^{\frac{(-n+\theta)q}{p}}\|f\|_{L^{p,q}(\Omega(x_{0},r))}^{q}\nonumber\\
&\leq&\max\{1,2^{\frac{q}{p}-1}\}r^{\frac{-q\tau}{p}}\|f\|_{L^{p,q,\theta}(\Omega)}^{q}.
\end{eqnarray}
\item {\bf Estimate of \(\mathfrak{J}_{2}\)}\\
In this case, we need to make a deeper analysis, taking into account the relationship between the integrability parameters \(p\) and \(q\). Let us first consider the case where \( p < q \). By the definition of the weight \( \omega \), we know that \( \omega \leq r^{-n+\theta-\tau} \) in \( \mathbb{R}^{n} \) and that \( \omega(x) = |x - x_{0}|^{-n+\theta-\tau} \) for all \( x \in (\mathrm{B}_{r}(x_{0}))^{c} \). Thus, in \( (\mathrm{B}_{r}(x_{0}))^{c} \), we have for all \( s > 0 \) that 
\[
\omega(x)>s\Longrightarrow s^{\frac{1}{-n+\theta-\tau}}> r
\]
consequently, by \(\frac{1}{-n+\theta-\tau}<0\) it follows that
\begin{eqnarray*}
|x-x_{0}|<s^{\frac{1}{-n+\theta-\tau}}, \, \forall x\in (\mathrm{B}_{r}(x_{0}))^{c}.
\end{eqnarray*}
In other words, we have the following inclusion for all \( s > 0 \):
\begin{eqnarray}\label{inclusaodebola}
\{x\in (\mathrm{B}_{r}(x_{0}))^{c};\omega(x)>s\}\subset \mathrm{B}_{s^{\frac{1}{-n+\theta-\tau}}}(x_{0}).
\end{eqnarray}
With these observations, we can estimate \(\mathfrak{J}_{2}\) using the classical Minkowski's integral inequality (for \(\nu = \frac{q}{p} > 1\)) and the inclusion \eqref{inclusaodebola} to obtain that
\begin{eqnarray}
\mathfrak{J}_{2}&=&\max\{1,2^{\frac{q}{p}-1}\}q\int_{0}^{\infty}t^{q-1}\left(\int_{(\mathrm{B}_{r}(x_{0}))^{c}\cap \{|f|>t\}}\omega(x)dx\right)^{\frac{q}{p}}dt\nonumber\\
&\leq&2^{\frac{q}{p}-1}q\int_{0}^{\infty}t^{q-1}\left(\int_{0}^{\infty}|\{x\in(\mathrm{B}_{r}(x_{0}))^{c}\cap\{|f|>t\};\omega(x)>s\}|ds\right)^{\frac{q}{p}}dt\nonumber\\
&\leq&2^{\frac{q}{p}-1}q\int_{0}^{\infty}t^{q-1}\left(\int_{0}^{r^{-n+\theta-\tau}}\left|\mathrm{B}_{s^{\frac{1}{-n+\theta-\tau}}}(x_{0})\cap\{|f|>t\} \right|ds\right)^{\frac{q}{p}}dt\nonumber\\
&\leq&2^{\frac{q}{p}-1}q\int_{0}^{\infty}\left(\int_{0}^{r^{-n+\theta-\tau}}\left(t^{q-1}\left|\mathrm{B}_{s^{\frac{1}{-n+\theta-\tau}}}(x_{0})\cap\{|f|>t\} \right|^{\frac{q}{p}}\right)^{\frac{p}{q}}ds\right)^{\frac{q}{p}}dt\nonumber\\
&\leq&2^{\frac{q}{p}-1}q\left(\int_{0}^{r^{-n+\theta-\tau}}\left(\int_{0}^{\infty}t^{q-1}\left|\mathrm{B}_{s^{\frac{1}{-n+\theta-\tau}}}(x_{0})\cap\{|f|>t\} \right|^{\frac{q}{p}}dt\right)^{\frac{p}{q}}ds\right)^{\frac{q}{p}}\nonumber\\
&\leq&2^{\frac{q}{p}-1}q\left(\int_{0}^{r^{-n+\theta-\tau}}\left(\int_{0}^{\infty}t^{q-1}\left|\left\{x\in\Omega(x_{0},s^{\frac{1}{-n+\theta-\tau}});|f(x)|>t\right\}\right|^{\frac{q}{p}}dt\right)^{\frac{p}{q}}ds\right)^{\frac{q}{p}}\nonumber\\
&\leq&2^{\frac{q}{p}-1}q\left(\int_{0}^{r^{-n+\theta-\tau}}q^{-\frac{p}{q}}\|f\|_{L^{p,q,\theta}(\Omega)}^{p}s^{\frac{n-\theta}{-n+\theta-\tau}}ds\right)^{\frac{q}{p}}\nonumber\\
&=&2^{\frac{q}{p}-1}\|f\|_{L^{p,q,\theta}(\Omega)}^{q}\frac{n-\theta+\tau}{\tau}r^{\frac{-q\tau}{p}}\label{estpmenorqueq}.
\end{eqnarray}
On the other hand, for the case \( p \geq q \), we define for each \(j\in\mathbb{N}\) the annulus \(\mathrm{A}_{j}(x_{0},r)\) by
\[
\mathrm{A}_{j}(x_{0},r)=\mathrm{B}_{2^{j}r}(x_{0})\setminus \mathrm{B}_{2^{j-1}r}(x_{0}).
\] 
Now, we estimate \(\mathfrak{J}_{2}\) using the annulus \(\mathrm{A}_{j}(x_{0},r)\):
\begin{eqnarray}
\mathfrak{J}_{2}&=&\max\{1,2^{\frac{q}{p}-1}\}q\int_{0}^{\infty}t^{q-1}\left(\sum_{j=1}^{\infty}\int_{\mathrm{A}_{j}(x_{0},r)}\omega(x)\chi_{\{|f|>t\}}(x)dx\right)^{\frac{q}{p}}dt\nonumber\\
&\leq&\sum_{j=1}^{\infty}q\int_{0}^{\infty}t^{q-1}\left(\int_{\mathrm{A}_{j}(x_{0},r)}\omega(x)\chi_{\{|f|>t\}}(x)dx\right)^{\frac{q}{p}}dt,\label{estdeJ2parapmaiorqueq}
\end{eqnarray}
where in the last inequality we use the convexity inequality for series since \(\frac{q}{p}\leq 1\). We shall analyze each of the integrals in the series in \eqref{estdeJ2parapmaiorqueq}. For each \(j\in\mathbb{N}\) we have in \(\mathrm{A}_{j}(x_{0},r)\) that
\[
\omega(x)=|x-x_{0}|^{-n+\theta-\tau}\leq 2^{(j-1)(-n+\theta-\tau)}r^{-n+\theta-\tau}=2^{-(j-1)(n-\theta+\tau)}r^{-n+\theta-\tau},
\]
since \(n-\theta\geq 0\). So, it follows that
\begin{eqnarray}
\int_{\mathrm{A}_{j}(x_{0},r)}\omega(x)\chi_{\{|f|>t\}}(x)dx&\leq&2^{-(j-1)(n-\theta+\tau)}r^{-n+\theta-\tau}\int_{\mathrm{A}_{j}(x_{0},r)}\chi_{\{|f|>t\}}(x)dx\nonumber\\
&\leq&2^{-(j-1)(n-\theta+\tau)}r^{-n+\theta-\tau}\int_{\mathrm{B}_{2^{j}r}(x_{0})}\chi_{\{|f|>t\}}(x)dx\nonumber\\
&=&2^{-(j-1)(n-\theta+\tau)}r^{-n+\theta-\tau}|\{x\in \Omega(x_{0},2^{j}r); |f(x)|>t\}|.\label{estdeAj}
\end{eqnarray}
Substituting the expression \eqref{estdeAj} into \eqref{estdeJ2parapmaiorqueq}, we can conclude that
\begin{eqnarray}
\mathfrak{J}_{2}&\leq&\sum_{j=1}^{\infty}2^{-(j-1)\frac{q}{p}(n-\theta+\tau)}r^{\frac{(-n+\theta-\tau)q}{p}}q\int_{0}^{\infty}t^{q-1}|\{x\in \Omega(x_{0},2^{j}r); |f(x)|>t\}|^{\frac{q}{p}}dt\nonumber\\
&\leq&\sum_{j=1}^{\infty}2^{-(j-1)\frac{q}{p}(n-\theta+\tau)}r^{\frac{(-n+\theta-\tau)q}{p}}\|f\|_{L^{p,q}(\Omega(x_{0},2^{j}r))}^{q}\nonumber\\
&\leq&\sum_{j=1}^{\infty}2^{-\frac{(n-\theta+\tau) q}{p}(j-1)}r^{\frac{(-n+\theta-\tau)q}{p}} 2^{\frac{j(n-\theta)q}{p}} r^{\frac{(n-\theta)q}{p}}\|f\|_{L^{p,q,\theta}(\Omega)}^{q}\nonumber\\
&=&2^{\frac{q(n-\theta+\tau)}{p}}r^{\frac{-q\tau}{p}}\|f\|_{L^{p,q,\theta}(\Omega)}^{q}\sum_{j=1}^{\infty}\frac{1}{\left(2^{\frac{q\tau}{p}}\right)^{j}}\nonumber\\
&=&\frac{2^{\frac{q(n-\theta+\tau)}{p}}}{2^{\frac{q\tau}{p}}-1}r^{\frac{-q\tau}{p}}\|f\|_{L^{p,q,\theta}(\Omega)}^{q}\label{estdeJ2}.
\end{eqnarray}
From the two estimates \eqref{estpmenorqueq} and \eqref{estdeJ2}, we have that
\begin{eqnarray}
\mathfrak{J}_{2}\leq\max\left\{2^{\frac{q}{p}-1}\frac{n-\theta+\tau}{\tau},\frac{2^{\frac{q(n-\theta+\tau)}{p}}}{2^{\frac{q\tau}{p}}-1}\right\}r^{\frac{-q\tau}{p}}\|f\|_{L^{p,q,\theta}(\Omega)}^{q}.\label{estfinaldeJ2}
\end{eqnarray}
\end{itemize}
Thus, from \eqref{estJ1} and \eqref{estfinaldeJ2} we conclude that
\begin{eqnarray*}
\|f\|_{L^{p,q}_{\omega}(\Omega)}^{q}\leq 2\max\left\{1, 2^{\frac{q}{p}-1}\frac{n-\theta+\tau}{\tau},\frac{2^{\frac{q(n-\theta+\tau)}{p}}}{2^{\frac{q\tau}{p}}-1}\right\}r^{\frac{-q\tau}{p}}\|f\|_{L^{p,q,\theta}(\Omega)}^{q}.
\end{eqnarray*}
Consequently, in \eqref{est1teomorrey}
\begin{eqnarray}\label{est2teomorrey}
\|D^{2}u\|_{L^{p,q}(\Omega(x_{0},r))}\leq 2\mathrm{C}\max\left\{1, 2^{\frac{q}{p}-1}\frac{n-\theta+\tau}{\tau},\frac{2^{\frac{q(n-\theta+\tau)}{p}}}{2^{\frac{q\tau}{p}}-1}\right\}r^{\frac{n-\theta}{q}}\|f\|_{L^{p,q}_{\omega}(\Omega)}.
\end{eqnarray}
By the arbitrariness of \(\tau \in (0, \theta)\), taking \(\tau \to \theta^{-}\), we obtain from \eqref{est2teomorrey} that
\begin{eqnarray}\label{est3teomorrey}
\|D^{2}u\|_{L^{p,q}(\Omega(x_{0},r))}\leq \mathrm{C}^{\prime}r^{\frac{n-\theta}{q}}\|f\|_{L^{p,q}_{\omega}(\Omega)},
\end{eqnarray}
where
\[
\mathrm{C}^{\prime}=2\mathrm{C}\max\left\{1, 2^{\frac{q}{p}-1}\frac{n}{\theta},\frac{2^{\frac{qn}{p}}}{2^{\frac{q\theta}{p}}-1}\right\}.
\]
Finally, dividing both sides of \eqref{est3teomorrey} by \( r^{\frac{n-\theta}{p}} \) and taking the supremum over \( x_{0} \in \Omega \) and \( 0 < r \leq \operatorname{diam}(\Omega) \), it is possible to verify that 
\[
\|D^{2}u\|_{L^{p,q,\theta}(\Omega)} \leq \mathrm{C} \|f\|_{L^{p,q,\theta}(\Omega)}.
\]  
 The \( L^{p,q,\theta}(\Omega) \) regularity for the other terms \( u \) and \( Du \) follows in an entirely analogous manner to the one proven for the Hessian, using the Lorentz-Sobolev estimates with weight via Theorem \ref{T1}.
\end{proof}

\begin{remark}
It is an open problem the Morrey-Lorentz estimates for the problem \eqref{1.1} when \(\gamma, g \neq 0\).
\end{remark}
\subsection*{Acknowledgments}

J. da Silva Bessa has been supported by FAPESP-Brazil under Grant No. 2023/18447-3. The author would like to thank Ginaldo de Santana Sá for some interesting suggestions for the work. I also extend my sincere thanks to the anonymous referees for their valuable comments, which have contributed substantially to improving the final version of the manuscript.


\subsection*{Conflict of interest}

The corresponding author states that there is no conflict of interest.

\subsection*{Data availability statement}

Data availability does not apply to this article as no new data were created or analyzed in this study.


\begin{thebibliography}{99}


\bibitem{BessaOrlicz}
J. da~S.~Bessa, Weighted Orlicz regularity for fully nonlinear elliptic equations with oblique derivative at the boundary via asymptotic operators, J. Funct. Anal. {\bf 286} (2024), no.~4, Paper No. 110295, 35 pp.

\bibitem{Bessa} J. da~S.~Bessa, J. V. da Silva, M. N. B. Frederico and G. C. Ricarte, Sharp Hessian estimates for fully nonlinear elliptic equations under relaxed convexity assumptions, oblique boundary conditions and applications, J. Differential Equations {\bf 367} (2023), 451--493.

\bibitem{BR24} J. da~S.~Bessa and G.~C. Ricarte, Global weighted Lorentz estimates of oblique tangential derivative problems for weakly convex fully nonlinear operators, Potential Anal. {\bf 62} (2025), no.~4, 817--842.

\bibitem{BJ}S.-S. Byun and J. Han, $W^{2,p}$-estimates for fully nonlinear elliptic equations with oblique boundary conditions, J. Differential Equations {\bf 268} (2020), no.~5, 2125--2150.

\bibitem{BJ1} S.-S. Byun, J. Han and J. Oh, On $W^{2,p}$-estimates for solutions of obstacle problems for fully nonlinear elliptic equations with oblique boundary conditions, Calc. Var. Partial Differential Equations {\bf 61} (2022), no.~5, Paper No. 162, 15 pp.

\bibitem{BLOP18} S.-S. Byun, K.-A Lee, J. Oh, and J. Park, Nondivergence elliptic and parabolic problems with irregular obstacles, Math. Z. {\bf 290} (2018), no.~3-4, 973--990

\bibitem{BOW16} S.-S. Byun, J. Oh and L. Wang,  $W^{2,p}$ estimates for solutions to asymptotically elliptic equations in nondivergence form, J. Differential Equations {\bf 260} (2016), no.~11, 7965--7981.

\bibitem{Caff1} L.~\'A. Caffarelli, Interior a priori estimates for solutions of fully nonlinear equations, Ann. of Math. (2) {\bf 130} (1989), no.~1, 189--213.

\bibitem{CC} L.~\'A. Caffarelli and X. Cabr\'e, {\it Fully nonlinear elliptic equations}, American Mathematical Society Colloquium Publications, 43, Amer. Math. Soc., Providence, RI, 1995.

\bibitem{CCKS} L.~\'A Caffarelli, M. G. Crandall,  M. Kocan, and A. \'{S}wi\c{e}ch, On viscosity solutions of fully nonlinear equations with measurable ingredients, 
Comm. Pure Appl. Math. {\bf 49} (1996), no.~4, 365--397.

\bibitem{CoiRoch80} R.~R. Coifman and R. Rochberg, Another characterization of BMO, Proc. Amer. Math. Soc. {\bf 79} (1980), no.~2, 249--254.

\bibitem{daSS}J.~V. da~Silva and M.~S. Santos, Schauder and Calder\'on-Zygmund type estimates for fully nonlinear parabolic equations under ``small ellipticity aperture'' and applications, Nonlinear Anal. {\bf 246} (2024), Paper No. 113578, 17 pp.

\bibitem{daSR19}J.~V. da~Silva and G.~C. Ricarte, An asymptotic treatment for non-convex fully nonlinear elliptic equations: global Sobolev and BMO type estimates, Commun. Contemp. Math. {\bf 21} (2019), no.~7, 1850053, 28 pp.

\bibitem{Esc} L. Escauriaza, $W^{2,n}$ a priori estimates for solutions to fully nonlinear equations, Indiana Univ. Math. J. {\bf 42} (1993), no.~2, 413--423.

\bibitem{Goffi} A. Goffi, High-order estimates for fully nonlinear equations under weak concavity assumptions, J. Math. Pures Appl. (9) {\bf 182} (2024), 223--252.

\bibitem{H25} J.~Han, Tug-of-War Games Related to Oblique Derivative Boundary Value Problems with the Normalized p-Laplacian, Potential Anal. (2025).
 
\bibitem{KokiMiro} V.~M. Kokilashvili and M. Krbec, {\it Weighted inequalities in Lorentz and Orlicz spaces}, World Sci. Publ., River Edge, NJ, 1991.

\bibitem{Kry13} N.~V. Krylov, On the existence of $W_p^2$ solutions for fully nonlinear elliptic equations under relaxed convexity assumptions, Comm. Partial Differential Equations {\bf 38} (2013), no.~4, 687--710.

\bibitem{Kry17} N.~V. Krylov, On the existence of $W_p^2$ solutions for fully nonlinear elliptic equations under either relaxed or no convexity assumptions, Commun. Contemp. Math. {\bf 19} (2017), no.~6, 1750009, 39 pp.

\bibitem{LiZhang} D.~S. Li and K. Zhang, Regularity for fully nonlinear elliptic equations with oblique boundary conditions, Arch. Ration. Mech. Anal. {\bf 228} (2018), no.~3, 923--967.

\bibitem{Lieberman} G.~M. Lieberman, {\it Oblique derivative problems for elliptic equations}, World Sci. Publ., Hackensack, NJ, 2013.

\bibitem{Lieb01} G.~M. Lieberman, Regularity of solutions of obstacle problems for elliptic equations with oblique boundary conditions, Pacific J. Math. {\bf 201} (2001), no.~2, 389--419.

\bibitem{MaPaVi} A. Maugeri, D.~K. Palagachev and C. Vitanza, A singular boundary value problem for uniformly elliptic operators, J. Math. Anal. Appl. {\bf 263} (2001), no.~1, 33--48.

\bibitem{Mengesha} T.~A. Mengesha and N.~C. Phuc, Global estimates for quasilinear elliptic equations on Reifenberg flat domains, Arch. Ration. Mech. Anal. {\bf 203} (2012), no.~1, 189--216.

\bibitem{NV07} N.~S. Nadirashvili and S.~G. Vl\u adu\c t, Nonclassical solutions of fully nonlinear elliptic equations, Geom. Funct. Anal. {\bf 17} (2007), no.~4, 1283--1296.

\bibitem{NV08} N.~S. Nadirashvili and S.~G. Vl\u adu\c t, Singular viscosity solutions to fully nonlinear elliptic equations, J. Math. Pures Appl. (9) {\bf 89} (2008), no.~2, 107--113.

\bibitem{NV11} N.~S. Nadirashvili and S.~G. Vl\u adu\c t, Singular solutions of Hessian fully nonlinear elliptic equations, Adv. Math. {\bf 228} (2011), no.~3, 1718--1741.

\bibitem{NTV14} N.~S. Nadirashvili, V.~G. Tkachev and S.~G. Vl\u adu\c t, {\it Nonlinear elliptic equations and nonassociative algebras}, Mathematical Surveys and Monographs, 200, Amer. Math. Soc., Providence, RI, 2014.

\bibitem{PT} E.~A. Pimentel and E.~V.~O. Teixeira, Sharp Hessian integrability estimates for nonlinear elliptic equations: an asymptotic approach, J. Math. Pures Appl. (9) {\bf 106} (2016), no.~4, 744--767.

\bibitem{Ragusa} M.~A. Ragusa, Embeddings for Morrey-Lorentz spaces, J. Optim. Theory Appl. {\bf 154} (2012), no.~2, 491--499.

\bibitem{ST} L.~E. Silvestre and E.~V.~O. Teixeira, Regularity estimates for fully nonlinear elliptic equations which are asymptotically convex, in {\it Contributions to nonlinear elliptic equations and systems}, 425--438, Progr. Nonlinear Differential Equations Appl., 86, Birkh\"auser/Springer, Cham.

\bibitem{STEINSHAKARCHI}E.~M. Stein and R. Shakarchi, {\it Real analysis}, Princeton Lectures in Analysis, 3, Princeton Univ. Press, Princeton, NJ, 2005.

\bibitem{Taira} K. Taira, {\it Real analysis methods for Markov processes---singular integrals and Feller semigroups}, Springer, Singapore, [2024] \copyright 2024.

\bibitem{Tang} L. Tang, $L^{p(\cdot),\lambda(\cdot)}$ regularity for fully nonlinear elliptic equations, Nonlinear Anal. {\bf 149} (2017), 117--129.

\bibitem{TZK}H. Tian, S. Zheng and X. Kang, Weighted Lorentz estimates for nonlinear elliptic obstacle problems with partially regular nonlinearities, Bound. Value Probl. {\bf 2018}, Paper No. 115, 29 pp.

\bibitem{Turesson}B.~O. Turesson, {\it Nonlinear potential theory and weighted Sobolev spaces}, Lecture Notes in Mathematics, 1736, Springer, Berlin, 2000.

\bibitem{TN}M.-P. Tran and T.~N. Nguyen, Generalized good-$\lambda$ techniques and applications to weighted Lorentz regularity for quasilinear elliptic equations, C. R. Math. Acad. Sci. Paris {\bf 357} (2019), no.~8, 664--670.

\bibitem{Winter}N. Winter, $W^{2,p}$ and $W^{1,p}$-estimates at the boundary for solutions of fully nonlinear, uniformly elliptic equations, Z. Anal. Anwend. {\bf 28} (2009), no.~2, 129--164.

\bibitem{WN23} D. Wu and P. Niu, Interior pointwise $C^{2,\alpha}$ regularity for fully nonlinear elliptic equations, Nonlinear Anal. {\bf 227} (2023), Paper No. 113159, 9 pp.

\bibitem{ZYY} J. Zhang, D.~C. Yang and S. Yang, Weighted variable Lorentz regularity for degenerate elliptic equations in Reifenberg domains, Math. Methods Appl. Sci. {\bf 45} (2022), no.~14, 8487--8502.

\bibitem{ZhangZhengmorrey} J. Zhang and S. Zheng, Weighted Lorentz and Lorentz-Morrey estimates to viscosity solutions of fully nonlinear elliptic equations, Complex Var. Elliptic Equ. {\bf 63} (2018), no.~9, 1271--1289.

\bibitem{ZhangZhenglorentz} J. Zhang and S. Zheng, Weighted Lorentz estimates for fully nonlinear elliptic equations with oblique boundary data, J. Elliptic Parabol. Equ. {\bf 8} (2022), no.~1, 255--281.

\bibitem{ZZ17}J. Zhang and S. Zheng, Weighted Lorentz estimates for nondivergence linear elliptic equations with partially BMO coefficients, Commun. Pure Appl. Anal. {\bf 16} (2017), no.~3, 899--914.

\bibitem{ZZZ21} J. Zhang, S. Zheng and C. Zuo, $W^{2,p}$-regularity for asymptotically regular fully nonlinear elliptic and parabolic equations with oblique boundary values, Discrete Contin. Dyn. Syst. Ser. S {\bf 14} (2021), no.~9, 3305--3318.
\end{thebibliography}
\end{document}